\documentclass[11pt,letterpaper]{article}
\usepackage{needspace}
\usepackage[T1]{fontenc}
\usepackage{lmodern,amsmath,amssymb,amsthm,mathtools,booktabs}
\usepackage[margin=1in,headheight=14pt,headsep=16pt]{geometry}
\usepackage{fancyhdr}
\usepackage[expansion=false]{microtype}
\usepackage[hidelinks,bookmarksnumbered=true]{hyperref}
\hypersetup{pdftitle={Exceptional families and finiteness for modular Nahm sums of rank three},pdfauthor={Cetin Hakimoglu-Brown},pdfsubject={Number theory and modular functions}}
\allowdisplaybreaks[2]
\newtheorem{theorem}{Theorem}[section]
\newtheorem{lemma}[theorem]{Lemma}
\newtheorem{proposition}[theorem]{Proposition}
\newtheorem{corollary}[theorem]{Corollary}
\newtheorem{thm}[theorem]{Theorem}
\newtheorem{lem}[theorem]{Lemma}

\newtheorem{cor}[theorem]{Corollary}
\theoremstyle{remark}

\theoremstyle{plain}
\numberwithin{equation}{section}
\newcommand{\Q}{\mathbb Q}
\newcommand{\Z}{\mathbb Z}
\newcommand{\R}{\mathbb R}
\newcommand{\C}{\mathbb C}
\newcommand{\F}{\mathbb F}
\newcommand{\EE}{\mathbb E}
\newcommand{\diag}{\operatorname{diag}}
\newcommand{\tr}{\operatorname{tr}}

\newcommand{\Li}{\operatorname{Li}}
\newcommand{\eps}{\varepsilon}

\newcommand{\Exc}{\mathcal E}

\newcommand{\mainpart}[2]{\par\needspace{12\baselineskip}\vspace{2.2em}\phantomsection
 \addcontentsline{toc}{part}{Part #1.\enspace #2}%
 \begingroup\raggedright\setlength{\parindent}{0pt}%
  {\large\bfseries Part #1}\par\nobreak\vspace{0.15em}\nobreak
  {\Large\bfseries #2}\par\endgroup\nobreak\vspace{0.9em}\nobreak}
\title{\vspace{-2.1em}\Large\bfseries Exceptional families and finiteness for\\
modular Nahm sums of rank three}
\author{\normalsize Cetin Hakimoglu-Brown}
\date{\normalsize 15 December 2026}
\begin{document}
\maketitle
\thispagestyle{empty}
\begin{abstract}
For equal-step Nahm sums of rank three with a rational symmetric
positive definite matrix, we give a terminating algorithm producing a finite set that
contains every modular triple outside two explicit families.
The families consist of a rank-one perturbation of a split matrix
and of a Durfee pencil together with its inverse. Within them a
matrix admits a modular shift only for three values of a scalar
parameter and half-integral slopes, and we determine every modular
shift and normalizing exponent on these matrices. Up to permutation,
exactly eleven positive solutions of Nahm's equations occur for
infinitely many distinct modular matrices: four rational, five
quadratic and two quartic. On one family of shifts every radial coefficient condition at
$q=1$ holds for all rational $\rho>4/7$, whereas modularity holds
precisely at $\rho=8/5$ and $8/13$. A unary theta series accounts
for the discrepancy.
\end{abstract}

\begingroup
\small
\makeatletter
\renewcommand*\l@section{\@dottedtocline{1}{0.8em}{2.5em}}
\renewcommand*\l@part[2]{\addvspace{.75em}\noindent\textbf{#1}\hfill\textbf{#2}\par\nobreak}
\makeatother
\tableofcontents
\endgroup

\section{Introduction}\label{intro}
A rank-three Nahm sum can remain modular while an entry of its
quadratic form runs through an entire interval of rational numbers.
For example, for any rational $\rho>1$ the Durfee rectangle identity at fixed $i-j$, followed
by Euler's identity, gives
\[
 \sum_{i,j,k\ge0}\frac{q^{ij+k^2/2+\rho(i-j+k)^2/2}}
                         {(q)_i(q)_j(q)_k}
 =\frac{\prod_{j\ge0}(1+q^{j+1/2})}{\prod_{j\ge1}(1-q^j)}
                         \sum_{m\in\Z}q^{\rho m^2/2}.
\]
Multiplication by $q^{-1/16}$ makes the right side modular. The positive
solution of Nahm's equations is $(2/3,1/3,1/2)$ throughout this
family. The example raises two questions. Which positive solutions
can persist in this way? After accounting for all such families,
can the remaining modular triples still form an infinite set?

Let $q=e^{2\pi i\tau}$, $\Im\tau>0$, and let
$(q)_j=\prod_{m=1}^j(1-q^m)$, with $(q)_0=1$. For a symmetric
positive definite $A\in M_3(\Q)$, a column $\beta\in\Q^3$ and
$c\in\Q$ put
\[
 Z_{A,\beta}(q)=\sum_{m\in\Z_{\ge0}^3}
 \frac{q^{m^tAm/2+\beta^tm}}{(q)_{m_1}(q)_{m_2}(q)_{m_3}},
 \qquad f_{A,\beta,c}(\tau)=q^c Z_{A,\beta}(q).
\]
Rational powers of $q$ are defined using $\tau$. We call a triple
\emph{modular} if $f_{A,\beta,c}$ is invariant under a finite-index
subgroup of $\mathrm{SL}_2(\Z)$ and meromorphic at the cusps. We
count triples up to simultaneous permutation of the three indices.
Different triples can give the same function.

The \emph{positive point} of $A$ is the unique solution $x\in(0,1)^3$
of
\begin{equation}\label{intro:point}
     1-x_i=\prod_{j=1}^3 x_j^{A_{ij}}\quad(1\le i\le 3).
\end{equation}
All powers in \eqref{intro:point} are positive real powers. The
point is algebraic. We recall both facts below.

\subsection{The exceptional matrices}
We use the following notation throughout the paper. For rational
$\gamma,\ell,\rho$ write
\begin{align}
 B_{\gamma,\ell,\rho}&=D_\gamma+\rho vv^t,\qquad
 D_\gamma=\begin{pmatrix}0&1&0\\1&0&0\\0&0&\gamma\end{pmatrix},
 \qquad v=(1,-1,\ell)^t,\label{intro:B}\\
 T_\rho&=E+\rho aa^t=
 \begin{pmatrix}\rho&2-\rho&1\\2-\rho&\rho&1\\1&1&2\end{pmatrix},
 \qquad a=(1,-1,0)^t,\qquad E=T_0.\label{intro:T}
\end{align}
Let $\Exc$ be the union of the following sets and their permutations.
\begin{enumerate}
\item The matrices $B_{\gamma,\ell,\rho}$ with
$\gamma,\rho>0$ and $\rho(2-\ell^2/\gamma)>1$.
\item The matrices $T_\rho$ and $T_\rho^{-1}$ with $\rho>1$.
\end{enumerate}
These are exactly the positive definite ranges. For $B$ we may
take $\ell\ge0$ by interchanging the first two indices. The example
above has $\gamma=\ell=1$. We can test membership in $\Exc$ by rational operations.
Modularity will restrict the parameters further.

\begin{theorem}[Global finiteness]\label{intro:global}
There is an algorithm producing a finite set of rational triples
with $A\notin\Exc$ which contains every modular triple of rank
three with $A\notin\Exc$. The positive points of all modular
triples of rank three lie in a computable finite set.
\end{theorem}

\begin{theorem}[Exceptional families]\label{intro:exceptional}
A matrix in $\Exc$ admits a modular shift precisely in the following
cases, up to permutation and subject to positive definiteness,
\begin{align*}
 &B_{\gamma,\ell,\rho},\qquad
   \gamma\in\{1/2,1,2\},\quad 2\ell\in\Z,\\
 &T_\rho,\qquad T_\rho^{-1}.
\end{align*}
Every such matrix admits infinitely many rational modular shifts.
For $B$ all shifts and constants are given by
Theorem~\ref{c:main}, including Theorem~\ref{c:th:compopp},
Table~\ref{c:tab:one} and Section~\ref{c:sec:split}.
For $T$ and $T^{-1}$ they are given by
Theorems~\ref{d:sieve} and~\ref{d:class}.
\end{theorem}

\begin{theorem}[Points supporting infinitely many matrices]\label{intro:points}
There are exactly eleven unordered positive points $x$ for which
infinitely many distinct rational positive definite matrices with
point $x$ admit modular shifts. Four of the points are rational,
five have degree two and two have degree four over $\Q$. They are
listed in Table~\ref{intro:eleven}.
\end{theorem}

\begin{table}[htbp]
\centering
\caption{The eleven points. In the first three rows take
$x=(w,1-w,z)$, where $1-z=z^\gamma$ and
$w=(1+z^\ell)^{-1}$. Degrees are joint field degrees in the
order of the parameters.}\label{intro:eleven}
\smallskip
\begin{tabular}{@{}llcc@{}}
\toprule
Matrix & Parameter or point & Degrees & Count\\
\midrule
$B_{1/2,\ell,\rho}$ & $\ell=0,1/2$ & $2,2$ & 2\\
$B_{1,\ell,\rho}$ & $\ell=0,1/2,1$ & $1,2,1$ & 3\\
$B_{2,\ell,\rho}$ & $\ell=0,1/2,1,3/2$ & $2,4,2,4$ & 4\\
$T_\rho$ & $(2/3,2/3,3/4)$ & $1$ & 1\\
$T_\rho^{-1}$ & $(1/3,1/3,1/4)$ & $1$ & 1\\
\bottomrule
\end{tabular}
\end{table}

\subsection{A family satisfying every radial equation}
Theorem~\ref{intro:exceptional} determines the shifts on $\Exc$
exactly. Outside $\Exc$, Theorem~\ref{intro:global} gives a finite
search for candidates. We have neither carried out this search
nor given a decision procedure for modularity on its output.
Theorem~\ref{intro:global} is a decidability statement. Its degree
bound rests on the computable stopping order of \cite{iso}, for
which no numerical value is known; even if that order were seven,
the resulting bound on the joint degree of the point would be
$34\,020$, far beyond a practical enumeration. The height theorem
of \cite{iso} is effective but likewise impractical. By contrast,
Theorems~\ref{intro:exceptional} and~\ref{intro:points} are
explicit and use neither bound.

For $B_{\gamma,\ell,\rho}$ with $\ell\ne0$, modularity forces
$\beta_1+\beta_2$ to be $0$ or $-1$. On the second plane
consider the family of Corollary~\ref{c:cor:flat} given by
\begin{equation}\label{intro:blind}
 \begin{gathered}
 A=B_{1,1/2,\rho},\qquad \rho\in\Q,\quad \rho>4/7,\qquad
 d=\rho/16-1/2,\\
 \beta=(d,-1-d,1/2+d/2)^t,\qquad c=d^2/(2\rho).
 \end{gathered}
\end{equation}
For every such $\rho$, the logarithm of $f_{A,\beta,c}$ at
$q=e^{-\eps}$ has no positive powers of $\eps$ in its asymptotic
expansion. Yet
\[
 \boxed{\quad f_{A,\beta,c}\ \text{is modular}
          \quad\Longleftrightarrow\quad
               \rho\in\{8/5,8/13\}.\quad}
\]
This restriction concerns the shift in \eqref{intro:blind}.
Every matrix on this pencil admits infinitely many modular
shifts on the plane $\beta_1+\beta_2=0$.

In fact \eqref{c:eq:remainder} writes the normalized sum as a
linear combination of two modular functions of Cao and Wang
\cite{cw34} plus a theta series of weight $1/2$. The theta
series is exponentially small at this cusp. Its first odd
Fourier mode in Poisson summation is proportional to
$\cos(2\pi d/\rho)$. At its two zeros in the allowed interval,
all odd modes vanish together. The same phenomenon occurs on the
second exceptional family: by Theorem~\ref{d:class}, two shifts on
$T_{3/2}$ satisfy every radial equation without being modular, while
the corresponding shifts on $T_{3/2}^{-1}$ are modular. The blindness
of the radial expansion is therefore not confined to one family.
Section~\ref{d:exceptions} gives a related calculation
with a term of weight one for the counterexamples of Cao and
Wang \cite{cw} on $T_{3/2}$.

\subsection{Background and method}
Nahm's question connects modularity with the dilogarithm
\cite{nahmref,zag}. Vlasenko and Zwegers \cite{vz} derived
asymptotic conditions and found counterexamples to the original
conjecture. Calegari, Garoufalidis and Zagier \cite{cgz} proved
the torsion condition at the positive point. We use the resulting
regulator equation at the conjugates of $x$ and the logarithm of
the radial expansion in the notation of \cite{iso}.

Section~\ref{history} compares our lists with those of Zagier
and Wang \cite{zag,wang}, the constructions of Cao and Wang
\cite{cw,cw34}, the duals studied by Shi and Wang \cite{sw}
and the quarter-period identity of Helminen \cite{hel}.
It also records two matrices outside $\Exc$ with points of degree
five and six, found in a numerical scan of the radial equations and
proved modular in \cite{tri}. They illustrate what the finite
remainder of Theorem~\ref{intro:global} contains and why the
present classification does not reach them.
The question here is which matrices and shifts can occur when
all the rational parameters vary. The shift lists include
distinct triples representing the same modular function.

To explain the proof write
\[
 L_x=\{h\in\Q^3:h^t\log x=0\},\qquad
 r=3-\dim_\Q L_x.
\]
Thus $r$ is the multiplicative rank of the coordinates of $x$.
There are three different finiteness problems.
\begin{enumerate}
\item For a fixed matrix, a curve of shifts can be followed to
infinity. Its leading term forces the saddle phase to be quadratic
on a line. The next term involves the determinant of the saddle
Hessian. A critical point of a rational function obstructs this
second identity except on $\Exc$.
\item For a fixed point, the matrices form the positive part of
a rational affine space of dimension $0,1$ or $3$ as $r=3,2$ or $1$.
In dimension one we follow the equations to the parameter where
the Hessian becomes singular. For an irrational root, Frobenius
produces a pole whose order grows with the prime. For a rational
root, the limiting stationary phase can be degenerate and the
shifts can have poles. We treat both phenomena together.
At the six irrational points of multiplicative rank one,
comparison at two embeddings reduces the problem to a pencil. At $(1/2,1/2,1/2)$ there is only one embedding, and we
use Gaussian moments on the plane of coordinate differences.
\item To let the point vary, the isolation theorem of \cite{iso}
reduces a positive-dimensional radial fibre to finitely many
quadratic lines. We determine which lines can survive the first
seven coefficient equations. Outside $\Exc$ every modular point
is isolated at a computable order. The degree bound from isolation
and the uniform height theorem of \cite{iso} then give a finite
search for the points themselves.
\end{enumerate}
The first two arguments and the exceptional shift classifications
already imply Theorem~\ref{intro:points}. The uniform degree and
height bounds enter only in passing from one point to all points
in Theorem~\ref{intro:global}. We assemble the proofs of the three
theorems in Section~\ref{global:proof}.

\mainpart{I}{The positive point and the shift variables}

\noindent\emph{What this Part does.} It sets up the objects used
throughout and settles the first and third finiteness problems
of the introduction. Section~\ref{prelim} collects from \cite{iso}
the radial expansion at the moving point, the variation identity,
the two restrictions that modularity imposes on the point
(Lemmas~\ref{pre:bloch} and~\ref{pre:cusp}), the isolation and
height theorems, and the rational affine space of matrices with a
given point (Section~\ref{pre:space}). Section~\ref{l:quadratic}
determines the real lines in twist space on which the saddle phase
is quadratic (Theorem~\ref{l:class}); the two matrices $D_\gamma$
and $E$ found there are the germs of the two exceptional families.
Section~\ref{l:shifts} uses these lines to prove that a matrix
outside $\Exc$ carries only finitely many shifts
(Theorem~\ref{l:fixed}). Section~\ref{l:radial} fixes the shifts
and moves the point: outside $\Exc$ every modular point is isolated
at a computable order, and its degree is bounded
(Theorem~\ref{l:degree}). Parts~II and~III treat the second
problem, the matrices at a fixed point.

\section{Radial equations and arithmetic conditions}\label{prelim}

We first specify the results used from \cite{iso}. That paper
treats arbitrary rank. In this section we allow a matrix of size
$n$, except where the rank is specified. The definition of $Z$
and the point equations extend by letting all indices run from
$1$ to $n$. We use $(a;q)_m=\prod_{j=0}^{m-1}(1-aq^j)$
and its limit for $m=\infty$. In particular
$\eta(\tau)=q^{1/24}(q;q)_\infty$.

\subsection{The moving point}
Put $q=e^{-\eps}$ with $\eps>0$. For a column $s$ of twists write
\[
 Z_A(s,\beta;\eps)=\sum_{m\in\Z_{\ge0}^n}
       \frac{e^{-s^tm}q^{m^tAm/2+\beta^tm}}{\prod_i(q)_{m_i}},
 \qquad
 Z_A(s,\beta;\eps)=Z_A(s+\eps\beta,0;\eps).
\]
With $C=\pi^2/6$ set
\begin{equation}\label{pre:var}
 F_A(s)=\max_{u\ge0}
 \left\{\sum_i\big(C-\Li_2(e^{-u_i})\big)
                    -\tfrac12 u^tAu-s^tu\right\}.
\end{equation}
For real $s$ the maximum is attained since the quadratic term
dominates at infinity. The one-sided derivative at $u_i=0$ is
$+\infty$. Strict concavity now gives a unique interior maximum.
Writing $z_i=e^{-u_i}$ at this maximum, we obtain
\begin{equation}\label{pre:twist}
 s=A\log z-\log(1-z),\qquad z=z_A(s),\qquad x=z_A(0).
\end{equation}
Set $X_i=z_i/(1-z_i)$, $X=\diag(X_i)$ and
\[
 H=A+X,\quad G=H^{-1},\qquad
 P_A(s)=\det H\prod_i(1-z_i)=\det\bigl(\diag(1-z_i)A+\diag(z_i)\bigr).
\]
These symbols will also be used as functions of $z$. We write $D_w=w^t\nabla_s$ and have
$ds=H\,d\log z$, $\nabla_s F_A=\log z$ and $\nabla_s^2F_A=G$.
Since $H$ is positive definite, $z_A$ and $F_A$ are real analytic
and have holomorphic germs at each real twist. At $s=0$ clear the
rational exponents in \eqref{intro:point}. The resulting polynomial
system has nonsingular Jacobian at $x$, by \eqref{pre:twist} up to
nonzero row and column factors. Hence $x$ is algebraic.

\begin{lemma}[Radial expansion]\label{pre:radial}
Locally uniformly in real $s$ one has
\begin{align}
 \log Z_A(s,\beta;\eps)
  &\sim \eps^{-1}F_A(s)+\sum_{j\ge0}\eps^j J_j(s,\beta;A),
       \label{pre:exp}\\
 J_0(s,\beta;A)&=\beta^t\log z-\tfrac12\log P_A(s).\notag
\end{align}
For $j\ge1$ the coefficients are effectively computable rational
functions of $A,z,\beta$ with rational coefficients. They are
polynomials of degree at most $j+1$ in $\beta$, with top part
$[t^{j+1}]F_A(s+t\beta)$. If the triple is modular then
\begin{equation}\label{pre:conditions}
            J_1(0,\beta;A)=c,\qquad
            J_j(0,\beta;A)=0\quad(j\ge2).
\end{equation}
\end{lemma}
\begin{proof}
We recall the calculation in \cite[Lemma~3]{iso}, following
\cite{vz,gz}, to fix the signs of the Gaussian expressions used
below. Put $t=\sqrt\eps$ and use the local variables
$\eps m=-\log z+tY$. The logarithm of the individual inverse
factorial at $u=\eps m_i$ has the following expansion, where
$B_j$ are the Bernoulli numbers.
\[
  \frac{C}{\eps}+\frac12\log\frac{\eps}{2\pi}
   -\frac{\eps}{24}
   -\sum_{j\ge0}\frac{B_j}{j!}\eps^{j-1}\Li_{2-j}(e^{-u}),
      \qquad B_1=-1/2.
\]
The terms of order $t^{-1}$ cancel by stationarity, the quadratic
term is $-Y^tHY/2$, and the constant after Gaussian integration
is $J_0$. With $Y$ now a centered Gaussian of covariance $G$, set
\[
 V(t,Y)=-t\beta^tY
  -\sum_{i=1}^n\sum_{\substack{j,k\ge0\\2j+k\ge3}}
     \frac{B_j(-1)^k}{j!k!}\Li_{2-j-k}(z_i)t^{2j+k-2}Y_i^k .
\]
Then
\begin{equation}\label{pre:wick}
 \sum_{j\ge1} J_j(s,\beta;A)t^{2j}
             =-\frac{nt^2}{24}+\log\EE\exp V(t,Y).
\end{equation}
Indeed the scalar expansion is uniform on compact subsets of
$u>0$, by Taylor expansion of the logarithm of the factorial
tail. The phase has a global quadratic upper bound about the
maximum. The estimate
$\eps\log(1/(q)_m)\le\int_0^{\eps m}-\log(1-e^{-v})\,dv$
therefore permits truncation at $|Y|\le|\log\eps|$ to every
algebraic order. The resulting Gaussian polynomials may be
integrated by Poisson summation, uniformly in the translation
of the lattice. Odd powers vanish by parity. All polylogarithms
in $V$ have nonpositive index and the coefficients follow from
Wick's rule. Translation of the twist gives the top shift term.

At the cusp zero the logarithm of a modular function
on the positive imaginary axis consists of a multiple of
$1/\eps$, a constant and an exponentially small remainder.
The factor $q^c$ adds $-c\eps$. This proves \eqref{pre:conditions}.
In particular the contribution $-n\eps/24$ from the factorials
is already included in our $J_1$.
\end{proof}

We often omit $A$ or put $J_j(A,\beta)=J_j(0,\beta;A)$ when the
positive point is fixed. The phrase \emph{higher radial equations}
means the equations of orders $j\ge2$ in \eqref{pre:conditions}.
When we impose them at an algebraic conjugate, we mean evaluation
of the rational formulas. We need no analytic expansion of the
sum at a nonreal point.

\subsection{A variation identity}
For $g=\log Z_A(s,\beta;\eps)$ and a symmetric variation
$A=A(u)$, $\beta=\beta(u)$, primes denoting derivatives with
respect to $u$, one has
\begin{equation}\label{pre:heat}
 \frac{dg}{du}=\eps(\beta')^t\nabla_s g
 -\frac{\eps}{2}\tr\left(A'
       \big(\nabla_s^2g+(\nabla_sg)(\nabla_sg)^t\big)\right).
\end{equation}
Indeed differentiating in $s_i$ inserts $-m_i$ into the
sum. The resulting identity for $Z_A$ gives \eqref{pre:heat}
after division by $Z_A$.

We will also use this equality coefficientwise. For the derivative
at a given real positive definite matrix it suffices to take
affine variations on a small compact interval. In the proof of
\cite[Lemma~3]{iso} one first centers the lattice at the moving
maximum and rescales by $\sqrt{\eps}$. Each of the finitely many
derivatives costs at most a fixed power of $\eps^{-1}$ in the
Taylor remainder, absorbed by expanding to a higher order. The
Gaussian lattice sums and their derivatives differ from their
zero Fourier modes by exponentially small quantities, uniformly in
the translation. Away from the maximum the exponential gap persists
under polynomial insertions. This justifies the differentiated
expansion. If $A'\log x=0$ at a fixed point, the terms involving
$\nabla_s F_A(0)$ in the quadratic product disappear. The term $(\beta')^t\nabla_s F_A$ has order zero.
At positive orders the resulting identities at $s=0$ are rational in
$A,\beta,A',\beta'$ and $x$. They therefore continue on the
complexification of the fixed-point family whenever the saddle
Hessian is invertible.

\subsection{Two restrictions from modularity}
\begin{lemma}\label{pre:bloch}
If the triple is modular and $\sigma:\Q(x)\hookrightarrow\C$ is
an embedding, then
\[
                         \sum_i D(\sigma x_i)=0 ,
\]
where $D$ is the Bloch--Wigner dilogarithm.
\end{lemma}
\begin{proof}
Calegari, Garoufalidis and Zagier \cite[Theorem~7.5]{cgz} prove
torsion of the Bloch element at the positive point. Apply the
real regulator at $\sigma$. We use the conventions of \cite{zag},
in particular $D(1-z)=-D(z)$, and $D(z)$ vanishes precisely
on the real line for $z\in\C\setminus\{0,1\}$.
\end{proof}

\begin{lemma}\label{pre:cusp}
For a modular triple the positive leading coefficient
\begin{equation}\label{pre:amp}
       \frac{\prod_i x_i^{\beta_i}}
       {\sqrt{\det(A+\diag(x_i/(1-x_i)))\prod_i(1-x_i)}}
\end{equation}
belongs to $\Q^{\rm ab}$, the maximal abelian extension of $\Q$.
In particular, if this coefficient is a positive radical times
the square root of a positive rational number, and the radical has
a nonzero integral power in $\Q$, then the square of the radical
is rational.
\end{lemma}
\begin{proof}
By positive definiteness the series converges normally on the upper
half-plane and has a Laurent expansion in a fractional power of
$q$ with integral coefficients and finite principal part. A
sufficiently large power of the modular discriminant $\Delta$
clears all cusp poles. The unbounded denominators theorem of
Calegari, Dimitrov and Tang \cite[Theorem~1.0.1]{cdt} gives
congruence modularity of that product and hence of the original
function. Choose a full level $N\ge3$ divisible by a congruence
level and by the exponent denominators. By Shimura's theorem in
the form of Brunault and Neururer \cite[Theorem~1]{bn}, the Fourier
expansion of the inverted function has coefficients in $\Q(\zeta_N)$.
The discriminant power has rational leading coefficient, so dividing
it out does not change this field. On comparing at
$\tau=i\eps/(2\pi)$, Lemma~\ref{pre:radial} identifies the first
nonzero coefficient of the inverted expansion with
\eqref{pre:amp}. Finally a real element of $\Q^{\rm ab}$ generates
a real Galois extension. If a power is rational, all conjugates
have the same absolute value and consequently the same square.
\end{proof}

\subsection{The three inputs from radial isolation}
We state the precise versions needed in the sequel. The first
one concerns a complex line, even though $A$ and $x$ are real.

\begin{lemma}[\cite{iso}, Lemma~30]\label{pre:shift}
If $F_A(th)$ is a polynomial of degree at most two as a germ in
$t$, $h\in\C^n$, the restriction of $F_A$ to the smallest
complex subspace $W$ defined over $\Q$ containing $h$ is quadratic
or of lower degree, with zero linear part. Moreover
$W\subset L_x\otimes_\Q\C$.
\end{lemma}
\begin{proof}
We include the argument of \cite[Lemmas~29--30]{iso} to separate
the fixed-matrix assertion from the global isolation theorem.
Take a positive integer $M$ clearing $A$ and define
$\chi_i(z)=(1-z_i)^M\prod_j z_j^{-MA_{ij}}$. The set $\exp W$
is the subtorus cut out by the integral characters annihilating
$W$. The equation $\chi(z_A(s))=\exp(-Ms)$ gives a local
parametrization by $s\in W$ of the unique component $Y$ of
$\chi^{-1}(\exp W)$ through $x$, since $d\chi$ is invertible
there. The analytic germ $\exp(-Mth)$ is Zariski dense in this
subtorus. Indeed distinct characters on the subtorus give
distinct exponentials on the germ, by the minimality of $W$.
Consequently the closure of the germ $z_A(th)$ has dimension
at least $\dim W=\dim Y$, and is all of $Y$.

Write $G(s)=G(z_A(s))$. The rational function $h^tG(s)h$ is
constant on $Y$ by density. For $w\in W$, equality of the mixed
third derivatives gives $D_h(h^tG(s)w)=D_w(h^tG(s)h)=0$ along
$W$. Hence $h^tG(s)w$ is constant on the line, and again by
density on $W$. Equivalently,
\[
      h^t d\log z+M^{-1}(G(0)h)^t d\log\chi=0
\]
on $Y$. The constant relations on the logarithmic differentials
of the $2n$ rational functions $z_i,\chi_i$ form a space defined
over $\Q$. Indeed, on a normal projective model the residues give
an integer matrix of orders along prime divisors. Its kernel is
spanned by integer vectors, and each corresponding product of
functions has zero divisor, hence is constant. Projection of the
relation space to the first $n$ entries thus contains $W$. For
$v\in W$ we can find a constant column $c_v$ with
$v^t d\log z+c_v^t d\log\chi=0$. Pulling back to $W$ gives
$v^tG(s)w=M c_v^tw$ for every $w\in W$.

The restricted Hessian is therefore constant. For real $v\in W$
the resulting polynomial $F_A(tv)$ extends along the whole real
line. Scaling $u=ty$ in \eqref{pre:var} for $t>0$ gives
\[
 F_A(tv)=t^2\max_{y\ge0}(-y^tAy/2-v^ty)+O(1)
\]
since the dilogarithm part is bounded. Thus the linear coefficient
$v^t\log x$ is zero. Rational vectors span $W$, proving the claim.
\end{proof}

For $j\ge2$ let $R_j(c)$ be the locus in the moving variables $z$
on which $J_1=c$ and $J_2=\cdots=J_j=0$, with $A,\beta,c$ fixed.
Remove the zeros of $P_A$ and of each $z_i(1-z_i)$. We may use
twist coordinates near $x$ by \eqref{pre:twist}.

\begin{theorem}[\cite{iso}, Theorem~10 and the paragraph ``Keeping the first coefficient of Section~5]\label{pre:order}
There is a computable integer $j_{\rm fix}(3)$ independent of
the rational triple with the following property. If
$x\in R_{j_{\rm fix}(3)}(c)$, the reduced analytic germ there
in rank three is the origin or a union of at most three lines
\[
             s=th,\qquad 0\ne h\in L_x,\qquad
                  h^tG(z_A(th))h=\mathrm{constant}.
\]
\end{theorem}

The effective order in this theorem is obtained in \cite{iso}
by testing a Hessian identity on curves of bounded degree.
For this purpose the identity is tested on independent copies of
the curve, with the coefficients of the matrix, the shift and $c$
quantified. The gradient congruence and two Wronskians imply the
identity on any curve on which all the coefficients are constant.
Noetherianity applied before specialization gives eventual success
of the test. Equality of two successive truncated ideals alone
would give no such stopping rule.

\begin{theorem}[\cite{iso}, Theorem~24]\label{pre:height}
For fixed $n$, the absolute logarithmic projective height of
$[1:x_1:\dots:x_n:1-x_1:\dots:1-x_n]$ is bounded by an effectively
computable $H_n$ for all rational positive definite Nahm matrices
of size $n$. Given $n$ and a bound $d$ on the joint field degree,
the positive points in that range and the affine conditions on
their matrices can be enumerated effectively.
\end{theorem}

For clarity, the last enumeration uses the coefficient bounds
$\binom ei\exp(eH_n)$ for the primitive minimal polynomial of a
coordinate of degree $e\le d$. One forms tuples of real roots in
$(0,1)$ and tests the joint degree. The linear test for matrices
is recorded next, as it will also be used at a single prescribed
point.

\subsection{The rational space of matrices at a point}\label{pre:space}
Let $x$ be algebraic with $0<x_i<1$. The multiplicative group
generated by the $x_i,1-x_i$ is finitely generated and torsion free.
With respect to a basis $g_j$ write
\[
          x_i=\prod_j g_j^{U_{ij}},\qquad
          1-x_i=\prod_j g_j^{V_{ij}} .
\]
These integer exponent matrices are computable by $S$-unit
arithmetic in the joint field, taking $S$ to include the prime
ideals supporting the principal fractional ideals of the generators.
For rational matrices the point equations are equivalent to
\begin{equation}\label{pre:linear}
                           AU=V .
\end{equation}
Indeed clear denominators in one direction and take positive real
roots in the other. Solve \eqref{pre:linear} together with $A=A^t$
over $\Q$. Positive definite feasibility can be tested over the
reals by quantifier elimination. A nonempty positive definite part
contains a rational point by openness and rational density in the
affine space, and such a base $A_0$ can be found by enumeration.

For feasible $x$, the rows of $U$ alone span the exponent space
over $\Q$, since the rows of $U,V$ together span it.
Consequently $L_x=\ker U^t$ and $r=\operatorname{rank}U$.
If the columns of $R$ are a rational basis of $L_x$, then the
symmetric solutions of \eqref{pre:linear} are precisely
\begin{equation}\label{pre:fibre}
                    A=A_0+RSR^t,\qquad S=S^t .
\end{equation}
Both row and column spaces of $A-A_0$ lie in the relation space.
Applying a left inverse of $R$ on the two sides recovers $S$.
In rank three the number of free parameters is $(3-r)(4-r)/2$.

\section{Quadratic directions of the phase}\label{l:quadratic}

Two questions lead to the same real lines in twist space. When the
moving point is nonisolated, the isolation theorem supplies a line
on which the phase is quadratic. When the matrix is fixed, a curve
of shifts going to infinity leads to a quadratic direction by a
change of scale. We first determine the lines from the phase alone.
We allow real positive definite matrices in this section.
Throughout the next three sections we omit the matrix argument
of $J_k(s,\beta;A)$ when it is clear.

Recall the following two symmetric matrices
\[
 D_\gamma=\begin{pmatrix}0&1&0\\1&0&0\\0&0&\gamma\end{pmatrix},
 \qquad E=\begin{pmatrix}0&2&1\\2&0&1\\1&1&2\end{pmatrix}.
\]
A quadratic direction is a nonzero real vector $h$ such that
$F_A(th)$ is a polynomial of degree at most two near $t=0$.

\begin{thm}\label{l:class}
Let $A$ be any real symmetric positive definite matrix of size three.
Every quadratic direction, after permuting the coordinates and if necessary replacing
$(A,h)$ by $(A^{-1},-A^{-1}h)$, is proportional to a vector
$H=(a,-b,d)^t$ with $a,b>0$ and
\begin{equation}\label{l:forms}
 A=D_\gamma+HH^t\quad(\gamma>0)
 \qquad\text{or}\qquad A=E+HH^t .
\end{equation}
Conversely, in either positive definite form in \eqref{l:forms},
$F_A(tH)=F_A(0)+t^2/2$. In the first case $z_1+z_2=1$
along this line.
In the second case $F_A(0)=C$ and the moving point is parametrized by
\begin{equation}\label{l:curve}
 Q=1+r+r^2,\qquad
 z_1=\frac{r(1+r)}Q,\qquad z_2=\frac{1+r}Q,\qquad
 z_3=\frac{Q}{(1+r)^2},\qquad r>0 .
\end{equation}
\end{thm}

\begin{proof}
The negative Hessian at the maximizer in \eqref{pre:var}
is positive definite, so the implicit function theorem gives
real analyticity of $F_A$ on $\R^3$. A quadratic
identity along a line therefore holds for all real $t$. At either
end of the line, scaling $u=|t|y$ in \eqref{pre:var} gives
\[
 F_A(\pm |t|h)=t^2\max_{y\ge0}
       \{-y^tAy/2\mp h^ty\}+O(1).
\]
Hence the linear term vanishes. The second derivative is positive,
so we can rescale the direction to $H$ with
$F_A(tH)=F_A(0)+t^2/2$. Then $H^t\log z(tH)=t$. The matrix
\[
                 B=A-HH^t
\]
satisfies $\log(1-z)=B\log z$ along the whole line. Since
$H^tG(x)H=1$ and $G(x)\prec A^{-1}$, the determinant lemma gives
$\det B=\det A(1-H^tA^{-1}H)<0$.

\smallskip\noindent\emph{The two ends of the line.}
Let $L(v)=\Li_2(v)+\tfrac12\log v\log(1-v)$ on $(0,1)$, extended
continuously to the endpoints. Direct substitution gives
\[
 F_A(s)=\sum_i L(1-z_i)+\tfrac12 s^t\log z .
\]
Thus $\sum_i L(1-z_i)=F_A(0)$ throughout the line. Reflection gives
\begin{equation}\label{l:dualF}
 F_{A^{-1}}(-A^{-1}s)=3C-F_A(s)+\tfrac12s^tA^{-1}s,
\end{equation}
since the dual point is $1-z$. We may therefore assume
$F_A(0)\le3C/2$, renormalizing the direction after duality.

Let $y^\pm$ be the unique maximizers of $-y^tAy/2\mp H^ty$
on the closed positive orthant. Write $u(s)=-\log z(s)$. Uniform
boundedness of the dilogarithm part and strict concavity give
$u(\pm T H)/T\to y^\pm$ as $T\to\infty$. Both maximizers are nonzero
because the maximum is $1/2$. On their positive support the associated
$z_i$ tend to zero. Since each such index contributes $C$ in the limit and
all terms are nonnegative, there is exactly one positive coordinate at
each end. On the support, the optimality equation is
$(Ay^\pm)_i=\mp H_i$, so the two supports differ. Choose the
first index at $-\infty$ and the second at $+\infty$. The maximum
$1/2$ gives $H_1=a=\sqrt{A_{11}}$, $H_2=-b=-\sqrt{A_{22}}$.
Consequently
\[
 B=\begin{pmatrix}0&s&r_1\\s&0&r_2\\r_1&r_2&c\end{pmatrix},
 \qquad s=A_{12}+ab>0,\qquad r_1,r_2\ge0.
\]
Here $s>0$ follows from $|A_{12}|<ab$. Writing $H_3=d$, the inactive optimality
conditions on the third coordinate give $A_{31}/a\ge d$ and
$A_{32}/b\ge-d$, proving $r_i\ge0$. For the rest of this proof $s,c$ are entries of $B$.

\smallskip\noindent\emph{Solving the limiting equations.}
Write $(X,Y,Z)$ for the three moving coordinates, locally in this
proof. They satisfy
\begin{equation}\label{l:sysB}
 1-X=Y^s Z^{r_1},\quad 1-Y=X^s Z^{r_2},\quad
 1-Z=X^{r_1}Y^{r_2} Z^c.
\end{equation}
In particular $c>2r_1r_2/s\ge0$ by $\det B<0$. As $X\to0$, we
have $Y\to1$. If $r_1>0$, then $Z\to1$, giving Rogers sum $C$.
If $r_1=0$, then $Z$ tends to the interior root of $1-Z=Z^c$,
giving a sum strictly larger than $C$. Interchanging the ends
proves that $r_1,r_2$ are both zero or both positive.

If both vanish then $1-Y=X^s$ and $X=1-Y^s\sim sX^s$, hence
$s=1$. This gives $D_c$. If both are positive, then as $X\to0$
\[
 1-Y\sim X^s,\qquad 1-Z\sim X^{r_1},\qquad
 X\sim sX^s+r_1 X^{r_1}.
\]
Exactly one of $s,r_1$ equals one and the other exceeds one.
The same holds for $s,r_2$. If $s=1$, then
$X+Y-1=Y(1-Z^{r_1})=X(1-Z^{r_2})$, impossible as $X\to0$
since $(1-Z^{r_1})/(1-Z^{r_2})\to r_1/r_2>0$.
Thus $s>1$ and $r_1=r_2=1$. In this case
\[
          X(1-Y Z^c)=Z(1-Y^s).
\]
The left side is asymptotic to $cX^2$ and the right side to
$sX^s$. Hence $s=c=2$, giving $E$.

\smallskip\noindent\emph{Converse.}
For $B=D_\gamma$ take $(z_1,z_2,z_3)=(r,1-r,z_\gamma)$ with
$0<r<1$ and $1-z_\gamma=z_\gamma^\gamma$.
For $B=E$ use \eqref{l:curve}. Both satisfy $1-z=z^B$ entrywise.
In the second case $z_1/z_2=r$, and the parametrization follows
also by substituting this ratio into the first two equations of
\eqref{l:sysB}, with continuity at $r=1$. In each case $H^t\log z$
runs from $-\infty$ to $+\infty$ by the endpoint limits. Setting
$t=H^t\log z$ gives the point at twist $tH$ by uniqueness. Thus
$dF_A(tH)/dt=t$. The endpoint limits give the stated Rogers value.
\end{proof}

The dual of the first case still has a complementary pair. In
matrix form, the Sherman--Morrison identity expresses $A^{-1}$ as
$D_{1/\gamma}$ plus a positive multiple of a rank-one matrix of the form $vv^t$,
since $1+H^tD_\gamma^{-1}H<0$. The new direction is proportional to
$D_\gamma^{-1}H=(-b,a,d/\gamma)^t$ by the same identity.

\begin{cor}\label{l:finite}
For fixed $A$ there are only finitely many real quadratic lines.
\end{cor}
\begin{proof}
Choose an orientation ($A$ or $A^{-1}$) and an ordered active pair.
For the form $E+HH^t$ subtraction determines $HH^t$. In the other
form the first two diagonal entries give $a,b$ and the $(1,3)$
entry gives $d$ in the chosen ordering. Thus each choice gives at
most one line of each type. Inverting the change of twist is linear.
\end{proof}

\section{Finiteness of the shifts for a fixed matrix}\label{l:shifts}

The two terms $F_A$ and $J_0$ of the moving expansion suffice
to rule out an unbounded branch of shifts outside $\Exc$. The
full sequence of vanishing conditions at zero twist enters through
the rescaling below.

\begin{thm}\label{l:fixed}
Let $A$ be a rational symmetric positive definite matrix of size
three outside $\Exc$. Then the complex solutions $\beta$ of
\[
                     J_k(0,\beta;A)=0\qquad(k\ge2)
\]
form a finite set. A finite superset can be computed from $A$.
\end{thm}
\begin{proof}
For fixed $A$ the coefficients are polynomials in $\beta$ over
$\Q(x)$. Their common zero set is algebraic by Noetherianity.
If it is infinite, some irreducible component has positive
dimension. Choose an irreducible affine curve in that
component and a point of its smooth projective model where a shift
coordinate has a pole. Taking the reciprocal of a coordinate of
largest pole order for $\lambda$ gives a Puiseux expansion
\[
                w(\lambda)=\lambda\beta(\lambda)\to h\ne0,
\]
with one coordinate of $w$ identically one. We may subsequently
multiply $\lambda$ by a nonzero constant. Substituting
$\eps=\lambda t$ in the shift translation formula and
multiplying the logarithmic expansion by $\eps$ gives
\begin{equation}\label{l:scaled}
 F_A(tw(\lambda))+
 \sum_{k\ge0}(\lambda t)^{k+1}J_k(tw(\lambda),0).
\end{equation}
For $m\ge3$ the coefficient of $t^m$ is
$\lambda^m J_{m-1}(0,\beta(\lambda))=0$. The expression has
degree at most two in $t$ at every order in $\lambda$. Its
constant term in $\lambda$ makes $F_A(th)$ quadratic.

By Lemma~\ref{pre:shift}, the restriction of
$F_A$ to the smallest complex subspace defined over $\Q$ containing
$h$ is quadratic. Its real directions lie on the finitely many
lines of Corollary~\ref{l:finite}. Thus this subspace is a line,
and a constant rescaling of $\lambda$ gives a real leading vector.
We treat the two forms of Theorem~\ref{l:class} separately. Since
$A\notin\Exc$, in the $E$ case we have $(a-b,d)\ne(0,0)$, and
in the complementary case $a\ne b$. Indeed, in the latter case
$a=b$ would give $\rho=a^2$, $\ell=d/a$ and
$\gamma=A_{33}-d^2$, all rational. The inversion formula for
$D_\gamma+HH^t$ preserves equality of the two absolute values
on the active pair.

\smallskip\noindent\emph{The three-coordinate curve.}
For the following calculation write $A$ for the direct matrix
$E+HH^t$. The two identities we derive will also apply to its
inverse. Put
$Q=r^2+r+1$, $z=(r(1+r)/Q,(1+r)/Q,Q/(1+r)^2)$ and
$t=H^t\log z$. Differentiation and expansion of the determinant give
\[
 \frac{dt}{dr}=\frac{P(r)}{r(1+r)Q},\qquad
 P_A(tH)=\frac{P(r)^2}{(1+r)^2Q^2},
\]
where $P(r)=a(2r+1)+br^2(r+2)+dr(r-1)$.
The polynomial $P$ has a root outside $0,-1$ and the roots of $Q$.
Indeed $P(0)=a$ and $P\equiv(a-b-d)(2r+1)\pmod Q$.
If $d=a-b$ then $P=(a+br)Q$, so $-a/b$ works unless $a=b$.
Otherwise all roots would have to be $-1$ if the claim failed, but comparison with
$b(r+1)^3$ would give $a=b$, $d=b$ and $2a-d=3b$ simultaneously.

The three functions $\log z_i$ are linearly independent modulo
constants. Their coefficient matrix on
$\log r,\log(1+r),\log Q$ has determinant $-1$, and the latter
functions are independent by taking logarithmic derivatives and
residues. Consequently $v^t\log z(tH)$ can be affine in $t$ only
for $v$ proportional to $H$. Moreover
\[
     v^t\log z(tH)+J_0(tH,0)
     =v^t\log z(tH)-\tfrac12\log P_A(tH)
\]
cannot be affine in $t$ for any $v$. Indeed, a polynomial identity
in $t$ established for $r>0$ continues analytically in $r$ along a
path to the root of $P$ just found. At that root $dt/dr$ vanishes, so
the $r$-derivative of any polynomial in $t$ vanishes there, whereas
the $r$-derivative of $\log P_A$ has a pole. The left side of the
display is regular at that root.
Both observations pass to the inverse direction $-A^{-1}H$,
since the new logarithms are $\log(1-z)=E\log z$ with $E$ invertible,
and $P_{A^{-1}}(-tA^{-1}H)=P_A(tH)/\det A$.
Indeed, at the complementary point the matrix whose determinant
is $P_{A^{-1}}$ is $\diag(z)A^{-1}+\diag(1-z)$. Right multiplication
by $A$ gives the matrix for $P_A$.

Return to the original matrix and take $h$ to be the corresponding
direct or inverse direction. If the first correction to $w=h$ is $v\lambda^\alpha$ with
$0<\alpha<1$, the coefficient of $\lambda^\alpha$ is
$t v^t\log z(th)$. After division by $t$ we obtain an affine
function, so $v$ is proportional to $h$. This is impossible since
one nonzero coordinate of $h$ stays fixed throughout the branch.
Write $w=h+\lambda v+o(\lambda)$, allowing
$v=0$. The coefficient of $\lambda$ now requires
$v^t\log z(th)+J_0(th,0)$ to be affine in $t$, the contradiction
proved above.

\smallskip\noindent\emph{The complementary pair.}
We can use the complementary form for the original matrix, since
it is preserved by inversion. Set $h=H=(a,-b,d)^t$ and
$z(tH)=(r,1-r,x_\gamma)$, where $1-x_\gamma=x_\gamma^\gamma$.
Then
\[
 t=a\log r-b\log(1-r)+d\log x_\gamma,\quad
 P_A(tH)=[a(1-r)+br]^2[\gamma(1-x_\gamma)+x_\gamma].
\]
For a small transverse twist $s$ on the third coordinate one has
\[
              F_A(tH+s e_3)=C+t^2/2+F_\gamma(s).
\]
Here $F_\gamma$ denotes the one-dimensional phase. Indeed, take the
scalar solution $1-x_\gamma(s)=e^{-s}x_\gamma(s)^\gamma$ for the
third coordinate and choose $r$ so that $H^t\log z=t$. The first
two coordinates are again $r,1-r$, and the point equations give
$\partial_s F_A(tH+s e_3)=\log x_\gamma(s)$.
The value at the origin follows by reflection.

Taking $\lambda=a/\beta_1$ keeps the first coordinate of $w$
identically equal to $a$.
Write $w=H+U(\lambda)e_2+V(\lambda)e_3$.
If $U$ has initial exponent $0<\alpha<1$, the corresponding
coefficient of $F_A(tw)$ is a nonzero multiple of
$t\log(1-r)$ plus a polynomial in $t$ from $F_\gamma(tV)$.
In fact $V$ has positive order if nonzero, so only finitely many
Taylor terms of $F_\gamma$ contribute at each fixed order.
This would make $\log(1-r)$ a polynomial in $t$, since the full
coefficient has degree at most two and the numerator vanishes
at $t=0$. That is impossible, as the function is real analytic
on $\R$, tends to zero at $-\infty$ and is nonconstant.
Thus $U=O(\lambda)$. The coefficient of $\lambda$, divided
by $t$, would now make
\[
 c_2\log(1-r)-\log(a(1-r)+br)
\]
a polynomial in $t$ for some constant $c_2$, even if $V$ has
order less than one.
The derivative with respect to $r$ has a pole at $a/(a-b)$.
At this point $t$ has a locally analytic branch by continuation
away from $0,1$. This is a contradiction.

\smallskip\noindent\emph{Effectivity.}
The point $x$ can be computed by clearing the rational exponents
and isolating the unique real solution in $(0,1)^3$. Positive
roots make the cleared equations equivalent to the original ones
on this open cube. Compute the ideals of successive finite initial
segments in the three shift variables over $\Q(x)$. Stop at the unit ideal or at
dimension zero. Since the ideal of all equations is finitely
generated, the preceding finiteness argument guarantees termination.
Solving the final finite system gives the asserted superset.
\end{proof}

\section{Moving points and the degree bound}\label{l:radial}

We now fix the shifts and move the point. For an isolated point
the multidegree estimate gives the bound directly. For a
nonisolated point the line supplied by Theorem~\ref{pre:order} must pass
a stronger test than quadraticity of the phase. Several of the
higher logarithmic coefficients must be constant along it. We
apply this test at the ends of the two real curves.

\subsection{Passing radial constancy to the inverse}
Inversion will be used only for the formal expansion. No
modularity assertion under inversion is needed.

\begin{lem}\label{l:dual}
Under $(A,s,\beta)\mapsto(A^{-1},-A^{-1}s,A^{-1}\beta)$,
constancy of any $J_k$ with $k\ge1$ along the corresponding lines is preserved.
\end{lem}
\begin{proof}
Work with the formal saddle expansion $\mathcal Z(s)$ of $Z_A$
and use the exact shift equation from \cite[(8)]{iso},
before division by $Z_A$, in the form
\begin{equation}\label{l:shiftid}
 \mathcal Z(s)-\mathcal Z(s+\eps e_i)
 =e^{-s_i}q^{A_{ii}/2+\beta_i}\mathcal Z(s+\eps A e_i).
\end{equation}
Set $s=-Av$ and multiply $\mathcal Z(-Av)$ by
$\exp(-v^tAv/(2\eps)+\beta^tv)$.
The result satisfies the dual shift equations at formal parameter
$-\eps$. Indeed $v\mapsto v-\eps e_i$ produces the
factor $e^{-s_i}q^{A_{ii}/2+\beta_i}$ in \eqref{l:shiftid},
whereas $v\mapsto v-\eps A^{-1}e_i$ produces the reciprocal
of the corresponding dual factor. By \eqref{l:dualF}, the leading
phase agrees with the dual phase up to a constant.

Uniqueness up to a factor independent of $v$ follows
directly from the same equations. After dropping all earlier constant
differences, let $f$ be the first differing logarithmic coefficient
in two expansions with the same leading phase. Subtract the
shift equations divided by their respective unshifted series.
One order later this gives
$[\diag(z)+\diag(1-z)A]\nabla f=0$ where $A,z$ refer to
the data of the equations being compared.
This matrix is invertible. Thus $f$ is constant, proving the claim
order by order. For $k=0$ account also for the linear factor
$\beta^t v$ above. Directly, the two leading amplitudes satisfy
$J_0^{\rm dual}(v,A^{-1}\beta)=J_0(-Av,\beta)+\beta^tv
+\tfrac12\log\det A$.
\end{proof}

\subsection{The three-coordinate curve}\label{l:sec:endpoint}

Here we consider
\[
 E=\begin{pmatrix}0&2&1\\2&0&1\\1&1&2\end{pmatrix},\qquad
 H=(a,-b,d)^t,\qquad A=E+HH^t,\qquad \beta=(u,v,w)^t,
\]
where $a,b>0$, $A$ is positive definite and the shifts are real. We show that constancy
of $J_1,\ldots,J_7$ along the twist $s=tH$ forces
$d=0$ and $a=b$. We use the quadratic identity
$F_A(tH)=F_A(0)+t^2/2$ established above. Constancy near zero implies
constancy for all real $t$ by real analyticity.

\subsubsection*{Formal expansion at one end}
Put $q=e^{-\eps}$ and let $\mathcal Z(s)$ be the twisted sum
with shift $\beta$ and no constant term in its exponent. Write
$D_j=(q)_j$, $D_0=1$, and set
\[
 X=e^{s_1/a^2},\qquad
 Y=e^{-s_2}X^{A_{21}},\qquad Z=e^{-s_3}X^{A_{31}}.
\]
Here $X,Y,Z$ are local coordinates at the endpoint. On the line
they are $X,X^2,X$, with $X=e^{t/a}$.
Before restricting to the line we treat them as independent variables.

Remove the factor
$\exp(s_1^2/(2a^2\eps)+s_1u/a^2)$ from the formal saddle
expansion of $\mathcal Z$. Divide also by its term independent
of $X,Y,Z$, and denote the result by $P$. Then
$P\in\mathbb C((\eps))[[X,Y,Z]]$, with constant term one.
Here is why this normalization is valid. Writing $z_1=X\xi$ in
$1-z_i=e^{-s_i}\prod_j z_j^{A_{ij}}$ gives
\begin{align*}
 1-X\xi&=\xi^{a^2} z_2^{A_{12}}z_3^{A_{13}},\\
 1-z_i&=T_i\xi^{A_{i1}}z_2^{A_{i2}}z_3^{A_{i3}}\quad (i=2,3),
 \qquad (T_2,T_3)=(Y,Z).
\end{align*}
There is an analytic solution near $(\xi,z_2,z_3)=(1,1,1)$
at the origin by the implicit function theorem. The differential of
$F_A-s_1^2/(2a^2)$ is
$\log\xi\,ds_1+\log z_2\,ds_2+\log z_3\,ds_3$.
The coefficient of $d\log X$ is $\log(1-X\xi)$, and those of
$d\log Y,d\log Z$ are $-\log z_2,-\log z_3$. Thus it is an
analytic differential. The determinant
$\det(A+\operatorname{diag}(z_i/(1-z_i)))\prod_i(1-z_i)$ tends
to $a^2$, so the normalized leading amplitude is regular and
nonzero. For $k\ge1$ the polynomial identity
$P_A^{3k}J_k\in\Q[A,\beta,z]$ of \cite[(15)]{iso} gives regularity
of every higher coefficient at the same point. After removal of constant
terms the exponential of the remaining phase has finite pole order
in $\eps$ at each fixed Taylor coefficient. This construction
uses no interchange of asymptotic limits.

For fixed positive $X,Y,Z$ the shift identity \eqref{l:shiftid}
passes to the formal
expansions by local uniformity. Divide out the common phase first.
The phase differences divided by $\eps$ are regular at
$\eps=0$ since each shift in $s$ is $O(\eps)$.
The resulting coefficients extend to the analytic germs just
described, where we can restore the common normalized phase
as a Taylor series in $X,Y,Z$. Write
$\gamma_l=(l^2+2ul)/(2a^2)$. For $p\in\mathbb R^3$, let $T_p$
replace $(X,Y,Z)$ by
\[
 (Xq^{-p_1/a^2},\;Yq^{p_2-A_{21}p_1/a^2},
                    \;Zq^{p_3-A_{31}p_1/a^2}).
\]
The factor removed above changes by $X^{p_1}q^{-\gamma_{p_1}}$
under $s\mapsto s+\eps p$. The three equations become
\begin{align*}
 P-T_{Ae_1}P&=Xq^{-\gamma_1}T_{e_1}P,\\
 P-T_{e_2}P&=Yq^{A_{22}/2+v-\gamma_{A_{21}}}T_{Ae_2}P,\\
 P-T_{e_3}P&=Zq^{A_{33}/2+w-\gamma_{A_{31}}}T_{Ae_3}P.
\end{align*}
On $X^nY^jZ^k$ the left sides multiply its coefficient by
$1-q^{-n},1-q^j,1-q^k$, respectively. The right sides lower the
corresponding index by one. These equations determine $P$ uniquely,
and direct substitution gives
\[
 [X^nY^jZ^k]P=
 \frac{(-1)^n q^{-\gamma_m+jk+k^2+n(n+1)/2+V_mj+W_mk}}
 {D_nD_jD_k},
 \quad
 \begin{gathered}
 m=n+2j+k,\\
 V_m=v+(b/a)(m+u),\\
 W_m=w-(d/a)(m+u).
 \end{gathered}
\]
For instance the $n$ recurrence uses
$1-q^{-n}=-q^{-n}(1-q^n)$. The difference of the displayed
exponents at $n$ and $n-1$ equals
\[
 n-\gamma_1-\frac{(n-1)+A_{21}j+A_{31}k}{a^2},
\]
as required by $T_{e_1}$. The other two differences follow by
increasing $m$ by two and one, respectively. Here all powers
of $q$ mean $q^r=e^{-r\eps}$.

Let $C_m=[X^m]P(X,X^2,X)$, given by summing this formula over
$n+2j+k=m$. On the line the normalized phase is constant and the
coefficients of orders one through seven in the logarithm of $P$
vanish by the normalization at $X=0$. Hence $C_m=c_m+O(\eps^8)$ with $c_m$ a constant, since
$P(X,X^2,X)$ at these orders is the exponential of a function of
$X$ alone. For $m=1,2,3$ we will deduce exact identities. We use the
elementary fact that a linear combination of at most $l$
exponentials $e^{c\eps}$ vanishing to order $l$ at zero vanishes
identically. After combining equal exponents this follows from
the Vandermonde determinant.

\subsubsection*{Two coefficients at the ends}
The first two formulas are
\begin{align*}
 q^{\gamma_1}D_1C_1&=q^{1+W_1}-q,\\
 q^{\gamma_2}D_2C_2&=q^3+q^{4+2W_2}-q^{2+W_2}(1+q)
                         +(1-q^2)q^{V_2}.
\end{align*}
Thus $q^{\gamma_m}D_m(C_m-c_m)$ for $m=1,2$ is a sum of at
most four or ten exponentials, respectively, vanishing to order
at least $8+m$. In particular the second expression has at most six
terms from $C_2$ and four from $c_2$, and vanishes to order at
least ten. Both expressions vanish identically. At
$\eps=2\pi i/m$ the right sides must therefore vanish,
giving $e^{-2\pi iW_m}=1$ for $m=1,2$. In particular $d/a$
is an integer since $W_1-W_2=d/a$. Exchange the first two
indices and reverse $H$.
This gives $d/b\in\Z$ as well. If $d\ne0$, then
$2|d|\ge2\max(a,b)$ and $|a-b-2d|\ge a+b$, contradicting
\[
                 \det A=4ab-(a-b-2d)^2-4>0.
\]
Hence $d=0$, so $W_1=W_2=w\in\Z$.

\subsubsection*{The third coefficient}
Constancy of $C_1=q^{-\gamma_1}(q^{1+w}-q)/(1-q)$ leaves only
$w=-1,0,1$, by the finite geometric sum. In the first case
$\gamma_1=0$, and the two ends give $u=v=-1/2$.
Writing $T=1,2,4$ for $w=-1,0,1$ respectively, we have
\[
 C_2=q^{-\gamma_2}\frac{q^{V_2}-q^T}{1-q}.
\]
Thus $V_2\in\{T-1,T,T+1\}$, since a nonzero constant requires
two exponents differing by one. When $w=-1$, this puts
$(3b/a-1)/2$ in $\{0,1,2\}$ and similarly with $a,b$ exchanged.
Both $b/a$ and $a/b$ must therefore belong to
$\{1/3,1,5/3\}$, which forces $a=b$.

For $w=0,1$ the terms $n+2j+k=3$ give
\[
 (q-1)q^{\gamma_3-1}C_3=
 \begin{cases}
 q^{V_3}-q^3 & (w=0),\\
 (1+q)q^{V_3}-q^4(1+q^2)&(w=1).
 \end{cases}
\]
Replacing $C_3$ by $c_3$ changes this by a sum of at most six
exponentials vanishing to order at least nine. Again we have
an exact identity. Evaluate at $\eps=2\pi i$ to obtain
$V_3\in\Z$. Hence $b/a=V_3-V_2\in\Z$. The opposite end gives
$a/b\in\Z$, so $a=b$ in every case.

We have proved that in the $E$ case a line on which
$J_1,\ldots,J_7$ are constant requires $A=T_\rho$ with
$\rho=a^2>1$. Taking $r=1$ in \eqref{l:curve} gives the rational
point $(2/3,2/3,3/4)$. By Lemma~\ref{l:dual} the inverse case requires
$T_\rho^{-1}$ and the point is its coordinatewise complement.

\subsection{The complementary pair with the first coefficient fixed}
\label{l:sec:durfee}

Suppose $A=D_\gamma+HH^t$ is rational positive definite, where
$H=(a,-b,d)^t$, $a,b>0$, $\gamma>0$, and let $\beta=(u,v,w)^t$.
We prove that if $J_1$ and $J_2$ are both constant along $s=tH$,
then $a=b$. Their constant values need not be specified. By real
analyticity it suffices to assume constancy near zero. If $a\ne b$,
exchange the first two coordinates and reverse the line as needed
to arrange
\[
 \lambda=b/a>1,\qquad \delta=d/a,\qquad r=1-ab.
\]
The numbers $a^2,ab,ad$ are rational by inspection of $A$, hence
so are $\lambda,\delta,d^2$ and $\gamma$.

\subsubsection*{Keeping the scalar variable}
Use the endpoint expansion of Section~\ref{l:sec:endpoint}, this time
with independent variables
\[
 X=e^{s_1/a^2},\qquad Y=e^{-s_2}X^r,\qquad T=s_3-\delta s_1 .
\]
On the line, $X=Y=e^{t/a}$ and $T=0$. Writing $z_1=X\xi$ gives
\begin{align*}
 1-X\xi&=\xi^{a^2}z_2^r z_3^{ad},&
 1-z_2&=Y\xi^r z_2^{b^2} z_3^{-bd},\\
 1-z_3&=e^{-T}\xi^{ad}z_2^{-bd}z_3^{\gamma+d^2}.
\end{align*}
At $X=Y=0$ the solution is $z_2=1$, $\xi=z_3^{-\delta}$,
$z_3=x(T)$, where $1-x(T)=e^{-T}x(T)^\gamma$.
The solution is analytic for small $X,Y,T$ by the implicit function
theorem. Indeed, at the endpoint one solves successively for $z_2$,
$\xi$ and the simple scalar root. The determinant $P_A$ there equals
$a^2(\gamma+x(T)/(1-x(T)))(1-x(T))>0$ for real $T$ near zero.

Remove the same Gaussian factor
$\exp(s_1^2/(2a^2\eps)+s_1u/a^2)$ as before. The remaining
phase is analytic, since
\[
 d\bigl(F_A-s_1^2/(2a^2)\bigr)
 =\log(1-X\xi)\,d\log X-\log z_2\,d\log Y+\log z_3\,dT.
\]
Its value at $X=Y=0$ differs from the scalar phase $F_\gamma(T)$
by a constant, as both have derivative $\log x(T)$. All other
normalized logarithmic coefficients are analytic here by the same
determinant bound as before.

Write $P_{n,j}(T)$ for the coefficient of $X^nY^j$ in the
Gaussian-normalized expansion, retaining its common endpoint
exponential, and $R(T)=P_{0,0}(T)$. Put
\[
 g_m=\frac{m^2+2um}{2a^2},\qquad
 V_m=v+\lambda(m+u),\qquad W_m=w-\delta(m+u).
\]
The summand shift identities of Section~\ref{l:sec:endpoint} give
\[
 P_{n,j}(T)=
 \frac{(-1)^n q^{-g_m+jV_m+n(n+1)/2}}{(q)_n(q)_j}
 R(T-\delta m\eps),\qquad m=n+j .
\]
Indeed, shifting by $\eps p$ changes the three variables
to $Xq^{-p_1/a^2}$, $Yq^{p_2-rp_1/a^2}$ and
$T+\eps(p_3-\delta p_1)$. In the first recurrence the
left multiplier is $1-q^{-n}$ and the right side uses $e_1$.
In the second they are $1-q^j$ and $Ae_2$. Both right-side shifts
subtract $\delta\eps$ from $T$, and substitution gives the
displayed formula.

At $X=Y=0$ the third shift equation reads
\[
 R(T)-R(T+\eps)=e^{-T}q^{\gamma/2+W_0}
                                 R(T+\gamma\eps).
\]
This is the scalar equation with shift $W_0$. Hence $R$ agrees
with the scalar formal expansion up to a factor independent of $T$.
For detail, after removing the constant difference of phases,
divide $R$ by the scalar expansion. If $f(T)$ is the first
nonconstant coefficient of the quotient, subtract the scalar
equation times that quotient from the equation for $R$.
At the next order one gets
$[x(T)+\gamma(1-x(T))]f'(T)=0$, since the leading scalar ratio
at displacement $\eps$ is $x(T)$. This is impossible.
Denote by $S(W)$ the scalar formal expansion at zero twist with
shift $W$. In particular
$R(-\delta m\eps)/R(0)=S(W_m)/S(W_0)$.

\subsubsection*{Two polynomial constraints}
Set $Y=X$, $T=0$ and divide by $R(0)$. Summing over $n+j=m$
by the finite $q$-binomial theorem gives the following coefficient of $X^m$.
\[
 C_m=q^{-g_m+mV_m}\frac{S(W_m)}{S(W_0)}
       \prod_{l=1}^m\frac{1-q^{l-V_m}}{1-q^l} .
\]
The normalized phase is constant on the line since
$F_A(tH)=F_A(0)+t^2/2$. Constancy of $J_1,J_2$ implies
$C_m=C_m(0)+O(\eps^3)$, with $C_m(0)$ denoting the
constant coefficient in $\eps$. For every sufficiently
large $m$ we have $V_m>m$, so $C_m(0)\ne0$.
Write $J_k^{(\gamma)}(W)$ for scalar coefficients. Expanding
$\log(C_m/C_m(0))$ at orders one and two gives
\begin{align*}
 0&=g_m-\tfrac12mV_m+
 J_1^{(\gamma)}(W_m)-J_1^{(\gamma)}(W_0),\\
 0&=\tfrac1{24}mV_m(V_m-m-1)+
 J_2^{(\gamma)}(W_m)-J_2^{(\gamma)}(W_0).
\end{align*}
Here the contribution from each factor follows by expanding
$\log((1-e^{-v\eps})/(v\eps))=
-v\eps/2+v^2\eps^2/24+O(\eps^4)$.
Both equalities are polynomial identities in $m$ since translation
of the twist makes $J_k^{(\gamma)}$ a polynomial of degree at most
$k+1$ in its shift. Put $x=x(0)$ and
$L=\gamma+x/(1-x)$. The highest scalar shift terms come from
$F_\gamma''(0)=1/L$ and
$F_\gamma'''(0)=-x/((1-x)^2L^3)$ by translation of the twist.
Comparing the quadratic and cubic terms, respectively, yields
\[
 1-ab+d^2/L=0,\qquad
 \lambda(\lambda-1)+\frac{4\delta^3x}{(1-x)^2L^3}=0 .
\]
If $d=0$ the second equation contradicts $\lambda>1$. Otherwise
the first gives $L=d^2/(ab-1)\in\Q$, hence $x\in\Q$. Since
$1-x=x^\gamma$, writing $\gamma=p/q$ in lowest terms and comparing
the reduced denominators of $(1-x)^q$ and $x^p$ gives $p=q$.
Thus $\gamma=1$, $x=1/2$ and $L=2$, leaving
\[
                \delta^3=\lambda(1-\lambda).
\]
Writing $\lambda=M/N$ in lowest terms with $M>N>0$, we find that
$M(M-N)/N^2$ is a rational cube. The integers $M,M-N,N$ are
pairwise coprime, so all three are cubes. This contradicts
Fermat's theorem for exponent three and proves $a=b$.

\subsection{Isolated points}\label{l:arithmetic}
Use the order $j_{\rm fix}(3)$ from Theorem~\ref{pre:order} and put
\[
 j_*=\max\{j_{\rm fix}(3),7\},\qquad
 R_{j_*}(c)=\{J_1=c,\ J_2=\dots=J_{j_*}=0\}.
\]
We form this set in the moving coordinates $z$ where the
$z_i,1-z_i$ and $P_A$ are nonzero, with $A,\beta,c$ held fixed.

\begin{thm}\label{l:degree}
Let $A,\beta,c$ be rational rank-three data with $A$ symmetric
positive definite, and let its positive point $x$ lie in $R_{j_*}(c)$.
If $x$ is nonisolated there, then $A\in\Exc$. Otherwise
\begin{equation}\label{l:bound}
                 [\Q(x_1,x_2,x_3):\Q]\le162j_*(j_*-1)(j_*-2).
\end{equation}
\end{thm}
\begin{proof}
At the stopping order the germ is a finite union of lines in
twist coordinates if it has positive dimension, by Theorem~\ref{pre:order}.
Each further equation is holomorphic near the point and therefore
either preserves an entire line germ or cuts it down to the origin.
If $x$ remains nonisolated at order $j_*$, some line survives.
Along it $F_A$ is quadratic and $J_1,\ldots,J_7$ are constant.

Apply Theorem~\ref{l:class}. In the complementary case work in the
original orientation. Section~\ref{l:sec:durfee} gives $a=b$, hence
$A=B_{\gamma,\ell,\rho}$ with $\rho=a^2$ and $\ell=d/a$.
The determinant is $\gamma(2\rho-1)-\rho\ell^2$, giving the
required strict inequality. In the other case
Section~\ref{l:sec:endpoint} and Lemma~\ref{l:dual} give $T_\rho$ or
$T_\rho^{-1}$. The matrix entries recover the parameters over $\Q$
in all cases.

If $x$ is isolated, its distinct field embeddings give distinct
isolated points of the same rational system in the same open set.
The isolated-point count \cite[(17)]{iso} bounds their number by
$6(3j_*)(3j_*-3)(3j_*-6)$, giving \eqref{l:bound}.
\end{proof}

The order seven tests a line already known to be quadratic.
To detect the lines we used the separate computable order
$j_{\rm fix}(3)$.

\mainpart{II}{A single relation and the determinant root}

\noindent\emph{What this Part does.} It treats a point $x$ of
multiplicative rank two, where the matrices with point $x$ form a
rational pencil $A_0+u\,hh^t$ with $L_x=\Q h$ (Section~\ref{pre:space}).
The output is the case $r=2$ of Theorem~\ref{global:local}: outside
$\Exc$, only finitely many parameters $u$ admit a shift satisfying
the higher radial equations, and a finite superset is computable.
The dividing line is the parameter $u=-\xi$ at which the saddle
Hessian becomes singular. If $\xi$ is irrational
(Section~\ref{i:sec:pfrob}), reduction at primes whose Frobenius
moves $\xi$ forces a pole of order $p+2$ in a quantity of bounded
pole order, using the gradient congruence of \cite{iso}. If $\xi$ is
rational (Sections~\ref{x:sec:root}--\ref{x:sec:scales}), the limiting
stationary phase can degenerate and the shifts can have poles; we
follow the equations to that parameter, parametrize the two quadratic
curves of Theorem~\ref{l:class} rationally, and show that the
exceptional behaviour forces $A\in\Exc$. The inputs are
Lemma~\ref{pre:radial}, the variation identity \eqref{pre:heat},
Theorem~\ref{l:class} and Theorem~\ref{l:fixed}.

\section{Pencils with an irrational determinant root}\label{i:sec:pfrob}

The next question is whether the matrix can move while the point
stays fixed. For a rank-one change in the matrix the determinant
of the saddle Hessian is linear in the parameter. If its root has
a distinct conjugate, reduction at primes taking the root to that
conjugate will force a rational function of bounded pole order to
have a pole of order $p+2$.

\begin{theorem}\label{i:thm:pfrob}
Let $A_0$ be rational symmetric positive definite of any size $n$,
let $x$ be its positive point and take $0\ne h\in L_x$. Write
\[
 A(u)=A_0+u hh^t,\quad X=\diag\left(\frac{x_i}{1-x_i}\right),
 \quad G_0=(A_0+X)^{-1},\qquad
 \xi=(h^tG_0h)^{-1}.
\]
If $\xi\notin\Q$, only finitely many $u\in\C\setminus\{-\xi\}$
admit a complex shift $\beta$ satisfying all the higher radial
equations at $x$. A finite set containing these parameters is
computable.
\end{theorem}

\subsection{The first gradient with a prime in the denominator}
In the following calculation $A$ may itself have entries in a
function field. A superscript $(p)$ denotes entrywise $p$th power.
Write $D_w=w^t\nabla_s$ and $D_i=D_{e_i}$.

\begin{lemma}\label{i:grad}
Let $p\ge5$ be prime. In the ring over $\Z_{(p)}$ generated by the
entries of $A=A^t,\beta,z$ and the inverses of $z_i,1-z_i,\det H$,
the gradients $\nabla_s J_j$ are integral for $0\le j\le p-3$,
as is $p\nabla_s J_{p-2}$. On reducing modulo $p$ put
\[
            T=\overline{p\nabla_s J_{p-2}},\qquad
            d_i=\overline{D_i^p F_A}.
\]
Then, suppressing bars on the entries of the matrices,
\begin{equation}\label{i:gradform}
             (A+X)T=(X+A^{(p)})d,\qquad
             d=-G^{(p)}\big(\Li_{2-p}(z_i)\big)_i .
\end{equation}
\end{lemma}
\begin{proof}
We give the calculation to make explicit where the Frobenius
of the matrix enters the proof of \cite[Proposition~4]{iso}.
At fixed $A,\beta$ and a constant direction $w$, put
\[
 S_w=\sum_{m\ge1}\eps^m
 \left(\frac{D_w^{m+1}F_A}{(m+1)!}
      +\sum_{j=0}^{m-1}\frac{D_w^{m-j}J_j}{(m-j)!}\right).
\]
Subtracting the series at $s+\eps e_i$ from that at $s$ inserts
$1-q^{m_i}$ in the summand. Cancelling the last factorial factor,
reindexing and dividing by the original series gives
\[
  1-z_i\exp S_{e_i}
  =(1-z_i)\exp\big(S_{Ae_i}-\eps(\beta_i+A_{ii}/2)\big).
\]
At each order this is an identity of rational functions since it
holds on an open set of real parameters. At order $m$ the only
new gradient is $\nabla_s J_{m-1}$ and it enters linearly with
coefficient matrix $H$ after division in row $i$ by $1-z_i$ and
collection of terms. The twist derivatives preserve the indicated
ring since $\partial z_i/\partial s_j=z_iG_{ij}$. The derivatives
of $F_A$ of order at least two start with $G$. Thus induction
through $m=p-2$ gives integrality, since the factorials through
this order have arguments at most $p-1$.

At $m=p-1$ the only new denominator divisible by $p$ comes from
the phase term with denominator $p!$. Multiplication by $p$ and
inversion of $H$ give the asserted integrality of the scaled
gradient. By Wilson's theorem and the multinomial formula the
reduced scaled coefficient of $S_w$ is
$w^tT-(w^{(p)})^td$. Using $w=e_i,Ae_i$ in the preceding identity
gives the first formula in \eqref{i:gradform}. We must keep
$A^{(p)}$ even when the family is defined over $\Q$.

For the second formula write $y=\log z$ and differentiate the
stationary value
\[
          \sum_i(C-\Li_2(e^{y_i}))-\tfrac12 y^tAy+s^ty
\]
$p$ times in a single twist coordinate. The one-block terms in
derivatives of $y$ cancel by stationarity. Every partition other
than the one-block and all-singleton partitions occurs in an orbit
of size $p$ under cyclic permutation of the derivative labels.
Indeed the blocks of any invariant partition would have equal
size dividing $p$. The terms within an orbit are equal and
integral since the derivatives of $y$ start with $G$. The explicit
derivative of the linear twist term has coefficient $p$.
Only the all-singleton term of the dilogarithm survives, giving
the second formula since $G=G^t$.
\end{proof}

\subsection{Evaluation at a fixed point}
Let a prime of a Galois number field containing $x$ be unramified,
with Frobenius $\sigma$ and residue characteristic $p\ge5$. For a
local unit $f$ put
\[
          \ell(f)=\frac{f^p-\sigma f}{p\sigma f}
                         \pmod{\mathfrak p}.
\]
This is additive on products. Exclude the finitely many primes
where a coordinate or its complement is not a unit. Suppose the
matrix, possibly variable, satisfies the following equalities in
the residue field or its coefficient algebra,
\[
                   A\ell(x)=A^{(p)}\ell(x)=\ell(1-x),
\]
and the determinant required in Lemma~\ref{i:grad} is invertible.
Then at $s=0$
\begin{equation}\label{i:quot}
 T=d=\ell(x),\qquad
 \partial_s T=G(K-KG^{(p)}K)G,\quad K=X^{(p)}-X .
\end{equation}
Here $\partial_s T$ denotes the Jacobian. To see the first
identity, group the series of $\Li_{2-p}$ by residue classes
and apply the binomial theorem to obtain
\[
 \Li_{2-p}(z)\equiv
 \frac{\sum_{j=1}^{p-1}z^j/j}{1-z^p}
 \equiv\frac{1-z^p-(1-z)^p}{p(1-z)^p}\pmod p .
\]
The numerator is divided by $p$ before reduction. Thus
$-(\Li_{2-p}(x_i))_i=X^{(p)}\ell(x)+\ell(1-x)$.
Substitution in \eqref{i:gradform} gives $T=d=\ell(x)$.

For the derivative one must differentiate \eqref{i:gradform}
\emph{before} setting $z=x$. Since
$\Li_{1-p}(z)\equiv z/(1-z)-(z/(1-z))^p$ and the derivative
of a $p$th power vanishes, $\partial_s d=G^{(p)}KG$. The two
derivatives of $X$ in the first equation then cancel at $x$
because $T=d$ there. Use $G(X+A^{(p)})=G(A^{(p)}+X^{(p)}-K)$
to obtain \eqref{i:quot}.

\subsection{The pole forced by a nontrivial Frobenius}
\begin{proof}[Proof of Theorem~\ref{i:thm:pfrob}]
Suppose infinitely many parameters occur. Since
$\det(A(u)+X)=(1+u/\xi)\det(A_0+X)$, we can work on
$u+\xi\ne0$. Noetherianity makes the full radial zero set algebraic
there. An irreducible component dominates the parameter line.
A closed point of its generic fibre supplies a shift $\beta(u)$
in a finite extension of $L(u)$ with $L$ a number field containing
$x$. After a Galois enlargement of $L$ choose a field factor and
write the extension as $L(u)[v]/(P)$ with $P$ monic and separable.
Represent $\beta$ and $\beta'=d\beta/du$ in the power basis of $v$.

These elements, $P$ and $G=(A(u)+X)^{-1}$ involve a fixed finite
list of coefficients and denominators. Outside finitely many
primes they reduce in the free algebra $k(u)[v]/(\bar P)$ over the
residue field $k$ extended by $u$. The coefficients of $1$ in
the power-basis expansions of $\beta'_i$ have poles of bounded
order independently of the prime. We use no irreducibility
assertion after reduction.

Choose $\sigma\in\operatorname{Gal}(L/\Q)$ moving $\xi$.
By Chebotarev's theorem there are unramified primes with this
Frobenius and arbitrarily large residue characteristic. Exclude
the finitely many bad primes above, the primes where $\sigma\xi$
and $\xi$ agree after reduction, and those where $\xi$ or
$\det(A_0+X)$ is not a unit. Clearing the fixed rational
denominators in the point equations and $h^t\log x=0$ gives
\[
 \ell(1-x)=A_0\ell(x),\qquad h^t\ell(x)=0 .
\]
Thus \eqref{i:quot} applies with $A=A_0+u hh^t$,
$A^{(p)}=A_0+u^p hh^t$.

Put $w=\xi G_0h$. We have $h^tw=1$, $Gh=w/(u+\xi)$ and
$G^{(p)}Kw=w-(u^p+\xi)G^{(p)}h$. Hence
\begin{align*}
 h^tD_hT
   &=\frac{w^t(K-KG^{(p)}K)w}{(u+\xi)^2}\\
   &=\frac{(u^p+\xi)h^tG^{(p)}Kw}{(u+\xi)^2}
     =\frac{(\sigma\xi-\xi)(u^p+\xi)}
                 {(u+\xi)^2(u^p+\sigma\xi)} ,
\end{align*}
where $h^tG^{(p)}h=1/(u^p+\sigma\xi)$.

At $s=0$ we have $D_h F_A=0$. In the heat equation
\eqref{pre:heat} with $A'=hh^t$ extract the coefficient of
$\eps^{p-1}$. The left side vanishes by hypothesis. The possible
factor $D_hJ_{p-1}$ on the right has been killed in characteristic
zero by $D_hF_A=0$. After multiplication by $p$ and reduction only
orders $0,p-2$ in the product of gradients can contribute, by
Lemma~\ref{i:grad}. We get
\[
 0=(\beta')^t T-\tfrac12 h^t D_h T-(D_hJ_0)h^t T ,
\]
and therefore
\[
 (\beta')^t\ell(x)=
 \frac{(\sigma\xi-\xi)(u^p+\xi)}
      {2(u+\xi)^2(u^p+\sigma\xi)} .
\]
The right side has a pole of order $p+2$ at $-\xi$, since
$u^p+\sigma\xi=(u+\xi)^p$ and the numerator there is nonzero.
The coefficient of $1$ on the left has bounded pole order.
This is a contradiction.

Finally adjoin a variable $v$ with $v(u+\xi)=1$. Test successive
finite truncations for a nonzero polynomial in the elimination
ideal in $u$. Finiteness of the full projection and the
Nullstellensatz give such a polynomial in the full ideal, so
some finite truncation suffices. The unit ideal is allowed.
\end{proof}

\section{Pencils with a rational determinant root}\label{x:sec:root}

The parameter at which the Hessian becomes singular is the key
to the next argument. A rational determinant root has the same value at
every embedding of the point field. This permits us to compare
the leading terms of a single shift at several conjugate saddles.

For this argument it is useful to allow a point with more than one
relation. Let $A_0$ be rational symmetric positive definite of size
$n$, with positive point $x$. In any size we use the same
definitions of the saddle, the radial coefficients and
$L_x=\{h\in\Q^n:h^t\log x=0\}$. Choose $0\ne h\in L_x$, and put
\[
 X=\diag\left(\frac{x_i}{1-x_i}\right),\qquad G_0=(A_0+X)^{-1},
 \qquad \xi=(h^tG_0h)^{-1},\qquad M=A_0-\xi hh^t.
\]
Assume $\xi\in\Q$. Measure the parameter $t$ from the determinant
root, so that
\begin{equation}\label{x:eq:pencil}
 A(t)=M+t hh^t,\qquad
 \det(A(t)+X)=\frac{t}{\xi}\det(A_0+X).
\end{equation}
Thus $A_0=A(\xi)$ and $A_0+u hh^t=A(\xi+u)$. Since $h^t\log x=0$,
the point is fixed. For $t\ne0$ we use the rational formulas for
the positive-order radial coefficients at $x$, also for complex
parameters. The equations under consideration are
\begin{equation}\label{x:eq:radial}
                       J_j(0,\beta;A(t))=0\qquad (j\ge2).
\end{equation}

\begin{theorem}\label{x:thm:main}
Suppose $n=3$, $L_x=\Q h$ and $\xi\in\Q$. Outside $\Exc$, a computable finite
list contains every pair $(A(t),\beta)$ with $t,\beta$ rational,
$A(t)$ positive definite and \eqref{x:eq:radial} satisfied.
\end{theorem}

It suffices to find the matrices, since Theorem~\ref{l:fixed}
then applies. The proof divides according
to whether the phase in the direction of $h$ is quadratic. We
treat the two cases separately so that the results needed later
when $\dim L_x=2$ have precise hypotheses.

\begin{theorem}\label{x:thm:nonquad}
In any size $n$ suppose $L_x=\Q h$, $\xi\in\Q$ and $Y\mapsto F_{A_0}(Yh)$ is
nonquadratic as a germ. Then only finitely many $t\in\C^\times$
admit a complex shift satisfying \eqref{x:eq:radial}. A finite
superset of these parameters is computable.
\end{theorem}

In this case the critical point at $t=0$ is isolated even though
its Hessian is singular. A bounded shift leaves a non-Gaussian
moment in the limit. For an unbounded shift, individual moments
can have arbitrarily large poles. We pass to a finite differential
system to extract a stationary branch and use its logarithmic
residues to restrict the leading direction of the shift. In the
quadratic case the critical point moves along a curve. The
obstruction then comes from the amplitude along that curve.

\subsection{Projection to the parameter line}\label{x:sec:proj}
The left sides of \eqref{x:eq:radial} lie in
$\Q(x)[t,t^{-1},\beta]$ by \eqref{x:eq:pencil} and the polynomial
bounds for the coefficients. Adjoin a variable $T$ with $tT=1$.
For Theorem~\ref{x:thm:nonquad} impose just these polynomial
equations over $\overline{\Q}$. For Theorem~\ref{x:thm:main} impose
also every conjugate equation, with the embedding acting on the
coefficients in $\Q(x)$ and fixing the variables $t,\beta$.
These additional equations hold at every rational solution. One
can equivalently expand the coefficients in a rational basis of
$\Q(x)$ and impose each coordinate equation, since the matrix of
embeddings of the basis is invertible.

If the projection to $t$ is infinite, an irreducible component of
the algebraic zero set dominates the line. A closed point of its
generic fibre gives a solution over a finite extension of
$\overline{\Q}(t)$. Take a place above $t=0$. Newton--Puiseux
gives a single formal Puiseux shift $\beta(t)$ satisfying all the
imposed equations. Poles are allowed. In the simultaneous system
the shift, including every one of its Puiseux coefficients, is
the same for every embedding.

If no such branch exists, the projection is finite. A polynomial
vanishing on that finite set has a power in the elimination ideal
by the Nullstellensatz. This power uses only finitely many equations.
Compute successive finite truncations until the elimination ideal
contains a nonzero polynomial in $t$, allowing the unit ideal.
Its roots give the required finite superset.

\subsection{A Gaussian identity}
Abbreviate the phase, the moving logarithms and the unshifted
coefficients at the base by
\[
 F=F_{A_0},\qquad L(s)=\log z_{A_0}(s),\qquad
 J_j(s)=J_j(s,0;A_0).
\]
In particular $J_0(s)=-\tfrac12\log P_{A_0}(s)$. Set $V_t=\xi(\xi-t)$.
Up to the term $F(0)/\eps$ and a constant in $\eps$, the expansion
for $A(t)$ is
\begin{equation}\label{x:eq:heat}
 \log\EE\exp\left\{
 \frac{F(Yh+\eps\beta)-F(0)-Y^2/(2\xi)}{\eps}
 +\sum_{j\ge0}\eps^j J_j(Yh+\eps\beta)\right\},
 \qquad \EE Y^2=\eps V_t/t .
\end{equation}
Here $Y$ is centered Gaussian, interpreted formally by Wick's
rule. To see the identity first take $t<\xi$ close to $\xi$ and
a fixed real shift. Averaging $Z_{A_0}(Yh,\beta;\eps)$ with
variance $\eps(\xi-t)$ multiplies each summand by
$\exp(\eps(\xi-t)(h^tm)^2/2)$, as required. Since $h^tL(0)=0$,
the expansion of $F(Yh)$ starts with the constant and the term $Y^2/(2\xi)$. Absorbing that
term into the Gaussian gives \eqref{x:eq:heat} and the constant
$\tfrac12\log(\xi/t)$.

The averaging localizes at $Y=0$. In the joint
variables $u=\eps m,Y$, the quadratic form in the negative of
the phase has blocks $A_0,h,h^t,1/(\xi-t)$ and positive Schur
complement $A(t)$. The factorial contribution to the phase is
concave, so the joint maximum at $(-\log x,0)$ has a global
quadratic upper bound after subtracting its value. The elementary
bound $\eps\log(1/(q)_m)\le\int_0^{\eps m}-\log(1-e^{-v})\,dv$
in each coordinate follows by decreasing right-endpoint sums.
It makes the part outside a fixed neighborhood exponentially
small, even with the fixed linear shift. Inside, the uniform
expansion of \cite[Lemma~3]{iso} and Gaussian integration give the
stated formal rule.
Each positive coefficient is rational in $t$ and polynomial in
$\beta$, giving continuation to the punctured parameter line.

\section{The isolated singular critical point}\label{x:sec:singular}
Write $S=M+X$. This is positive semidefinite with kernel spanned by
\[
                w=\xi G_0h,\qquad h^tw=1.
\]
For any symmetric matrix $M$ define the centered logarithmic phase
at $x$ by
\begin{equation}\label{x:eq:phi}
 \Phi(y)=-\frac12y^tMy
       +\sum_i\int_0^{y_i}\log\frac{1-x_i e^v}{1-x_i}\,dv .
\end{equation}
Here the logarithm has constant term zero. At the positive point
this formula follows by replacing the point variable by $x_i e^{y_i}$
in the saddle phase and using $M\log x=\log(1-x)$.
The Taylor expansion also makes sense at any conjugate of $x$,
since it has coefficients rational in $x$ and $M$.

At the given positive point the equation $\nabla\Phi(y)=0$ becomes
\[
 y=L(Yh)-L(0),\qquad Y=\xi h^ty.
\]
Indeed $A_0=M+\xi hh^t$ and the twist map for $A_0$ is locally
invertible. Substitution leaves $dF(Yh)/dY=Y/\xi$.
Consequently the critical point is isolated over $\C$ exactly
when $F(Yh)$ is nonquadratic.

\begin{lemma}\label{x:lem:bounded}
If $F(Yh)$ is nonquadratic, no bounded Puiseux shift at $t=0$
satisfies \eqref{x:eq:radial}. This holds for any $0\ne h\in L_x$.
\end{lemma}
\begin{proof}
Let $k\ge3$ be the first index for which
$F(Yh)-F(0)-Y^2/(2\xi)=c_kY^k+O(Y^{k+1})$ with $c_k\ne0$.
If the Puiseux shift is bounded, set
\[
 \eps=t^{k/(k-2)}z,\qquad
 Y=t^{1/(k-2)}\sqrt{z V_t}\,N,\qquad N\sim\mathcal N(0,1).
\]
After dropping constants, the coefficientwise limit of
\eqref{x:eq:heat} is
\[
 \log\EE\exp\big(c_k\xi^k z^{(k-2)/2}N^k\big).
\]
All shift-dependent terms of positive order and all higher Taylor
terms have strictly positive powers of $t$. Odd Gaussian moments
vanish, so the result is a series in $z$. It would have to be affine
by \eqref{x:eq:radial}. For even $k\ge6$ its first moment already
contradicts this. For $k=4$ and odd $k\ge5$ use the positive
variance of $N^k$. For $k=3$ the fourth cumulant is
$10395-3\cdot15^2\ne0$. This covers every finite order of contact.
\end{proof}

\subsection{An unbounded shift}
The next lemma works at one saddle at a time. At a conjugate point
we interpret the positive-order coefficients by their formal
formulas, without choosing logarithms of the point coordinates.
To see why this suffices, the centered phase \eqref{x:eq:phi} and
the amplitude divided by its nonzero constant term have Taylor
coefficients rational in the data. Gaussian contraction then
commutes with conjugation of those coefficients.

\begin{lemma}\label{x:lem:jacobi}
Let $M$ be complex symmetric, $h\in\C^n$ and $x_i\in\C\setminus\{0,1\}$.
Suppose $0$ is an isolated critical point of the germ
\eqref{x:eq:phi} over $\C$. For positive integers $e,a$ set
\[
 A=M+\delta^e hh^t,\qquad \beta=\delta^{-a}B_\delta,\qquad
 B_\delta\in\C[[\delta]]^n,\qquad B=B_0\ne0.
\]
Assume that $A+\diag(x_i/(1-x_i))$ is invertible over
$\C((\delta))$ and that the formal coefficients at $x$ satisfy
$J_j(0,\beta;A)=0$ for every $j\ge2$. Then
$R_\delta=2\delta^{2a}J_1(0,\beta;A)$ has no pole at zero.
Writing $R=R_0$, there is a vector of Puiseux series $y(z)$ of
strictly positive order (allowing zero components) satisfying
\[
 \nabla\Phi(y(z))+zB=0,\qquad B^ty(z)=Rz.
\]
\end{lemma}

\begin{proof}
Put $\eps=\delta^a z$ and
\[
 S_\delta(y,z)=\Phi(y)-\tfrac12\delta^e(h^ty)^2+zB_\delta^t y.
\]
After removal of the constant factors in the phase and the linear
shift, the formal saddle integral with insertion $f$ is
\[
 I(f)=(2\pi\eps)^{-n/2}
    \int f(y)\exp\big(S_\delta(y,z)/\eps\big)\,
       W(y,\eps)\,dy .
\]
Here $W$ is the ordinary formal amplitude from the factorials,
a unit in $\C[[y,\eps]]$ with leading coefficient
$\prod_i(1-x_i e^{y_i})^{-1/2}$. Either choice of each constant
square root leads to the same normalized expansion. Scalar factors depending only
on $\eps$ are included in $W$ so the positive logarithmic
coefficients of $I(1)$ in $\eps$ are the $J_j$. Thus the coefficient
of $z^j$ in $\log I(1)$ is $\delta^{aj}J_j$ for $j\ge1$. The integral
means the Wick expansion at $y=0$, with its nonsingular Gaussian
over $\C((\delta))$. The term $zB_\delta^ty/\eps$ belongs to
the linear shift in that expansion. No convergent integral for
the singular matrix is used.

Set $\mathcal R=\C[[\delta,z]]$, $\mathcal U=\mathcal R[[y]]$,
and $L(f)=I(f)/I(1)$. This defines an $\mathcal R$-linear map
$\mathcal U\to\C((\delta))[[z]]$ with $L(1)=1$. Indeed, after scaling
$y=\sqrt{\eps}\,Y$ only finitely many monomials of $f$ contribute
to each coefficient of $z$. In fact, at order $z^j$ the degree
of any contributing monomial of the insertion in $y$ is at most
$2j$, since the interaction
terms beyond the quadratic phase gain a positive power of
$\sqrt z$. Odd powers of $\sqrt z$ vanish by parity.
In particular no choice of a square root of the determinant is
needed in the ratio. The Gaussian integration by parts identities
give
\begin{equation}\label{x:eq:parts}
 L\big((\partial_i S_\delta) f+
       \delta^a z(\partial_i f+f\,\partial_i W/W)\big)=0.
\end{equation}
After the substitution $\eps=\delta^a z$, write
$\partial_z W$ for the derivative at fixed $y$.
Since $\delta^a z^2\partial_z\log I(1)=R_\delta z^2/2$,
differentiation gives
\begin{align*}
 \delta^a z^2\partial_z L(f)&=L(\mathcal D f),\\
 \mathcal D f&=\delta^a z^2\partial_z f+
 \left(z\partial_z S_\delta-S_\delta-\tfrac12 R_\delta z^2
         +\delta^a z^2\frac{\partial_z W}{W}
         -\tfrac n2\delta^a z\right)f .
\end{align*}
Both identities hold coefficientwise. In the second, differentiating
after the Gaussian rescaling produces an extra Euler derivative in
$Y$, which the first identity removes. Equivalently one uses that
the formal integral of $\sum_i\partial_{y_i}(y_i f W
e^{S_\delta/\eps})$ is zero. If $R_\delta$ has a pole the displayed
identity is read after multiplying through by a power of $\delta$.

\smallskip\noindent\emph{A finite set of insertions.}
Choose a basis $f_1=1,f_2,\ldots,f_d$ of
$\C[[y]]/(\partial_i\Phi)$ represented by monomials. This space
is finite-dimensional by isolation. Every $L(f)$ for
$f\in\mathcal U$ is a linear combination of the $L(f_i)$ over
$\mathcal R$. To see this, reduce $f$ first modulo $(\delta,z)$
and write its residue as a combination of the basis plus
$\sum_i(\partial_i\Phi)g_i$. Replace the latter terms by the
expressions inside \eqref{x:eq:parts} applied to $g_i$. The remainder belongs to
$(\delta,z)\mathcal U$. Apply the same operation to the coefficients
of every successive total degree in $\delta,z$. The resulting
series converge in $\mathcal U$ for the $(\delta,z)$-adic topology,
and the operators inside \eqref{x:eq:parts} are continuous for that topology.
This gives an exact identity of insertions before applying $L$.
In particular this step needs no uniform bound on the poles of
the moments. The moment vector may have poles at $\delta=0$.

We will reduce the differential equation satisfied by this vector. To do so we first allow for a possible pole of $R_\delta$.
Let $b\ge0$ be the least integer such that
$\delta^bR_\delta$ is regular. Write $\partial=\delta^{a+b}
z^2\partial_z$ and $U=(L(f_i))_i$. Reduce $\delta^b\mathcal Df_i$
by the preceding operation to obtain
\[
                    \partial U=NU,\qquad N\in M_d(\mathcal R).
\]
Modulo $\delta$, \eqref{x:eq:parts} becomes multiplication by
$\partial_i S_0$. The basis $f_i$ is a free basis over
$\C[[z]]$ of
\[
 \mathcal J=\C[[y,z]]/(\partial_i S_0).
\]
Indeed it generates by the same reduction, and $z$ is a
non-zero-divisor because $(\partial_1 S_0,\ldots,\partial_n S_0,z)$
is a system of parameters in a regular local ring, hence a
regular sequence \cite{stacks}. Reducing any relation modulo $z$ and dividing
successively by $z$ proves independence. Thus $N\bmod\delta$
represents, in row convention, multiplication on $\mathcal J$ by
\[
 P=\begin{cases}
  -\tfrac12(\delta^b R_\delta)|_{\delta=0}\, z^2, & b>0,\\
  z\partial_z S_0-S_0-\tfrac12 R z^2, & b=0.
 \end{cases}
\]

\smallskip\noindent\emph{Why this multiplication is singular.}
The ring $\mathcal O=\mathcal R_{(\delta)}$ is a discrete valuation
ring with residue field $\C((z))$. It embeds in
$\C((\delta))((z))$, the field in which we take the moments.
The derivation $\partial$ sends $\mathcal O$ into $\delta\mathcal O$.
Define the row operator $\mathcal P(r)=\partial r+rN$. Let
$\mathcal V$ be the saturated submodule of $\mathcal O^d$
spanned by the rows $\mathcal P^j(e_1^t)$ for $j\ge1$, where
$e_1^t=(1,0,\ldots,0)$. In other words, take their span over
the fraction field and intersect it with $\mathcal O^d$.
It is stable under $\mathcal P$ by the product rule, since both the fraction-field span
and the lattice $\mathcal O^d$ are stable.
Every row in $\mathcal V$ kills $U$, because
$\mathcal P(r)U=\partial(rU)$ and $e_1^tU=1$.
In particular $e_1^t\notin\mathcal V$.

If $N\bmod\delta$ were invertible over $\C((z))$, the operator
on the free quotient $\mathcal O^d/\mathcal V$ would be invertible
after reduction modulo $\delta$. Indeed saturation makes
$\mathcal V$ a direct summand, and modulo $\delta$ the operator
is just multiplication by the reduced matrix. It preserves the
reduced subspace, so it is invertible on the quotient. Yet the
nonzero class of $e_1^t$ is killed by the operator. Dividing this
class by the largest possible power of $\delta$ gives a nonzero
class after reduction still killed by it, since
$\partial\delta=0$. This contradiction proves singularity.
For $b>0$ the element $P$ is a nonzero scalar over $\C((z))$ by
minimality of $b$, giving an invertible multiplication. Hence $b=0$.

Consequently $P$ is a nonunit in the finite algebra
$\mathcal J\otimes_{\C[[z]]}\C((z))$. A maximal ideal containing
it gives a point over a finite extension of $\C((z))$, hence a
Puiseux solution of $\nabla_y S_0=0$ and $P=0$. Each $y_i$ is
integral over $\C[[z]]$ and nilpotent modulo $z$, so its value
has positive order or is zero. Along this branch put
$F(z)=S_0(y(z),z)$. Stationarity gives $F'=B^ty(z)$, and
$P=0$ gives $zF'-F=Rz^2/2$. Thus $F=Rz^2/2+cz$ with $c=0$
because $y(0)=0$. This proves the claim.
\end{proof}

\subsection{An arithmetic obstruction to the limiting branch}

The direction $B$ in Lemma~\ref{x:lem:jacobi} need not be rational.
We allow a separate torus coordinate for each element of a rational
basis of its entries. Symmetry of the matrix then lets us use
the single equation $B^ty(z)=Rz$ in all the torus directions.

\begin{lemma}\label{x:lem:residue}
Let $M$ be rational symmetric, $0<x_i<1$, and
$M\log x=\log(1-x)$. Suppose that $0$ is an isolated critical
point of the phase $\Phi$ in \eqref{x:eq:phi}.
If a Puiseux branch through $0$ satisfies
\[
 \nabla\Phi(y(z))+zB=0,\qquad B^ty(z)=Rz
\]
with $B\in\C^n$ and $R\in\C$, then
\[
 B\in\operatorname{span}_{\C}
   \{v\in\Q^n:v^t\log x=0\}.
\]
\end{lemma}
\begin{proof}
We can assume $B\ne0$. Write $B=P\alpha$ with
$P\in M_{n,r}(\Q)$ and $\alpha_1,\ldots,\alpha_r$ a
$\Q$-basis of the span of the entries of $B$.
Put $U_j=\exp(\alpha_j z)$ and $X_i=x_i\exp(y_i(z))$.
The stationary equations, after clearing denominators, are the
monomial equations
\[
      (1-X_i)^N=\prod_l X_l^{NM_{il}}\prod_j U_j^{-NP_{ij}},
\]
where $N$ is a common positive denominator of $M$ and $P$. Here we used
$M\log x=\log(1-x)$. The $U_j$ are algebraically independent
over $\C$, since distinct monomials give exponentials with
distinct exponents, linearly independent by the Vandermonde
determinant.

We claim that the subfield $K=\C(U,X)$ of the Puiseux field is
finite over $\C(U)$. Consider the irreducible variety defined by
all polynomial relations among these series, restricting to the
open set where the $X_i,1-X_i,U_j$ are units. It contains
$(U,X)=(\mathbf 1,x)$ by evaluation at zero. Its fibre at
$U=\mathbf 1$ is isolated at this point. Indeed, taking local
logarithms in the displayed monomial equations gives exactly
$\nabla\Phi=0$ in that fibre, since all constants agree at $x$.
Cutting by the $r$ equations $U_j=1$ lowers the local dimension
by at most $r$. Thus the variety has dimension at most $r$.
Algebraic independence gives the reverse inequality and proves
the claim.

Write $D_j$ for the unique extension to $K$ of
$U_j\partial/\partial U_j$. These derivations commute by
separability. The derivation $D=\sum_j\alpha_jD_j$ agrees
on $K$ with differentiation of the Puiseux series in $z$, since
this holds on $\C(U)$ and the extension is algebraic. Its constants
are therefore precisely $\C$. Write $D_j\log X$ for the vector of
logarithmic derivatives $(D_jX_i/X_i)_i$, and similarly for $D$.
We have $B^t D\log X=R$, whence
\[
       c_j=B^tD_j\log X\in\C
\]
by commutation and differentiation of this last constant $R$.
With $P_j$ the $j$th column of $P$, put
$H_X=M+\operatorname{diag}(X_i/(1-X_i))$. Differentiation of
the monomial equations gives
\[
 H_X D_j\log X=P_j,\qquad H_X D\log X=B.
\]
Thus $c_j=P_j^tD\log X$ by symmetry. This step needs no
invertibility assumption on $H_X$.

Fix $j$ and take a place above $U_j=0$, viewing $K$ as a
one-variable function field over $\C(U_i:i\ne j)$. Write
$m=\operatorname{ord} X$, $n'=\operatorname{ord}(1-X)$ and
$k=\operatorname{ord}U_j>0$. The monomial equations and
the logarithmic differential identity in the variable $U_j$ give
\[
       n'=Mm-kP_j,\qquad B^t m=k c_j .
\]
For the second equality, take residues of
$B^t\mathrm d\log X=c_j\,\mathrm d\log U_j$ relative to the
constant field $\C(U_i:i\ne j)$. One can equally take a local
parameter after extending this constant field to its algebraic
closure.

Now consider $f=\prod_i(1-X_i)^{m_i}X_i^{-n'_i}$. Since
$D\log(1-X)=M D\log X-B$, we have
\[
 D\log f=kP_j^tD\log X-m^tB=k c_j-m^t B=0.
\]
Hence $f\in\C^\times$. At the chosen place every factor has
residue one unless $X_i$ has a pole. At a pole $m_i=n'_i$, and
the factor has residue $(-1)^{m_i}$. Consequently $f=\pm1$.
Evaluation at $z=0$ gives a positive number, so $f=1$. Taking
real logarithms there yields
\[
 0=m^t\log(1-x)-(n')^t\log x=kP_j^t\log x .
\]
This holds for every $j$. Since the columns $P_j$ are rational
and $B=P\alpha$, it proves the assertion.
\end{proof}

\begin{proof}[Completion of the proof of Theorem~\ref{x:thm:nonquad}]
If $\beta$ has a pole, take a common uniformizer $t=\delta^e$
and write $\beta=\delta^{-a} B_\delta$ as in
Lemma~\ref{x:lem:jacobi}. Lemma~\ref{x:lem:residue} gives $B\in\C h$.
On the other hand the stationary branch satisfies
\[
        Sy(z)=zB+O(y(z)^2),\qquad B^ty(z)=Rz .
\]
If its order is less than one, the initial vector is a nonzero
multiple of $w$ by the first equation, and is perpendicular to $B$
by the second. If its order is at least one, the coefficient of $z$
in the first equation gives $B\in\operatorname{im}S$. Either way
$w^tB=0$. Since $w^th=1$, this contradicts $B\ne0$. The bounded
case was excluded above. The projection argument finishes the proof.
\end{proof}

\section{Rational parametrizations of the quadratic curves}\label{x:sec:curves}

We return to size three and allow any rational direction $0\ne h\in L_x$.
We drop the assumption $\xi\in\Q$ for the moment. The following
assertion concerns one chosen line of matrices, even when additional
matrices have the same point.

\begin{proposition}\label{x:prop:quad}
Let $A_0$ be rational symmetric positive definite of size three.
For any $0\ne h\in L_x$ suppose that $F_{A_0}(Yh)$ is quadratic.
Then $\xi$ is rational.
The projection of the simultaneous conjugate equations
\eqref{x:eq:radial} to $t\in\C^\times$ is finite with a computable
finite superset, unless the positive definite part of the pencil
is, up to permutation, one of the following lines of matrices.
\begin{enumerate}
\item $B_{\gamma,\ell,\rho}$ with fixed rational $\gamma,\ell$
and varying $\rho$,
\item $T_\rho$ or $T_\rho^{-1}$ with varying $\rho$.
\end{enumerate}
The parameter ranges are the real intervals given by the inequalities
defining $\Exc$.
\end{proposition}

We prove the proposition in this and the following section.
By Theorem~\ref{l:class}, a permutation and a rational rescaling
of $h$ give one of two models. Write $k=(a,-b,d)^t$ primitive
integral with $a,b>0$. With $\rho>0$ rational the models are
\begin{align*}
 \text{I.}\quad & A_0=D_\gamma+\rho kk^t,\qquad h=k,\\
 \text{II.}\quad & A_*=E+\rho kk^t,\qquad
 (A_0,h)=(A_*,k)\quad\text{or}\quad(A_*^{-1},-A_*^{-1}k).
\end{align*}
Indeed, replacing $h$ by $u h$ for $u\in\Q^\times$ divides
$\xi$ and $t$ by $u^2$ while preserving $M$ and the pencil. Inversion in I gives another
matrix of type I by the rank-one inverse formula. The directions
are rational in the indicated normalizations, and the first diagonal
entry of the direct form gives $\rho$ after division by $a^2$.
The entry $(3,3)$ then gives $\gamma\in\Q$ in I.
In either direct model $\xi=\rho$ by the quadratic identity of
Theorem~\ref{l:class}. In the inverse model of II put
$\alpha=k^tE^{-1}k$. The determinant quotient
$1+\rho\alpha=\det A_*/\det E$ is negative. Here
\[
 h=-\frac{E^{-1}k}{1+\rho\alpha},\qquad
 \xi=-\rho(1+\rho\alpha),\qquad M=E^{-1}.
\]
Indeed, if $X_*$ denotes the diagonal matrix of odds at the direct
point, then $X=X_*^{-1}$. The direct formula $\xi_*=\rho$ makes $E+X_*$ singular. So is
$E^{-1}+X_*^{-1}=E^{-1}(E+X_*)X_*^{-1}$. The rank-one inverse formula gives
$A_*^{-1}-E^{-1}=-\rho(1+\rho\alpha)hh^t$, so uniqueness of the
determinant root proves the formulas. They also show that $\xi$ is
rational in the original normalization of $h$. The inverse case
will be treated at its own saddle.
The determinant inequalities imply respectively
\begin{equation}\label{x:eq:inequalities}
         d^2<2ab\gamma,\qquad (a-b-2d)^2<4ab.
\end{equation}
Indeed, in each direct form the determinant of the base is
negative, and the coefficient of $\rho$ in the determinant is
$2ab\gamma-d^2$ or $4ab-(a-b-2d)^2$, respectively.

\subsection{I. A complementary pair}
Let $1-z_\gamma=z_\gamma^\gamma$ with $0<z_\gamma<1$.
The point on the line is $(r,1-r,z_\gamma)$, where
\[
 R(r)=r^a(1-r)^{-b}z_\gamma^d=\exp(Y/\rho),\qquad
 P_{A_0}(Yh)=\rho[a(1-r)+br]^2[\gamma(1-z_\gamma)+z_\gamma].
\]
These formulas follow from the point equations and the determinant
of the rank-one perturbation. We exclude $a=b$ from now on in I,
as it gives $B_{\gamma,d/a,\rho a^2}$ at the base and the entire
first exceptional line upon varying $t$ in \eqref{x:eq:pencil}.
There is a critical point $r_*=a/(a-b)$ of $R$ outside
$\{0,1,\infty\}$. The derivative of $J_0(Yh)$ with respect to $r$
has a pole there.

A twist in the third variable satisfies the exact identity
\begin{equation}\label{x:eq:scalar}
 F(Yh+s e_3)=C+Y^2/(2\xi)+F_\gamma(s),\qquad
 F_\gamma'''(0)=
 -\frac{z_\gamma}{(1-z_\gamma)^2
       (\gamma+z_\gamma/(1-z_\gamma))^3}\ne0,
\end{equation}
where $F_\gamma$ denotes the scalar phase. Replace
$z_\gamma$ by the scalar point at twist $s$ and solve for $r$
with $k^t\log z=Y/\rho$. This gives both first derivatives of
the asserted identity. Its constant follows from dilogarithm
reflection at $Y=s=0$.

\subsection{II. A curve with three varying coordinates}
Write $c=a-b-2d$, $e=b-a+d$ locally in this case. Put
\[
 Q=1+r+r^2,\; z_*=\left(\frac{r(1+r)}Q,\frac{1+r}Q,
                     \frac{Q}{(1+r)^2}\right)^t,\quad
 R(r)=r^a(1+r)^c Q^e,\quad P(r)=r(1+r)Q\,\frac{R'(r)}{R(r)}.
\]
The direct point is $z_*$ with $R(r)=\exp(Y/\rho)$.
The inverse point is $1-z_*$ with the same $r$ because the twist
transforms by $s\mapsto-A_*^{-1}s$. In particular
$\log(1-z_*)=E\log z_*$. Expanding the direct determinant gives
\[
 P_{A_*}(Yk)=\frac{\rho P(r)^2}{(1+r)^2Q^2},\qquad
 P_{A_*^{-1}}(-YA_*^{-1}k)=\frac{P_{A_*}(Yk)}{\det A_*}.
\]
The second identity follows by factoring the diagonal matrix
of odds and $A_*$ from the direct determinant.

Let $r_0$ be the positive solution of $R(r_0)=1$. It belongs
to $\Q(x)$ in both orientations, as the ratio of the first two
direct coordinates. If $r_0=m/n$ in lowest positive terms, then
\[
                   m^a(m+n)^c(m^2+mn+n^2)^e=n^b .
\]
The four bases are pairwise coprime. Since $a,b>0$ we obtain
$m=n=1$, hence $2^c3^e=1$. Thus $c=e=0$, or equivalently
$a=b$ and $d=0$. This is exactly the second exception. Indeed
after rescaling we have $k=(1,-1,0)^t$ and
\[
  T_\rho=E+\rho kk^t,\qquad
  T_\rho^{-1}=E^{-1}+\frac{\rho}{4(\rho-1)}kk^t .
\]
As $\rho>1$ varies the latter coefficient ranges over $(1/4,\infty)$,
precisely the positive definite part of that line. We may therefore
assume that $r_0$ is irrational. No distinctness hypothesis on the
coordinates of $x$ was used here.

Outside this excluded case $P$ has a root away from
$0,-1,\infty$ and the zeros of $Q$. Indeed
\[
 P=a(1+2r)+br^2(r+2)+dr(r-1),\qquad
 P\bmod Q=-e(2r+1).
\]
If $e=0$ use $P=(a+br)Q$ with $a\ne b$. Otherwise all roots
would have to be $-1$ if the assertion failed. Comparing
coefficients with $b(1+r)^3$ rules this out. At any such root
the derivative of $J_0(Yh)$ with respect to $r$ has a pole.

\subsection{Two properties of the moving logarithms}
In I let $V=\operatorname{span}_{\C}\{h,e_1\}$ and in II take
$V=\C^3$. Put $\mathcal L(Y)=L(Yh)-L(0)$. For $B\in V$ write
$U(Y)=B^t\mathcal L(Y)$. The scalar derivative $U'(Y)$ is
rational in $r$ and algebraic over $\C(\exp(Y/\rho))$. In I
the active logarithms are $\log r,\log(1-r)$, and in II they
are an invertible linear combination of
$\log r,\log(1+r),\log Q$. In the inverse orientation this
combination is further multiplied by $E$, which is invertible.
In each case independence modulo constants follows by taking
residues of the logarithmic differentials. In I the projection
of $V$ to the first two coordinates is an isomorphism.

\begin{lemma}\label{x:lem:log}
For either curve the following assertions hold.
\begin{enumerate}
\item If $U'(Y)$ is algebraic over $\C(Y)$, then $B\in\C h$.
\item For $B\ne0$, some embedding of $\Q(x)$ gives
$U'(0)\ne0$ or $U''(0)\ne0$. In this assertion $B$ is held fixed
and the embedding acts only on the Taylor coefficients of
$\mathcal L$.
\end{enumerate}
\end{lemma}
\begin{proof}
If $U'$ were nonconstant, the algebraic relation with
$\exp(Y/\rho)$ would make that exponential algebraic over
$\C(U')$ and hence over $\C(Y)$ under the first hypothesis.
This contradicts independence of exponentials with distinct
exponents over $\C[Y]$, for example by growth on the real axis.
Thus $U'$ is constant. Since $h^t\mathcal L(Y)=Y/\xi$,
independence of the logarithms gives the first assertion.

The numerator of $dU/dr$ over $r(1-r)$ in I has degree at most
one. In II use denominator $r(1+r)Q$ and degree at most three.
The numerator is nonzero for $B\ne0$. All conjugates of $r_0$
are ordinary points of the parametrization with nonzero derivative of $R$
in the respective embeddings, by the nonzero saddle determinant.
Here $r_0=r(0)$ also in I. Simultaneous vanishing of both derivatives
would give a double zero of this same numerator at each such point.
In I one point suffices for a contradiction. In II there are at
least two by irrationality. The use of one fixed numerator explains
the simultaneous conjugate equations.
\end{proof}

\section{Shifts on the two curves}\label{x:sec:scales}
We work throughout with a putative common Puiseux solution of the
radial equations and their conjugates. In \eqref{x:eq:heat} we may
discard any constant and any term linear in the new expansion
variable $z$. After every substitution $\eps=t^\lambda z$ with rational $\lambda>0$, each
coefficient of a Puiseux power of $t$ in the logarithm must be
affine in $z$. Equalities of this kind are coefficientwise. They
do not assert convergence of the radial series.

We give the formal Gaussian calculation used to keep track of a
shift with a pole. All exponents in $t$ may be taken in a single
fractional power series ring.

\begin{lemma}\label{x:lem:tree}
Let $\nu=t^p$, $p>0$, and let $W$ be a nonzero Puiseux series of
nonnegative order. Let $U_t(Y,z)$ and $D_t(Y,z)$ be series in $Y,z$
regular in fractional powers of $t$. For a centered Gaussian of
variance $\nu Wz$ one has
\begin{align}
 \log\EE\exp\{U_t(Y,z)/\nu+D_t(Y,z)\}
 &=
 \nu^{-1}\left(U_t(y,z)-\frac{y^2}{2Wz}\right)+D_t(y,z)
 \notag\\[-2pt]
 &\quad-\tfrac12\log(1-Wz\,U_t''(y,z))+O(\nu),\label{x:eq:tree}\\
 &\hspace{-1cm}y=Wz\,U_t'(y,z),\qquad y(0)=0.\notag
\end{align}
Primes here are $Y$-derivatives. The error divided by $\nu$ has
regular coefficients in $t$. Scalar exponentials independent of
$Y$ are understood to be extracted before expansion.
\end{lemma}
\begin{proof}
The last equation determines $y$ recursively with $y\in(Wz)$.
Translate the Gaussian to $y$ and combine the quadratic terms.
The linear term cancels, the variance becomes
$\nu Wz/(1-Wz U_t''(y,z))$, and its normalization supplies the
logarithm in \eqref{x:eq:tree}. The translation is the formal Gaussian
identity obtained by completing the square for an exponential
linear in $Y$ and differentiating to insert powers of $Y$.
It applies by $z$-adic expansion since $y=O(Wz)$.
In the remaining expectation, terms from $U_t$ have degree
$m\ge3$ in the centered variable and carry a factor
$\nu^{m/2-1}$ after scaling. Those from $D_t$ have degree
$m\ge1$ and carry $\nu^{m/2}$. The terms with an odd total number
of Gaussian factors vanish. Thus every nonconstant correction is
divisible by $\nu$, with no negative power of $W$. Only finitely
many products occur at each order of $z$.
\end{proof}

\subsection{Separating the third shift}
Write $\beta=b+v e_3$ with $b\in V$ in I, and take $b=\beta$,
$v=0$ in II. Let $p$ be the pole order of $b$, or zero if it is
bounded, and similarly let $s$ be the nonnegative pole order of
$v$. For $\eps=t^\lambda z$ with $\lambda>\max(p,s)$ write
\[
 U_t(Y,z)=t^p\left(
 \frac{F(Yh+\eps v e_3+\eps b)-F(Yh+\eps v e_3)}{\eps}
                  -b^t L(0)\right),\qquad
 D_t(Y,z)=\sum_{j\ge0}\eps^j J_j(Yh+\eps\beta).
\]
Both are regular in fractional powers of $t$ and at every such
order are polynomials in $z$ with coefficients analytic in $Y$.
Their limits are $U(Y)=B^t\mathcal L(Y)$ with
$B=(t^p b)|_{t=0}$, and $J_0(Yh)$, respectively.
By \eqref{x:eq:scalar} the remaining part of \eqref{x:eq:heat},
modulo affine functions of $z$, is exactly
\[
 H_t(z)=\sum_{j\ge3}\frac{F_\gamma^{(j)}(0)}{j!}
                    \eps^{j-1}v^j
\]
in I and is zero in II. Thus the full expression to be tested is
\begin{equation}\label{x:eq:split}
 H_t(z)+\log\EE\exp\{t^{-p}U_t(Y,z)+D_t(Y,z)\},
 \qquad \EE Y^2=t^{\lambda-1}V_t z .
\end{equation}
All uses of these formulas at another embedding are formal.
Derivatives of $F$ of order at least two and of $J_0$ of positive
order are algebraic at the base point, and the same holds for
$J_j$, $j\ge1$, and their derivatives. The constant logarithms
have been removed or can be removed before conjugating. The
identities along the curve therefore continue as Taylor identities
at each conjugate without choosing a global logarithm.

We first claim
\begin{equation}\label{x:eq:passive}
                         s\le p+2/3 .
\end{equation}
Otherwise choose $\lambda=(3s-p)/2>1+p$, which is also greater
than $s$. In $t^p H_t(z)$ the cubic term tends to a nonzero
multiple of $z^2$ by \eqref{x:eq:scalar}. Each successive term has
order at least $\lambda-s$ higher. For $p>0$ apply
Lemma~\ref{x:lem:tree} with $W=t^{\lambda-1-p}V_t\to0$.
The logarithmic expectation multiplied by $t^p$ tends to
$U(0)=0$, since $y=O(Wz)$. For $p=0$ the variance tends to zero
directly and only a constant survives. Neither can cancel the
quadratic term. This proves \eqref{x:eq:passive}.

Henceforth take $\lambda=1+p$. We have $t^p H_t(z)\to C_2 z^2$
where $C_2=0$ unless $s=p+2/3$, and at each fixed order in $t$
the contribution of $H_t$ is polynomial in $z$. The latter
assertion uses $\lambda-s>0$ and will also be used for terms of
lower pole order.

\subsection{The leading direction of a pole}
Suppose $p>0$, so $B\ne0$. By Lemma~\ref{x:lem:tree} with $W=V_t$,
the limit of $t^p$ times \eqref{x:eq:split} is
\[
 C_2z^2+T(z),\qquad T(z)=U(y_*)-\frac{y_*^2}{2\xi^2z},
 \qquad y_*=\xi^2z U'(y_*).
\]
If $U'(0)\ne0$ at any embedding, work there. Since $T$ is a
polynomial of degree at most two and
\[
                     T'(z)=\frac{y_*^2}{2\xi^2z^2},
\]
the series $y_*$ is algebraic and has nonzero linear term.
Its local inverse is algebraic too. The stationary equation makes
$U'(Y)$ algebraic over $\C(Y)$, so Lemma~\ref{x:lem:log} forces
$B\in\C h$. The same independence of logarithmic differentials
used in that lemma applies at the conjugate point. The line
$\C h$ is unchanged.

Suppose instead $U'(0)=0$ at every embedding. Choose one with
$U''(0)\ne0$ by Lemma~\ref{x:lem:log}. Then $y_*=0$. At each
positive fractional order in $t$ the stationary equation in
\eqref{x:eq:tree} determines the next coefficient of $y$ by division
by $1-\xi^2 z U''(0)$. All those coefficients are rational functions
of $z$ by induction, since the coefficients of $U_t$ are polynomial
in $z$ before substitution. In the coefficient of $t^0$ in the
unscaled logarithm, the action term is therefore rational, the
amplitude contributes a constant, and $H_t$ contributes a polynomial.
There remains
\[
                         -\tfrac12\log(1-\xi^2 z U''(0)).
\]
Its derivative has a nonzero residue, whereas a rational derivative
has none. This contradicts affinity in $z$.

\subsection{Removing the leading direction exactly}
We are left with $B$ a nonzero multiple of $h$. Choose a fixed
complement to $\C h$ in $V$ and decompose $b=\mu h+b'$ accordingly.
Let $p'<p$ be the nonnegative pole order of $b'$, set to zero
when bounded. Replace $Y$ in the argument of $F$ and $J_j$ by
$Y+\eps\mu$. Since $F(Yh)=F(0)+Y^2/(2\xi)$, completing the
square in \eqref{x:eq:heat} extracts only the affine term
$\eps\mu^2/(2t)$ and changes the Gaussian mean to
\[
                m_t=\frac{\xi\eps\mu}{t}
                \longrightarrow \kappa z,\qquad \kappa\ne0.
\]
Indeed the extra exponential before translation is
$\exp(\mu Y/\xi+\eps\mu^2/(2\xi))$ in the original variable.
The variance stays $t^p V_t z$. The remaining shift is
$b'+v e_3$, the scalar term $H_t$ is unchanged, and the functions
inside the centered expectation are now evaluated at $Y+m_t$.

If $p'>0$ apply \eqref{x:eq:tree} with $\nu=t^{p'}$,
$W=t^{p-p'}V_t$ and with $b'$ replacing $b$ in the definition
of the potential (using prefactor $t^{p'}$). Since $W\to0$,
the coefficient of $t^{-p'}$ in the logarithm is, up to a
polynomial in $z$,
\[
                 B'^t\mathcal L(\kappa z),\qquad
                 B'=(t^{p'}b')|_{t=0}\ne0.
\]
Thus this function must be polynomial. Lemma~\ref{x:lem:log} then
puts $B'$ on the excluded line $\C h$, a contradiction.
If $p'=0$, the vanishing variance directly gives at order $t^0$,
up to a polynomial, the function
\[
                  b'_0{}^t\mathcal L(\kappa z)+J_0(\kappa z h).
\]
This cannot be polynomial either. Continue in the $r$-plane to
a critical point of $R$ outside the marked set found in Section~\ref{x:sec:curves},
avoiding the marked points of the logarithms and the other critical
points. There $z=(\rho/\kappa)\log R$ and all moving logarithms
have locally regular branches. The derivative of $J_0$ with respect
to $r$ has a pole. This is impossible for the derivative of a
polynomial in $z$. We have proved $p=0$.

\subsection{The even part of the amplitude}\label{x:sec:even}
Since $p=0$, the part of the shift in $V$ tends to $b_0$.
In I the third component in the decomposition can still have
pole order up to $2/3$. Put
\[
 \mathcal A(Y)=\exp\{b_0^t\mathcal L(Y)+J_0(Yh)\}.
\]
Taking the coefficient of $t^0$ in \eqref{x:eq:split} now gives
\begin{equation}\label{x:eq:even}
 \frac{\EE\mathcal A(\xi\sqrt z\,N)}{\mathcal A(0)}
          =\exp(\lambda_1 z-C_2z^2),\qquad N\sim\mathcal N(0,1)
\end{equation}
for some $\lambda_1\in\C$. The even part of $\mathcal A$ is
therefore entire. Indeed its coefficient of $Y^{2j}$ is
$\mathcal A(0)$ times the coefficient of $z^j$ on the right
divided by $\xi^{2j}(2j-1)!!$. In II, $C_2=0$ and the even part
is precisely $\mathcal A(0)\cosh(\sqrt{2\lambda_1}\,Y/\xi)$.

\subsection{The complementary curve}\label{x:sec:compcrit}
After interchanging the first two coordinates and reversing $h$
if necessary, take $a>b$. The amplitude is a nonzero constant times
\[
          \frac{r^u(1-r)^v}{a(1-r)+br}
\]
with possibly complex $u,v$. The rational map $R$ has only one
critical point above $\C^\times$, namely $r_*=a/(a-b)$, and
\[
              |R(r_*)|=\frac{a^a}{b^b(a-b)^{a-b}}\,z_\gamma^d .
\]
This number is different from one. For $\gamma=m/n\ne1$ in lowest
terms, $z_\gamma^m=(1-z_\gamma)^n$ makes $z_\gamma$ an algebraic
unit, since the polynomial has leading and constant coefficients
equal to $\pm1$. A positive rational unit is one, whereas the
rational prefactor is strictly greater than one. For $\gamma=1$
we have $z_\gamma=1/2$. Write $a=gA$, $b=gB$ with coprime $A,B$.
Equality would force
$[A^A/(B^B(A-B)^{A-B})]^g=2^d$ with $d>0$.
The three bases are pairwise coprime, so $B=A-B=1$, $A=2$
and $d=2g$. This contradicts the strict first inequality of
\eqref{x:eq:inequalities}.

Continue the first inverse branch from $r_0$ along a path to $r_*$
which, except at the endpoint, avoids the fibres of $0,\infty$,
$R(r_*)$ and $1/R(r_*)$. Such a path exists since only finitely
many points are removed. Continue $Y=\rho\log R(r)$ along it.
The second inverse branch over $1/R(r)$ stays regular, including
at the endpoint, since the reciprocal critical value differs from
the critical value. Its amplitude remains finite. The first has
a pole at $r_*$ and $Y$ has a finite limit. This contradicts the
entire even part from \eqref{x:eq:even}.

\subsection{The three-coordinate curve and its critical values}

The following argument allows arbitrary complex exponents in the
amplitude. In particular, it makes no assumption that continuation
along a loop preserves the branches of those powers.

\begin{lemma}\label{x:lem:criticalE}
Let $a,b>0$ and $d$ be integers, put
\[
 c=a-b-2d,\qquad e=b-a+d,\qquad c^2<4ab,
 \qquad Q(r)=1+r+r^2,
\]
and write
\[
 R(r)=r^a(1+r)^cQ(r)^e,\qquad
 P(r)=r(1+r)Q(r)\frac{R'(r)}{R(r)}
     =a(1+2r)+br^2(r+2)+dr(r-1).
\]
For complex $u,v,w$ let
\[
        M(r)=\frac{r^u(1+r)^v Q(r)^w}{P(r)} .
\]
Let $r(y)$ denote the positive inverse of $y=\log R(r)$, with
the powers in $M$ initially defined by real logarithms. If for
some $\lambda\in\C$ the germ at zero satisfies
\[
 M(r(y))+M(r(-y))=2M(r(0))\cosh(\lambda y),
\]
then $a=b$ and $d=0$.
\end{lemma}

\begin{proof}
We have $b=a+c+2e$. On the positive axis the logarithmic derivative
is positive because
\[
 2P(r)=(1+r)\big(a(2+r)+br(1+2r)\big)+c r(1-r).
\]
Indeed $|c|<2\sqrt{ab}$ and
$a(2+r)+br(1+2r)\ge 2\sqrt{ab\,r(2+r)(1+2r)}>2\sqrt{ab}\,r$. Thus $R$ increases from zero to infinity.

\smallskip\noindent\emph{Pairing critical values.}
Consider the normalization $C$ of the irreducible component of
$R(r)R(s)=1$ containing the positive germ $(r(y),r(-y))$.
Both projections have the same degree $D$, by taking degrees in
this identity. Let $S$ consist of the points of the $r$-sphere
where $R$ is finite and nonzero. If $ce\ne0$, the three roots
of $P$, counted with multiplicity, are exactly the critical
points in $S$, with multiplicity equal to local degree minus one.
If $c=0$ the factor $1+r$ of $P$ is extraneous, and if $e=0$
the factor $Q$ is extraneous. We treat these last two cases
separately below, since powers in the numerator might then have
zeros or singularities at these extraneous roots.

First suppose $ce\ne0$. On $C$, at a point over $r_*,s_*\in S$,
write $m,n$ for the local degrees of $R$ at $r_*,s_*$. The
amplitude identity continues to a punctured neighborhood along a
path avoiding finitely many points. The right side is regular
there and extends across the puncture, since $R$ has a local
logarithm. The numerators of both amplitudes are units on any
continued branch. If $r-r_*,s-s_*$ have orders $i,j$ on $C$,
then $mi=nj$, and the two pole orders must agree, so
$(m-1)i=(n-1)j$. Thus $m=n$. In local coordinates the full curve
is now $U^m=V^m$, so both projections are unramified on the
normalization at these points. It follows by counting the $D$
points over each $r_*$ and over each $s_*$ that the multiset of
critical values in $\C^\times$, counted with multiplicity,
is invariant under inversion.

Replacing $r$ by $1/r$ and $R$ by $1/R(1/r)$ interchanges
$a,b$, changes the signs of $c,e,d$, and gives the same type of
amplitude after changing the exponents. We may assume $c>0$.
For $0<t<1$,
\[
           |R(-t)|=t^a(1-t)^c(1-t+t^2)^e<1.
\]
For $e<0$ use $1-t+t^2>t$ and
$a+e=(a+b-c)/2>0$. The modulus vanishes at both ends, so an
interior maximum gives a critical value of modulus less than one.
Inversion invariance requires a second critical value of modulus
greater than one. They occur with equal multiplicities, so both
are simple and the remaining critical value is fixed by inversion.

\smallskip\noindent\emph{A component of degree at most two.}
Over the value of modulus less than one and its reciprocal there
is exactly one critical point each, of local degree two. For this
pair the full curve has two local branches. Since
only critical points can pair with critical points, we have
$D\le2$.

If $D=1$, the component is the graph of a M\"obius map carrying
the positive axis onto itself in reverse order. It must have the
form $s=\kappa/r$ with $\kappa>0$. Comparing orders at zero
in $R(r)R(\kappa/r)=1$ gives $a=b$. At $r=-1$ this identity
would require a pole of $R$ at a negative real point, whereas
the only negative real point in its divisor is the zero $-1$.

Suppose $D=2$. The component contains both branches at the
critical pair. For a nearby general value of $R(r)$ there are
two local choices $r_1,r_2$ and two local choices $s_1,s_2$.
All four pairs occur on $C$. Let $\iota_s$ be the involution
of the double cover fixing $s$, and $\iota_r$ that fixing $r$.
The function $r\circ\iota_s$ has the same value at $(r_i,s_1)$
and $(r_i,s_2)$, namely the other $r$-coordinate. Thus it is
invariant under $\iota_r$ on an open set and hence everywhere.
It descends to a rational function $L(r)$. We get
$L\ne\mathrm{id}$, $L^2=\mathrm{id}$ under composition, and
$R\circ L=R$. In particular $L$ is a M\"obius involution.

If $e>0$ then $\infty$ is the only pole, so $L(r)=K-r$.
It permutes the four finite zeros, whose sum is $-2$. Hence
$K=-1$ and $a=c$. If $e<0$ and $a\ne c$, the two zeros $0,-1$
must each be fixed. The unique nontrivial M\"obius involution
fixing both is $-r/(2r+1)$, which sends the pole $\infty$ to
the ordinary point $-1/2$. Thus again $a=c$.
In this case $R=T^a(1+T)^e$ with $T=r(1+r)$.
There are at most two critical values in $\C^\times$, arising
from $r=-1/2$ and $T=-a/(a+e)$. One has modulus less than one.
An inversion-invariant multiset of size three with such a value
must have at least three distinct members, a contradiction.

\smallskip\noindent\emph{The extraneous factors.}
If just one of $c,e$ vanishes, each extraneous root
has $|R|=1$. Thus the same pole comparison, restricted to
$|R|\ne1$, applies without any issue concerning numerator powers
at the extraneous roots. The product of $|R|$ over the three roots
of $P$ must be one, with multiplicities included. The leading
coefficient of $P$ is $b$, and
\[
 P(0)=a,\qquad P(-1)=-c,\qquad
 P(r)\equiv-e(2r+1)\pmod{Q(r)}.
\]
Consequently this product is
\[
       (a/b)^a (|c|/b)^c (3e^2/b^2)^e ,
\]
where a factor with zero exponent is omitted. By inversion we
can make the nonzero one of $c,e$ positive. Since $b=a+c+2e$,
every remaining factor is strictly less than one, a contradiction.
We conclude $c=e=0$, as required.
\end{proof}

\begin{proof}[Completion of the proof of Proposition~\ref{x:prop:quad}]
In II the expression $\mathcal A(Y)$ is a nonzero constant times
the $M(r)$ of Lemma~\ref{x:lem:criticalE}, by the formulas for
$P_{A_0}$ and the moving logarithms. Substituting $Y=\rho y$ in
the even part from \eqref{x:eq:even} gives exactly the identity in
that lemma. Hence $a=b$ and $d=0$, the excluded direct or
inverse $T$ line. In I the single critical value excluded
$a\ne b$. Thus the simultaneous equations cannot have a common
Puiseux branch outside the stated lines. The projection argument
in Section~\ref{x:sec:proj} proves the assertion.
\end{proof}

\begin{proof}[Proof of Theorem~\ref{x:thm:main}]
When $L_x=\Q h$ all rational symmetric matrices giving $x$ lie
on \eqref{x:eq:pencil}. Indeed the rows of the difference of two
such matrices lie in $\Q h$, and symmetry completes the assertion.
If one positive definite rational member is exceptional, its
perturbing vector lies in $L_x$ and spans it. The entire positive
definite range is then exceptional by the formulas above. Test
$A_0$ first and omit such lines.

On every remaining pencil the simultaneous conjugate equations
have finite parameter projection by Theorem~\ref{x:thm:nonquad}
or Proposition~\ref{x:prop:quad}. The elimination test is the same
in both cases, so one need not decide quadraticity in advance.
Retain the rational parameters giving positive definite matrices
and use Theorem~\ref{l:fixed} for the shifts.
\end{proof}

\mainpart{III}{Points of multiplicative rank one}

\noindent\emph{What this Part does.} It treats the points of
multiplicative rank one, where the matrices with a given point form
a three-parameter rational family. The output is the case $r=1$ of
Theorem~\ref{global:local}. Section~\ref{s:rankone} uses the
Bloch--Wigner regulator at every embedding to reduce to seven
points, one rational and six irrational. For the six irrational
points (Sections~\ref{s:sec:frob}--\ref{s:sec:cases}) a second
embedding of the point field restricts a varying family to a pencil
and supplies a second null vector at the singular saddle; the
Frobenius restriction on the inverse Hessian then reduces to Part~II,
with two exceptional pencils that lie in $\Exc$. At $(1/2,1/2,1/2)$
there is only one embedding
(Sections~\ref{b:real}--\ref{h:last}): we bound the total shift
(Theorem~\ref{b:thm}), estimate poles at fixed total, and use
Gaussian moments on the plane of coordinate differences to prove
isolation and bound the search (Theorem~\ref{h:main}). The inputs
are Lemmas~\ref{pre:radial}--\ref{pre:cusp} and Theorem~\ref{l:class}.

\section{The seven possible points}\label{s:rankone}

At a prescribed point of multiplicative rank one, the equations
on the symmetric matrix leave three free parameters. We first use the Bloch--Wigner regulator to leave only seven
possible points. For the six irrational ones a second embedding of
the point field will serve two purposes. It restricts any varying
family to a pencil, and at a singular saddle it supplies a second
null vector. The rational point requires a different argument.

\subsection{Trinomials and the regulator}
\begin{proposition}\label{s:seven}
Let $g$ and $u$ be the positive roots of $g+g^2=1$ and
$u^2+u^3=1$, respectively. If an ordinary modular sum of rank
three has a positive point of multiplicative rank one, then up to
permutation that point is one of the following seven possibilities.
\[
 \begin{gathered}
 (1/2,1/2,1/2),\\
 (g,g,g),\qquad(g,g,g^2),\qquad(g,g^2,g^2),\qquad(g^2,g^2,g^2),\\
 (u,u,u^2),\qquad (u^5,u^5,u^3).
 \end{gathered}
\]
In particular at least two coordinates agree.
\end{proposition}
\begin{proof}
The multiplicative group generated by all $x_i,1-x_i$ has rank
one by the point equations after clearing denominators.
It is finitely generated and torsion free in the positive reals. Choose its generator $v$ in $(0,1)$.
Each unordered pair $\{x_i,1-x_i\}$ has the form
$\{v^a,v^b\}$ with $1\le a\le b$, and the gcd of all the exponents
is one. Also $\Q(v)=\Q(x_1,x_2,x_3)$. Equal exponents give
$v^a=1/2$. An unequal pair would make $v$ an algebraic unit by
$v^b+v^a=1$, so the equal case gives the first point. Assume now
that all pairs have $a<b$.

\smallskip\noindent\emph{How two unequal pairs can coexist.}
Let $f$ be the monic minimal polynomial of $v$ of degree $D$.
For a pair $(a,b)$ put $l=\gcd(a,b)$. By Ljunggren's theorem
\cite[Theorem 1]{kr}, the noncyclotomic part of $T^b+T^a-1$
is $f$. Indeed $v^{-1}$ cannot also be a root and the root $v$
is simple. The cyclotomic part is either $1$ or $1-T^l+T^{2l}$.
To see this, if a root of unity has two powers summing to one,
these powers must be the two primitive sixth roots. Since $a/l,b/l$
are coprime, the $l$th power of the root must itself have order
six, and the reduced exponents must be $1,5$ in some order
modulo six. Conversely these residues suffice. No root on the unit
circle is multiple since $b>a$.

Without the cyclotomic factor the pair is determined by $f$.
With that factor, $b=D+2l\ge5l$ and
\[
               f+1=\frac{T^b+T^a-T^l+T^{2l}}{1-T^l+T^{2l}} .
\]
The lowest term is $-T^l$ when $a>l$ and $T^{2l}$ when $a=l$.
Thus its sign and degree determine $l$, then $b$ and $a$.
If two different pairs occur, one is of each kind. The lowest
term must be positive, so they are $(l,D+2l)$ and $(2l,D)$.
Subtracting the two expressions for $f(1-T^l+T^{2l})$ gives
\[
                  (1-T^l)(T^D-T^{3l})=0
\]
as a polynomial identity. Hence $D=3l$, and the common gcd
condition gives $l=1$. The pairs are $(1,5),(2,3)$ and $v=u$.

\smallskip\noindent\emph{The regulator.}
Write $D_{\rm BW}$ for the Bloch--Wigner dilogarithm. For
every complex embedding $\sigma$, modularity implies
\[
                       \sum_{i=1}^3 D_{\rm BW}(\sigma x_i)=0
\]
by Lemma~\ref{pre:bloch}.
We use reflection, the six symmetries, duplication and the
nonvanishing of the Bloch--Wigner function off the real axis
\cite[Sections 3--4]{zag}.

For a single unordered exponent pair we have $\gcd(a,b)=1$.
The sum is an odd multiple of $D_{\rm BW}(\sigma v^a)$ up to
sign. Since $v^b=1-v^a$, B\'ezout gives $\Q(v)=\Q(v^a)$.
Hence $v$ is totally real. The polynomial $T^b+T^a-1$ has just
one positive root and at most one negative root. A negative root
requires $b$ even and $a$ odd, and its absolute value then exceeds
one. The unit $0<v<1$ is irrational, so it must be quadratic with
conjugate $-1/v$. The conjugate equation gives
$1-v^{b-a}=v^b=1-v^a$, hence $b=2a$. Thus $v=g$, giving the four
possibilities in the second row.

For two pairs take a nonreal conjugate $w$ of $u$, which exists
since $T^3+T^2-1$ is irreducible and has only one real root.
Abbreviate $D_{\rm BW}$ by $\mathcal D$. Since $w/(1+w)=w^3$,
\[
 \mathcal D(-w)=-\mathcal D(w^3)=\mathcal D(w^2),\qquad
 \mathcal D(w^2)=2\mathcal D(w)+2\mathcal D(-w).
\]
It follows that the regulator values on $w,w^5,w^2,w^3$, in
units of the nonzero $\mathcal D(w)$, are $1,-1,-2,2$.
The only triples of these weights adding to zero are $(1,1,-2)$
and $(-1,-1,2)$ up to permutation. This proves the last row.
\end{proof}

\subsection{The six irrational points}
The irrational points in Proposition~\ref{s:seven} come in three
pairs related by $x\mapsto1-x$.
\[
\begin{array}{lll}
\toprule
 & x & 1-x\\ \midrule
\text{Cubic}& (u,u,u^2)&(u^5,u^5,u^3)\\
\text{Quadratic, equal}&(g,g,g)&(g^2,g^2,g^2)\\
\text{Quadratic, mixed}&(g,g,g^2)&(g^2,g^2,g)\\
\bottomrule
\end{array}
\]

The regulator was used to find the points. For each of them the
following finiteness statement requires only the higher radial
equations.

\begin{theorem}\label{s:main}
Fix one of the six points in the table. Outside the pencils
specified below, a computable finite list contains every rational
pair $(A,\beta)$ with $A$ symmetric positive definite,
$A\log x=\log(1-x)$ and
\begin{equation}\label{s:vanish}
                     J_j(0,\beta;A)=0\qquad(j\ge2).
\end{equation}
The exceptional pencils occur only at the mixed quadratic points.
They are $B_{\gamma,\ell,\rho}$ with $\rho>2/3$ and the following
parameters, up to simultaneous permutation.
\[
 \begin{array}{c|cc}
 (r,1-r,z)&\gamma&\ell\\ \hline
 (g,g^2,g)&2&1\\
 (g^2,g,g^2)&1/2&-1/2
 \end{array}
\]
\end{theorem}

At a rational solution \eqref{s:vanish} holds at every embedding.
We impose these conjugate equations simultaneously on the same
unknowns $A,\beta$ and invert every conjugate Hessian determinant.
We use the rational coefficient formulas throughout, so no analytic
expansion at a nonreal point is needed.

\section{A Frobenius restriction on the inverse Hessian}\label{s:sec:frob}

There are three free parameters in the restriction of the inverse
Hessian to the plane of relations. We shall pair its directions of
variation at distinct embeddings. The trace pairing takes place
in a three-dimensional space, so orthogonal subspaces of equal
dimension have dimension at most one.

\subsection{The restricted inverse Hessians}
Suppose that
\[
 x_i=v^{a_i},\qquad 1-x_i=v^{b_i},\qquad
 0<v<1,\qquad a,b\in\Z_{>0}^3 .
\]
Take $v$ to be the generator used in Proposition~\ref{s:seven}, so
its conjugates are indexed by the embeddings of $\Q(x)$.
The two exponent matrices of \eqref{pre:linear} are now the
columns $a,b$, so the point equations reduce to $Aa=b$.
In this and the next section we use local notation for a basis
and its dual. Choose a rational $3$ by $2$ matrix $R$ such that
$P=(R,a)$ is
invertible. Write $U$ for the first two columns of $P^{-t}$.
Thus $R^tU=I_2$, $a^tU=0$. The matrix $S=R^tAR$ determines
$A$, since the last column of $P^tAP$ is fixed. In particular
\[
                      dA=U\,dS\,U^t.
\]
Here $X_i$ denotes the conjugate under embedding $i$ of the entire
diagonal matrix $X=\diag(x_l/(1-x_l))$. Number the distinguished embedding
by $1$. Set
\[
 \begin{split}
 C_i&=R^t X_iR-
 \frac{R^t(b+X_i a)(b+X_i a)^t R}{a^t(b+X_i a)},\\
 H_i&=U^t(A+X_i)^{-1}U=(S+C_i)^{-1}.
 \end{split}
\]
The formula for $H_i$ follows by taking the Schur complement of the
last diagonal entry of $P^t(A+X_i)P$. The scalar denominator in $C_i$ is nonzero since
it is a conjugate of the strictly positive number
$a^t(b+X_1 a)$.

\begin{proposition}\label{s:prop:frobspan}
Let $Y$ be a geometrically irreducible variety over $\Q$ carrying
rational functions $A=A^t,\beta$ defined over $\Q$, with $Aa=b$.
Suppose that each $\det(A+X_i)$ is generically nonzero and
that, identically on $Y$,
\[
                  J_k(0,\beta;A)=0\qquad(k\ge2)
\]
at the fixed point $x$. Over a Galois number field $K$ containing
the conjugates of $x$ and $v$, let $W_i\subset\operatorname{Sym}_2(K)$
be the smallest constant space containing the directions of $dH_i$.
Equivalently its annihilator consists of the constant linear forms
whose value on $H_i$ has zero differential. This definition commutes
with finite extension of the field of constants.
For any two embeddings $i,j$, put $Q=C_j-C_i$. Then
\[
              \operatorname{tr}(E Q F Q)=0
             \qquad (E\in W_i,\ F\in W_j).
\]
If one such $Q$ is invertible, every $W_i$ has dimension at most
one. Consequently each $H_i$ is constant or has image contained
in an affine line.
\end{proposition}

\begin{proof}
We first derive a congruence at the distinguished embedding,
writing $G=(A+X)^{-1}$ there. We then separate functions on $Y$
from their $p$-th powers. The distinction between $A$ and its
entrywise $p$-th power is essential in this calculation.

\smallskip\noindent\emph{Reduction in local parameters.}
Choose a smooth algebraic point $P_0$ of $Y$ where $A,\beta$
and all the matrix inverses are regular. Enlarge $K$ to a finite
Galois field containing its coordinates and a system of local
parameters $t=(t_1,\ldots,t_m)$ there. Any prescribed finite list of
functions regular at $P_0$ has Taylor series integral outside a
finite set of primes. Indeed one may solve local implicit
equations degree by degree using the same invertible Jacobian
minor, also inverting the constant terms of any denominators.
The completion at this smooth point is injective on the local ring.
Write a dot for any one $\partial/\partial t_l$.

Choose $\sigma\in\operatorname{Gal}(K/\Q)$ taking embedding $1$
to $j$. By the Chebotarev density theorem there are primes
$\mathfrak p$ with this Frobenius element and arbitrarily large
residue characteristic $p\ge5$. Exclude the finitely many bad primes,
including those at which a coordinate of $x$ or $1-x$ fails to
be a unit. We work modulo $\mathfrak p$ in the power series
ring with residue field $k$, suppressing bars. Superscript $(p)$
means entrywise $p$-th power, including the parameters.

\smallskip\noindent\emph{The scaled gradient.}
As in
Lemma~\ref{i:grad}, put $T=\overline{p\nabla_s J_{p-2}(s,0;A)}$. At our chosen primes the coordinates, their complements and the
Hessian determinant are units at the base point of the Taylor
expansion. To apply \eqref{i:quot}, recall that the local quotient
$\ell(f)=(f^p-\sigma f)/(p\sigma f)\bmod\mathfrak p$ is additive
on products. Here $\ell(x)=a\ell(v)$ and $\ell(1-x)=b\ell(v)$.
Thus $U^t\ell(x)=0$ and $A^{(p)}\ell(x)=A\ell(x)=\ell(1-x)$
because $A^{(p)}a=Aa=b$. Putting $B=X^{(p)}-X$, we obtain at zero twist
\begin{equation}\label{s:eq:frobell}
 T=\ell(x),\qquad \partial_s T=G(B-BG^{(p)}B)G.
\end{equation}
For $Q=C_j-C_1$ we claim that
\begin{equation}\label{s:eq:frobmatrix}
 U^t(\partial_s T) U=H_1(Q-QH_1^{(p)}Q)H_1 .
\end{equation}
To see this, put $L_i=R-a(b+X_i a)^tR/(a^t(b+X_i a))$.
Then $U^tL_i=I$ and $(A+X_i)L_i=U(S+C_i)$.
In particular $GU=L_1H_1$, $X^{(p)}=X_j$ at zero twist, and
\[
 BL_1=(A^{(p)}+X_j)(L_1-L_j)+UQ,\qquad
 L_j^t B L_1=Q .
\]
Here the first identity uses $A^{(p)}-A=U(S^{(p)}-S)U^t$
and the second uses $U^t(L_1-L_j)=0$. Consequently
$G^{(p)}BL_1=L_1-L_j+G^{(p)}UQ$. It follows that
\[
 \begin{aligned}
 L_1^t(B-BG^{(p)}B)L_1
   &= L_1^tB L_j-(G^{(p)}BL_1)^tUQ\\
   &= Q-QU^tG^{(p)}UQ=Q-QH_1^{(p)}Q.
 \end{aligned}
\]
Multiplying by $H_1$ on both sides proves \eqref{s:eq:frobmatrix}.

\smallskip\noindent\emph{Varying the matrix.}
Now take $g=\log Z_A(s,\beta;\eps)$ with the actual
varying shift. The same $T$ and $\partial_s T$ occur. Indeed,
with $J_{-1}=F_A$, changing from shift zero to $\beta$ adds
\[
      \sum_{r=1}^{p-1}\frac{D_\beta^r\nabla_sJ_{p-2-r}(s,0;A)}{r!}
      \qquad (D_\beta=\beta^t\nabla_s)
\]
to $\nabla_sJ_{p-2}$. All these terms and their twist derivatives
are integral, so disappear after scaling by $p$. In the term
with $J_{-1}$ the derivatives are of order at least two.
The logarithmic heat equation \eqref{pre:heat} is
\[
 \dot g=\eps\,\dot\beta^t\nabla_s g
  -\frac{\eps}{2}\operatorname{tr}
    \big(\dot A(\nabla_s^2 g+\nabla_sg\,\nabla_sg^t)\big).
\]
Here $\dot A=U\dot S U^t$ and at zero twist
$U^t\nabla_s F_A=U^t\log x=0$. In the coefficient of $\eps^{p-1}$
the left side vanishes identically. The products involving the
gradient of $F_A$ drop out before reduction, and after multiplication
by $p$ the only remaining product terms that could survive
involve $U^tT$, which vanishes by \eqref{s:eq:frobell}.
The coefficient identity before reduction, with its left side
retained, is rational on $Aa=b$ after the phase-gradient terms
drop out. Its validity there follows from the real positive
definite open set, which contains $\diag(b_i/a_i)$. Thus it
restricts to $Y$ even at a nonreal generic point.
Thus $2\dot\beta^t\ell(x)=\tr(\dot S U^t(\partial_s T)U)$ after
reduction. By \eqref{s:eq:frobmatrix} and $\dot H_1=-H_1\dot S H_1$
we obtain
\begin{equation}\label{s:eq:frobseparate}
 2\dot\beta^t\ell(x)+
 \operatorname{tr}\big(\dot H_1(Q-QH_1^{(p)}Q)\big)=0 .
\end{equation}

\smallskip\noindent\emph{Separating the parameters.}
Take a $K$-basis $f_1,\ldots,f_r$ for the span of the entries of
$\dot\beta$ and $\dot H_1$ and write
$\dot\beta=\sum_l f_l c_l$, $\dot H_1=\sum_l f_l E_l$
with constant columns $c_l$ and constant symmetric matrices $E_l$.
The $f_l$ can be chosen from these entries, regular at
$P_0$. Their reductions are linearly independent over $k[[t^p]]$
for every sufficiently good prime. To prove this, select $r$
multi-indices whose Taylor coefficients in the $f_l$ form a
nonsingular $r$ by $r$ matrix. This is possible by injectivity
of completion and linear independence. Choose $p$ greater than
every index entry and avoid the primes of its determinant.
In the decomposition
\[
              k[[t]]=\bigoplus_{0\le\nu_i<p} t^\nu\,k[[t^p]]
\]
the selected rows give a matrix over $k[[t^p]]$ with that
invertible constant term. This proves independence.

All coefficients multiplying the $f_l$ in \eqref{s:eq:frobseparate}
lie in $k[[t^p]]$. Therefore
\[
 \tr(E_l Q H_1^{(p)} Q)=2c_l^t\ell(x)+\tr(E_l Q)\in k .
\]
The series $H_1^{(p)}$ equals the reduction of the Taylor series
of $H_j$ at $\sigma P_0$ in parameters $\sigma t$, evaluated at
$t^p$. This follows because $S$ is a rational function defined
over $\Q$ and $\sigma C_1=C_j$. Only the series for $H_1$ is
raised to the $p$th power. The two factors $Q$ and the factor
$E_l$ stay unchanged. Substitution of $t^p$ is injective.
Every nonconstant Taylor coefficient of $\tr(E_l Q H_j Q)$
at this fixed conjugate point therefore vanishes at infinitely
many primes. Each is zero in characteristic zero. Thus
$\tr(E_l Q\,dH_j Q)=0$ on $Y$.
As the chosen partial derivative varies, the $E_l$ together span $W_1$,
by independence of the $f_l$. This proves the pairing for
embeddings $1,j$, and Galois conjugation gives all pairs.

The $W_i$ have equal dimension since the data on $Y$ are defined
over $\Q$. For invertible $Q$ the pairing is nondegenerate on
the three-dimensional space of symmetric matrices. Hence
$2\dim W_i\le3$. Every linear functional annihilating $W_i$ is
constant on $H_i$ by differentiation, proving the last assertion.
\end{proof}

\subsection{From inverse Hessians to a rational pencil}
We now impose the additional assumption that $Y$ in
Proposition~\ref{s:prop:frobspan} contains a real point with $A$
positive definite. Assume that the matrix functions are regular there.
For our applications $A,\beta$ are the coordinate functions.
Assume that every $C_j-C_i$ for $i\ne j$ is invertible, and
that there is more than one embedding.

\begin{proposition}\label{s:prop:line}
If $A$ is nonconstant, the closure of its image is a line
defined over $\Q$ of the form
\[
                 A=M+\rho hh^t,\qquad h\in\Q^3\setminus\{0\},
                 \qquad h^ta=0,\qquad Ma=b .
\]
The matrix $M$ is rational. At every embedding $M+X_i$ has
corank one and
$\det(M+\rho hh^t+X_i)$ is a nonzero constant times $\rho$.
\end{proposition}
\begin{proof}
Since $A$ is nonconstant, so are $S$ and every $H_i$.
Write $H_i=F+\lambda D$ for one embedding, with $\lambda$
nonconstant and $D$ a nonzero constant symmetric matrix, as given
by Proposition~\ref{s:prop:frobspan}. For $Q=C_j-C_i$ we have
\[
        H_j=(I+H_iQ)^{-1}H_i,\qquad
        f(\lambda)=\det(I+H_iQ)
                  =\frac{\det(S+C_j)}{\det(S+C_i)} .
\]
The matrix $H_j$ is a rational function of $\lambda$ with derivative
in $W_j\otimes_K K(\lambda)$. Indeed its differential on $Y$
is $H_j'(\lambda)d\lambda$
and $d\lambda\ne0$. Differentiate the polynomial $f$ to get
\[
 \frac{f'}{f}=\tr\big(D(Q-QH_j Q)\big),\qquad
 \left(\frac{f'}{f}\right)'=-\tr(DQH_j' Q)=0 .
\]
A nonzero polynomial with constant logarithmic derivative is
constant in characteristic zero. Its quadratic coefficient
$\det D\det Q$ vanishes, so $D$ has rank one.
This holds for each pair and all the determinant ratios are
constant.

Translate $\lambda$ to make $F$ invertible. The rank-one inverse
formula gives
\[
 S=F^{-1}-C_i-
        \frac{\lambda F^{-1}D F^{-1}}{1+\lambda\tr(F^{-1}D)}.
\]
Thus $S$ varies on a line with rank-one direction, as does $A$.
The image closure is defined over $\Q$ since $Y$ and the
coordinate map are. A rational affine line has a rational base
point and direction, and any rational symmetric matrix of rank one
is a rational multiple of $hh^t$ with rational $h$. Its direction
annihilates $a$. Choose a rational positive definite base $A_0$
on this line by openness. For the distinguished embedding the
determinant at $A_0+s hh^t$ has a simple root by the determinant
lemma and positivity. The other determinants have exactly the same
root because the Schur prefactors are constant and all the ratios
are constant. The common root is fixed by Galois, so the
corresponding matrix $M$ is rational. A simple determinant zero
has corank one. Centering at this root proves the proposition.
\end{proof}

\section{Two conjugate null vectors at the singular saddle}\label{s:sec:cases}

We now show that every pencil produced by
Proposition~\ref{s:prop:line} at one of the six points must be
exceptional if it carries a family of simultaneous solutions.
The same invertibility condition used in the trace pairing will
provide the missing independent relation on a shift with a pole.

\subsection{The nonquadratic case}
\begin{lemma}\label{s:lem:two}
Let $A(\rho)=M+\rho hh^t$ be a rational pencil from
Proposition~\ref{s:prop:line} with rational positive definite base $A_0$.
Suppose that $C_j-C_1$ is invertible for some $j$. If
$Y\mapsto F_{A_0}(Yh)$ is nonquadratic then the simultaneous
radial system cannot dominate the parameter line.
\end{lemma}
\begin{proof}
Write $\xi$ for the base value of $\rho$.
The determinant lemma gives $\xi=(h^t(A_0+X_1)^{-1}h)^{-1}$.
At each embedding let $w_i$ span $\ker(M+X_i)$.
Put $S_*=R^tMR$ and write $w_i=Rd_i+a\eta_i$, with
$d_i\in\C^2$ and $\eta_i\in\C$. The Schur equations give
\[
                     (S_*+C_i)d_i=0,\qquad d_i\ne0.
\]
Indeed $a^t(b+X_i a)\ne0$ determines the last coordinate.
The vectors $d_1,d_j$ are independent, since a common null
direction would lie in $\ker(C_j-C_1)$. Thus $a,w_1,w_j$
span $\C^3$.

Suppose that a component of the simultaneous equations dominates
the parameter line. The generic fibre is then nonempty. A closed
point over $\overline{\Q}(\rho)$ gives a shift in a finite
extension of that field.
Passing to a place over zero, we obtain a common Puiseux shift.
Lemma~\ref{x:lem:bounded} excludes a bounded shift, using only
the positive embedding.

For a pole write $\rho=\delta^e$, $\beta=\delta^{-m}B_\delta$
with $m>0$ and $B=B_0\ne0$. Denote the conjugate point by
$x^{(i)}$. Define a centered formal phase with constant zero by
\[
 \nabla\Phi_i(y)=-My+
       \left(\log\frac{1-x_l^{(i)}e^{y_l}}{1-x_l^{(i)}}\right)_l.
\]
The critical point at zero for $i=1$ is isolated. In fact its
equations reduce, by the twist map for the nonsingular base,
to $dF_{A_0}(Yh)/dY=Y/\xi$, which has an isolated zero after
subtracting its right side. The coefficients of the centered
gradient are algebraic. Extend the chosen field embedding to an
automorphism of $\C$ and act on formal series coefficientwise.
The resulting change of coefficients transports the gradient ideal,
preserving finite colength. Thus the critical points at the other
origins are isolated as well.

We apply Lemma~\ref{x:lem:jacobi} at embeddings $1,j$.
The coefficients of the centered phase and the normalized
amplitude at the second point are obtained by conjugating the
algebraic coefficients at the first point. The rational identities
for the $J_k$ are transported as identities in the shift variables.
We substitute the \emph{same} $B_\delta$ at both points. In
particular, the field automorphism used to check isolation is
never applied to the shift. For $i=1,j$ this yields
branches through zero, with scalars $r_i$, satisfying
\[
            \nabla\Phi_i(y_i(z))+zB=0,\qquad B^t y_i(z)=r_i z .
\]
At the positive embedding alone the residue argument
of Lemma~\ref{x:lem:residue} gives
$B\in L_x\otimes_\Q\C=a^\perp$. Indeed $M$ is rational symmetric,
$Ma=b$ and $h^ta=0$, and the point and its complements at that
embedding are positive.

The first branch equation gives
$(M+X_i)y_i=zB+O(y_i^2)$. If the order of $y_i$ is less
than one, its initial vector is a multiple of $w_i$, and the
second branch equation forces $B^tw_i=0$. For order at least
one the coefficient of $z$ gives $B\in\operatorname{im}(M+X_i)$,
with the same conclusion. Now $B$ annihilates $a,w_1,w_j$,
a contradiction. This proves the lemma.
\end{proof}

\subsection{Checking invertibility at the six points}
The matrices $C_i$ depend only on $a,b$ and the choice of the
two columns of $R$. In all six cases we can choose $R$ so that
$C_i$ is diagonal and each diagonal entry generates the point
field. Thus $C_j-C_i$ is invertible whenever $j\ne i$.

\paragraph{The cubic pair.}
Let $u^2+u^3=1$, $0<u<1$, and write $y=1/u$, so $y^3=y+1$.
For $x=(u,u,u^2)$ one has $a=(1,1,2)^t$, $b=(5,5,3)^t$.
Choose
\[
 R=\begin{pmatrix}1&1\\-1&1\\0&-1\end{pmatrix},
 \qquad U=R(R^tR)^{-1}.
\]
The diagonal entries of $X_i$ are $y_i^2+y_i,y_i^2+y_i,y_i$,
where $y_i$ ranges over the three conjugates of $y$.
The second entry of $R^t(b+X_i a)$ is $7+2y_i^2$
and $a^t(b+X_i a)=16+2y_i^2+6y_i$. Substitution yields
\[
             C_i=\diag(2y_i^2+2y_i,\ (9y_i-5)/2).
\]
For the complementary point interchange $a,b$, keeping the
same $R$. The new matrices are
\[
 U=\begin{pmatrix}1/2&3/16\\-1/2&3/16\\0&-5/8\end{pmatrix},
 \qquad C_i=\diag\left(2(y_i-1),\
             \frac{1024y_i^2-128y_i-1008}{449}\right).
\]
Indeed the two distinct diagonal entries of the new $X_i$
are $y_i-1$ and $y_i^2-1$. In the Schur subtraction the nonzero
cross entry becomes $10(y_i-1)-3(y_i^2-1)$ and the scalar
denominator becomes $16+50(y_i-1)+9(y_i^2-1)$.
In both orientations each diagonal entry of $C_i$ generates
the cubic field, since it is nonrational and the degree is prime.
Thus every difference $C_j-C_i$ for $j\ne i$ is invertible.

\paragraph{The two quadratic pairs.}
Set $t=1/g$, so $t^2=t+1$. For the equal pair use the columns
$(1,-1,0)^t,(1,1,-2)^t$ of $R$. For the mixed pair use the same
$R$ as for the cubic pair. In the following table $ijk$
denotes the column vector $(i,j,k)^t$. The entries of $C_1$ are
listed in order, and its off-diagonal entry is zero throughout.
\[
\begin{array}{cccc}
 \toprule
 a&b&(C_1)_{11}&(C_1)_{22}\\ \midrule
 111&222&2t&6t\\
 222&111&2t-2&6t-6\\
 112&221&2t&9-9t/2\\
 221&112&2t-2&(18t+24)/19\\
 \bottomrule
\end{array}
\]
Indeed $g/(1-g)=t$ and $g^2/(1-g^2)=t-1$. For the mixed
points the last Schur entries before simplification are
$3t-1-25/(2+6t)$ and $3t-2-(3t-4)^2/(9t-2)$, respectively.
Thus the two conjugates of $C_1$ have invertible difference
in all four cases.

\subsection{Identifying the exceptional lines}
Consider a nonconstant matrix projection of a geometrically
irreducible family defined over $\Q$ in the simultaneous system,
with some real positive definite specialization. By the preceding
calculations and Proposition~\ref{s:prop:line}, the projection is
dense in a line $M+\rho hh^t$. Pick a rational positive definite
base $A_0=M+\xi hh^t$ on it. The rational number $\xi$ is the
reciprocal of $h^t(A_0+X_1)^{-1}h$, and $h^t\log x=0$.
Lemma~\ref{s:lem:two} forces $F_{A_0}(Yh)$ to be quadratic. We can
therefore apply Proposition~\ref{x:prop:quad} to this particular
direction. It applies even though $\dim L_x=2$. In model I a
single ordinary parameter suffices for the derivative test. In
model II the ratio of the first two direct coordinates generates
the point field, since all three coordinates are rational functions
of the ratio, also after complementation. Thus the common numerator
in the derivative test has at least two distinct candidate double
roots. The simultaneous equations have finite parameter projection unless the line is
one of the exceptional pencils.

The points of $T_\rho$ and $T_\rho^{-1}$ are rational. For
$B_{\gamma,\ell,\rho}$ the point has the form $(r,1-r,z)$,
where $1-z=z^\gamma$ and $r/(1-r)=z^{-\ell}$.
Among the six points only the mixed quadratic pair contains
complementary coordinates. Indeed at $(u,u,u^2)$ the complements
are $u^5,u^5,u^3$, disjoint from the coordinates, and the same
holds with the two triples exchanged. At the equal quadratic
points the common entry differs from $1/2$. Finally,
$(r,1-r,z)=(g,g^2,g)$ gives $(\gamma,\ell)=(2,1)$, while
$(g^2,g,g^2)$ gives $(1/2,-1/2)$. Both positive definite
ranges are $\rho>2/3$. These are precisely the exceptions in
Theorem~\ref{s:main}.

\subsection{Descent and the stopping test}
\begin{proof}[Proof of Theorem~\ref{s:main}]
We first find a finite list of matrices. To do so we must be
able to pass to geometrically irreducible families defined over
$\Q$ without deciding whether their rational points are dense.
Use variables for $A,\beta$, impose $Aa=b$,
and invert the product of the conjugate Hessian determinants.
At a mixed point work off its indicated line and all permutations
preserving the point, using finitely many principal open charts. Each
excluded line is defined over $\Q$. For positive definite
matrices on it the stated inequality follows from its principal
minors. For each $k$ express the equations $J_k=0$ at the
embeddings as polynomial equations over $\Q$ by expanding in a
field basis after clearing denominators. This is equivalent to
the simultaneous system since the embedding matrix is invertible.

At any finite truncation decompose each chart into geometric
irreducible components. Keep components fixed by Galois. For
any other component, every rational point on it belongs to
the intersection of its distinct conjugates. Replace the orbit
by that intersection and decompose again. Dimension strictly
drops at each replacement. This gives a finite cover of the
rational points by geometrically irreducible varieties defined
over $\Q$, all lying inside the truncated system. These are
effective operations on polynomials over number fields. Discard
varieties with no real point satisfying positive definiteness,
using real quantifier elimination.

Stop once all remaining varieties have constant matrix projection.
This test terminates. Indeed in a Noetherian coordinate ring the
ideals of successive initial segments eventually stabilize at the
ideal of the full system. At that stage each retained variety
satisfies the hypotheses of Proposition~\ref{s:prop:frobspan}.
The preceding argument excludes nonconstant matrix projection on
each such variety because all the exceptional lines were removed.
Constancy is decidable by elimination, and the constant matrix on a
component defined over $\Q$ is rational. It is harmless if this test
succeeds before stabilization.

Retain only rational positive definite matrices outside $\Exc$.
For each, Theorem~\ref{l:fixed} gives a finite list containing
all rational shifts satisfying \eqref{s:vanish}. Their union over
the retained matrices proves the assertion.
\end{proof}

For modular triples, set $c=J_1(0,\beta;A)$ on this list
and retain only rational $c$. This final test is unnecessary
for the assertion about the higher radial equations alone.

\section{The all-half point and a bound on the total shift}\label{b:real}

Write $e=(1,1,1)^t$. The last point of multiplicative rank one is
$(1/2,1/2,1/2)$, characterized by $Ae=e$. There are three free
matrix entries and no distinct conjugates to compare. We shall use
the five radial equations of orders two through six twice. Over
the reals they bound a transformed shift uniformly as the matrix
varies. Over a function field they control the poles of both the
matrix and the shift. The first assertion allows us to fix the sum
of the shifts, and the second will imply isolation for that fixed sum.

Call a symmetric matrix connected if the graph of its nonzero
off-diagonal entries is connected. In size three this means that no
permutation splits off a scalar block. A disconnected positive
definite matrix with $Ae=e$ is, up to permutation,
$P+\rho rr^t$, where $P$ interchanges the first two coordinates,
$r=(1,-1,0)^t$ and $\rho>1/2$. This is $B_{1,0,\rho}$, so it
suffices here to consider connected matrices.

With $A$ real symmetric positive definite and $Ae=e$, put
\[
 G=(I+A)^{-1},\qquad {\mathsf C}=I-2G,\qquad v=G\beta,\qquad
 T=e^t\beta=2e^tv .
\]
Thus ${\mathsf C}e=0$ and $\|{\mathsf C}\|_{\rm op}<1$. In this part of the proof set
$J_j^A(s)=J_j(s,0;A)$ and abbreviate $J_j(0,\beta;A)$ to
$J_j(A,\beta)$ or $J_j$. By Lemma~\ref{pre:radial},
a shift translates the twist by $\eps\beta$.

\begin{theorem}\label{b:thm}
There is an effectively computable positive integer $m$ such that
$\|v\|_\infty\le m$ for every connected $A$ as above and every
real $\beta$ satisfying $J_2=\cdots=J_6=0$. For a rational
modular triple with such a matrix,
\[
                     T\in[-6m,6m]\cap\tfrac12\Z .
\]
\end{theorem}

To see how the second assertion follows from the first, use the
abelian cusp coefficient of Lemma~\ref{pre:cusp}. At this point the
leading coefficient is $2^{-T}\sqrt{8/\det(I+A)}$. The square root
belongs to an extension of degree at most two, so $2^{-T}\in\Q^{\rm ab}$. If $T=m'/n$ in lowest terms
with $n>0$, B\'ezout gives $2^{1/n}\in\Q^{\rm ab}$. The field it generates in $\R$
has degree $n$ by Eisenstein, and for $n>2$ some conjugates
are nonreal. Every finite subfield of $\Q^{\rm ab}$ is Galois,
so $2T\in\Z$. The bound follows from $|T|\le6\|v\|_\infty$.

\subsection{A polynomial form of the equations}
Put $z=\lambda v$ and let $Y$ denote the twist variable.
Initially $G$ is invertible. At $s=YG^{-1}z$ write $e^{w_i}$ for
the moving positive point. Set
\[
 y_i=\tfrac12\log\frac{e^{w_i}}{1-e^{w_i}},\quad
 L(u)=\log\cosh u,\qquad l=(L(y_i))_{i=1}^3.
\]
The equations $s=Aw-\log(1-e^w)$ and the row sums give
\begin{equation}\label{b:implicit}
 y=Yz+{\mathsf C} l,\qquad w=-(\log 2)e+Yz-2G l .
\end{equation}
These equations recursively determine $y$ at $Y=0$ since $L$ starts
in degree two. Subtract the quadratic term
\[
 \widetilde F(Y)=F_A(YG^{-1}z)-Y^2 z^tG^{-1}z/2 .
\]
As $\nabla_s F_A=w$, differentiation gives
\begin{equation}\label{b:derivative}
    \widetilde F'(Y)=-2(\log 2)e^tz-2z^tl .
\end{equation}
For variations in ${\mathsf C},z$ with ${\mathsf C}e=0$ preserved we also have,
modulo terms of degree at most two in $Y$,
\begin{equation}\label{b:var}
           \delta\widetilde F=-2Y\delta z^t l-l^t\delta {\mathsf C}\, l .
\end{equation}
Indeed variation of the optimized phase in $A$ at fixed $s$ is
$-w^t\delta A\,w/2$. With $s$ varying as specified, subtracting the
quadratic term replaces $w$ in this expression by $w-Yz$ and adds
$Y\delta z^t G^{-1}(w-Yz)$. Now $\delta {\mathsf C}=2G\delta A G$.

For the constant term put $D_y=\diag(\tanh y_i)$. Factoring
$\diag(e^{w_i})+A\diag(1-e^{w_i})=(I+A)(I-{\mathsf C}D_y)/2$ gives
\begin{equation}\label{b:det}
 J_0^A(s)-J_0^A(0)=-\tfrac12\log\det(I-{\mathsf C}D_y).
\end{equation}
For every $j\ge2$ define
\begin{equation}\label{b:R}
 R_j({\mathsf C},z,\lambda)=\lambda^{j+1}J_j(A,\beta)
 =[Y^{j+1}]\left(\widetilde F+\lambda Y(J_0^A(s)-J_0^A(0))
        +\sum_{k\ge1}(\lambda Y)^{k+1}J_k^A(s)\right).
\end{equation}
These are polynomials over $\Q$. Indeed \eqref{b:implicit} and
\eqref{b:derivative} give polynomial coefficients of $\widetilde F$ beyond
its linear part. For the Wick expansion of $J_k^A(s)$ use the
moving odds $X_i=e^{2y_i}$ and the moving covariance
\[
          (I+G\diag(X_i-1))^{-1}G.
\]
The scalar vertex weights are polynomial in the $X_i$ over $\Q$,
by the rational formulas for the nonpositive-index polylogarithms.
Thus the formulas extend polynomially to all symmetric ${\mathsf C}$ with
row sums zero, including singular $G$. In particular
\begin{equation}\label{b:initial}
 R_2({\mathsf C},z,0)=-\tfrac13\sum_i z_i^3,\qquad
 R_3({\mathsf C},z,0)=-\tfrac14(z^{[2]})^t{\mathsf C}z^{[2]},\qquad
 z^{[2]}=(z_i^2)_i .
\end{equation}

\subsection{Two exact evaluations}
When two coordinates of $z$ differ, permutation and rescaling of
$\lambda$ allow us to assume $z_1-z_2=2$. Introduce the coordinates
\begin{equation}\label{b:chart}
 z=(1+b/2,-1+b/2,d/2-b)^t,\qquad
 {\mathsf C}_{12}=t,\quad {\mathsf C}_{13}=-a,\quad {\mathsf C}_{33}=c.
\end{equation}
Thus $d=2e^tz=\lambda T$. Symmetry and row sums determine the
rest of ${\mathsf C}$. In this chart $c$ denotes a matrix entry and
is unrelated to the normalizing exponent. Let $j_k(D)$ denote the coefficient of $\eps^k$
in the logarithm of the scalar sum with matrix $1$ and shift $D$.
By Euler's identity this sum is $(-q^{D+1/2};q)_\infty$.
Euler--Maclaurin summation with $f(u)=\log(1+e^{-u})$ gives
\[
 j_k(D)=-\frac{\mathrm B_{k+1}(D+1/2)}{(k+1)!}f^{(k)}(0),\qquad
 j_2(D)=-D(D^2-1/4)/24 .
\]
For $k\ge2$ these polynomials have degree at most $k+1$ and vanish
at $0,\pm1/2$. This follows from the vanishing of the odd derivatives
of $f$ beyond the first and of the odd Bernoulli polynomials of
degree at least three at $0,1/2,1$.

\begin{lemma}\label{b:base}
If $s_0\in\{0,1,-1\}$, $a=s_0$, $b=\lambda s_0^2$, $c=0$,
$d=\lambda T$, then for $j\ge2$,
\[
               R_j=\lambda^{j+1} j_j(T-s_0^2).
\]
The equality is polynomial in $t,\lambda,T$.
\end{lemma}
\begin{proof}
For $s_0=0$ take $A=P+\rho rr^t$ with $\rho>1/2$, for which
$t=(1-\rho)/(2\rho)$. We have $\beta_1+\beta_2=0$ and
$\beta_3=T$. At fixed difference $m$ the Durfee rectangle identity
gives $\sum_{i-j=m}q^{ij}/((q)_i(q)_j)=1/(q)_\infty$.
The bilateral theta factor divided by $(q)_\infty$ has no logarithmic
terms beyond degree one by Poisson summation and the eta transformation.
Only the scalar product remains.

Take $s_0=1$. For $\rho>0$ use
\[
 A=P+\rho(e_1-e_3)(e_1-e_3)^t,\qquad t=1+2/\rho .
\]
Then ${\mathsf C}_{13}=-1,{\mathsf C}_{33}=0$ and $G(e_1+e_2)=e_2$.
Thus $\beta_2=b/\lambda=1$ and
$\beta_1+\beta_3=T-1=D$. Write $\mu=\beta_1$.
Although this $A$ is indefinite, the series converges. Its exponent
at $(i,j,k)$ is
\[
 ij+j+k^2/2+Dk+\rho(i-k)^2/2+\mu(i-k).
\]
Summing over $j$ gives $(q)_i/(q)_\infty$ by the $q$-binomial
identity. Hence the sum is
\[
 \frac1{(q)_\infty}\sum_{k\ge0}\frac{q^{k^2/2+Dk}}{(q)_k}
       \sum_{i\ge0} q^{\rho(i-k)^2/2+\mu(i-k)} .
\]
Extending $i$ to all integers gives exponentially small relative error
on the positive ray. Indeed, for $k\eps\ge(\log2)/2$ the omitted
tail is exponentially small compared to the bilateral Gaussian.
The scalar terms with $k\eps<(\log2)/2$ are exponentially small
in relative mass by strict concavity of their phase with maximum at
$\log2$. This proves the required expansion of the actual sum.

We verify that the same sum has the local Wick expansion defining
\eqref{b:R}. Set $I(x)=\pi^2/6-\Li_2(e^{-x})$. Its phase at
$(x,y,z')=\eps(i,j,k)$ is
\[
 I(x)+I(y)+I(z')-xy-(z')^2/2-\rho(x-z')^2/2 .
\]
The supremum of $I(y)-xy$ for $y\ge0$ equals $\pi^2/6-I(x)$,
as seen by differentiation and evaluation at infinity. This leaves
an upper bound $\pi^2/6+I(z')-(z')^2/2-\rho(x-z')^2/2$,
maximized only at $x=z'=\log2$. There $y=\log2$ is the unique
maximizer as well. Outside each fixed neighborhood of this point
there is a strict gap. A maximizing sequence must have $x,z'$ close
to $\log2$, which bounds $y$ by the term $-xy$.
The negative Hessian at the saddle, $A+I_3$, is positive definite.
For a direct tail bound use
$\log(1/(q)_i)\le I(\eps i)/\eps$ and likewise for $j,k$.
The linear weight $e^{-y}$ gives a geometric sum in $j$,
and the displayed upper bound decays quadratically in $x,z'$ at
infinity. Thus all terms outside a fixed neighborhood are
exponentially negligible, and the local calculation of
\cite[Lemma~3]{iso} applies without change.

The case $s_0=-1$ exchanges the first two coordinates and changes
the sign of $\lambda$ and of $z$, preserving $z_1-z_2=2$.
The identities just proved on intervals of $t$ and all real
$T,\lambda\ne0$ extend as polynomial identities.
\end{proof}

\subsection{Uniformity over the real cone}
The first three leading forms suffice to identify the only
possible limiting direction, including on the boundary of the cone.

\begin{lemma}\label{b:phase}
Suppose ${\mathsf C}$ is real symmetric with ${\mathsf C}e=0$, and $0\ne z\in\R^3$
satisfies $R_2({\mathsf C},z,0)=R_3({\mathsf C},z,0)=R_4({\mathsf C},z,0)=0$.
Then $z$ is a multiple of a permutation of $(1,-1,0)^t$.
\end{lemma}
\begin{proof}
Put $q_0=z^{[2]}$ and $r'={\mathsf C}q_0$. By \eqref{b:derivative} the
coefficients of $Y^2,Y^3,Y^4$ in $z^tl$ vanish. To compute them,
write $z\odot r'$ for the componentwise product. Iterating
\eqref{b:implicit} gives
\[
 y=Yz+\tfrac12Y^2r'+\tfrac12Y^3 {\mathsf C}(z\odot r')+O(Y^4).
\]
Using $L(y)=y^2/2-y^4/12+O(y^6)$ componentwise gives
\[
 \sum_i z_i^3=0,\qquad q_0^tr'=0,\qquad
      \frac58\sum_i z_i(r'_i)^2-\frac1{12}\sum_i z_i^5=0.
\]
If all entries are nonzero, normalize and permute to get
$z=(u,v,-1)^t$ with $1>u\ge v>0$ and $u^3+v^3=1$.
Then $\sum z_i^5<0$. On the other hand $r'$ is orthogonal to
$e$ and $q_0$, hence $r'=a(1-v^2,u^2-1,v^2-u^2)^t$. Consequently
\[
 \sum_i z_i(r'_i)^2
 =a^2\bigl(u(1-v^2)^2+v(1-u^2)^2-(u^2-v^2)^2\bigr)\ge0 ,
\]
since $u^2-v^2\le u^2(1-v^2)$ and $u^4\le u$. This is impossible.
One coordinate vanishes, and the cubic equation proves the claim.
\end{proof}

\begin{proof}[Proof of the real bound in Theorem~\ref{b:thm}]
Suppose a sequence of connected matrices and real shifts satisfying
the five equations has
$\|v\|_\infty\to\infty$. First take
$\lambda=1/\|v\|_\infty$. Pass to a subsequence on which
$z=\lambda v$ and ${\mathsf C}$ converge to $z_*$ and ${\mathsf C}_*$.
We have $\|z_*\|_\infty=1$ and $\|{\mathsf C}_*\|_{\rm op}\le1$.
Since $J_2,\ldots,J_6$ vanish, continuity of \eqref{b:R} gives
$R_j({\mathsf C}_*,z_*,0)=0$ for $2\le j\le6$. By Lemma~\ref{b:phase} the
limiting vector
is $r$ after permutation. Rescale $\lambda$ by a factor tending
to one to use \eqref{b:chart} exactly. By \eqref{b:initial} we have
$c_* =0$, so $b,c,d,\lambda\to0$. Also $|a_*|\le1/\sqrt3$
because ${\mathsf C}_*(1,1,-2)^t=3a_*r$.

In these coordinates each polynomial $R_j$ has a decomposition
\begin{equation}\label{b:columns}
 R_j=bU_j+cV_j+\lambda a W_j+
                 d(d^2-\lambda^2/4)S_j
\end{equation}
with polynomial coefficients. First subtract the values at
$b=0$ and then at $b=c=0$, extracting the first two factors.
When $b=c=0$ but $d$ is arbitrary, the moving solution has the form
\[
 y=ur+(Yd/2)e_3,\qquad
 u=Y+a\bigl(L(u)-L(Yd/2)\bigr).
\]
Hence $z^tl=(d/2)L(Yd/2)$ is independent of $a$. By
\eqref{b:derivative}, subtracting the value at $a=0$ from
$R_j(0,0,d,a,t,\lambda)$ produces a polynomial divisible by
$\lambda a$. What remains is the block specialization
$\lambda^{j+1}j_j(d/\lambda)$ by Lemma~\ref{b:base}, a polynomial
multiple of $d(d^2-\lambda^2/4)$.

At the limit $b=c=d=\lambda=0$, drop stars on $a$ and use
$Y=u-aL(u)$. The four columns in \eqref{b:columns}, viewed as
series in $Y$ beginning in degree three, are, up to nonzero
constant factors,
\begin{equation}\label{b:limitcolumns}
 YL,\qquad L^2,\qquad
 Y\frac{\log(1-a\tanh u)+aY}{a},\qquad Y^3 .
\end{equation}
For the first two this follows by \eqref{b:var}. For the third use
\eqref{b:det}, subtracting the term of degree two, and for the
last use the scalar $j_2$ and homogeneity. At $a=0$ the quotient
is interpreted by taking the limit with $u$ fixed.

For an explicit check multiply the first column by two, taking
the columns in the order
$2YL,L^2,Y(\log(1-a\tanh u)+aY)/a,Y^3$.
The determinants formed from the coefficients of $u^3,u^4,u^5,u^6$
and of $u^3,u^4,u^5,u^7$ are respectively
\[
 \frac{(a^2-1)(36a^4+9a^2-2)}{2160},
 \qquad
 \frac{a(a^2-1)(18a^4-8a^2-3)}{1440}.
\]
These follow by expanding $L=\log\cosh u$ and $Y=u-aL$.
The first is $1/1080$ at zero. The second is nonzero for
$0<|a|\le1/\sqrt3$, since $18a^4\le6a^2$. The change of series
variable is triangular through degree seven. Thus the five rows
indexed by $J_2,\ldots,J_6$ contain a nonzero minor at the limit.
It stays nonzero along the
sequence for all sufficiently large indices. Thus
$b=c=a=0$ and $d(d^2-\lambda^2/4)=0$ exactly. In particular
${\mathsf C}_{13}={\mathsf C}_{33}=0$, so the row sums force ${\mathsf C}_{23}=0$ as well.
Then $A=2(I-{\mathsf C})^{-1}-I$ splits off its third coordinate, a
contradiction.

For effectivity test successive integers $m\ge1$ by real quantifier
elimination. Ask whether there exist a real positive definite
connected symmetric matrix $A$ with $Ae=e$, a matrix $G$ with
$(A+I)G=I$ and a real shift $\beta$ satisfying the five equations
and $\|G\beta\|_\infty>m$. These conditions are polynomial over
$\Q$ by \eqref{b:R} at $\lambda=1$, with $z=G\beta$. The first
negative answer gives the required bound, and the preceding argument
ensures termination.
\end{proof}

\section{Pole estimates at fixed total shift}\label{b:poles}

Fix $T\in\C$ and let $A=A^t$ and $\beta$ have entries in the function
field of a smooth irreducible projective complex curve. Assume
\[
 Ae=e,\qquad e^t\beta=T,\qquad J_2=\cdots=J_6=0
\]
identically. Assume also that $A$ is generically connected and
admits a real positive definite specialization. In particular
$\det(I+A)$ is nonzero in the function field. The specialization
will only impose bounds on quantities that turn out to be constant.
At an arbitrary place use a nonarchimedean absolute value trivial
on the constants, with $|\cdot|$ on vectors and matrices denoting
the maximum over entries. We may pass to finite extensions.

\begin{proposition}\label{b:sc:theorem}
Put $N=\max(1,|{\mathsf C}|)$. Then $|v|\le N^2$. More precisely,
suppose $z=\lambda v$ is in the chart \eqref{b:chart}, with
$|\lambda|<1$ and $|b|<1$. For
\begin{equation}\label{b:sc:M}
              M=\max(1,|a|,\sqrt{N|c|},N|b|)
\end{equation}
one has
\begin{equation}\label{b:sc:strong}
                        |\lambda|MN\ge1 .
\end{equation}
\end{proposition}

The sharper estimate will be essential when the leading part of
the covariance is supported on a coordinate difference. To separate
the two scales we use a Gaussian representation in which all scalar
vertices are odd.

\subsection{An odd expansion}
For this proof we record a second Gaussian expression for the
$J_j$. Let $X$ be a centered formal Gaussian with covariance
$-2\eps {\mathsf C}$. Then, in orders $j\ge2$, the logarithmic expansion
is the corresponding part of
\begin{equation}\label{b:sc:euler}
 \log\mathbb E\exp\left(
 \sum_{m\ge0}\eps^{2m-1}\sum_{i=1}^3 p_m(X_i+2\eps v_i)
                       \right).
\end{equation}
All $p_m$ are odd, $p_0(0)=0$ and
$p_0'(x)=-\log\cosh(x/2)$, so $p_0$ starts in degree three.

For the derivation first take $A$ real positive definite with
$Ae=e$, $I-A$ positive definite on $e^\perp$, and $\beta$ real. Integrate the rank-three product
for the identity matrix with a random twist of mean $\eps\beta$ and
covariance $\eps(I-A)$. The Gaussian moment generating function
gives the desired sum exactly. Near zero the identity-matrix product
is a product of $(-e^{-w}q^{1/2};q)_\infty$ by Euler's identity.
Its scalar logarithmic expansion has phase with derivative
$-\log(1+e^{-w})=-\log2+w/2-\log\cosh(w/2)$.
The midpoint Euler--Maclaurin term at order $2m-1$, $m\ge1$,
is $-\mathrm B_{2m}(1/2) f^{(2m-1)}(w)/(2m)!$ with
$f(w)=\log(1+e^{-w})$. Removing its constant term makes it odd,
and only $m=1$ requires such removal. The linear term of the
phase is constant along the Gaussian support. To complete the
square with the quadratic term $w^2/4$, diagonalize $A$ on
$e^\perp$. At an eigenvalue $\alpha$ the variance becomes
\[
 \eps\left((1-\alpha)^{-1}-1/2\right)^{-1}
       =2\eps\frac{1-\alpha}{1+\alpha},
\]
and the mean is multiplied by $2/(1+\alpha)$. The component along
$e$ is deterministic and unchanged. This gives covariance
$-2\eps{\mathsf C}$ and mean $2\eps v$ as asserted.
The logarithm of the remaining prefactor contributes no terms in
orders at least two.

For justification, before integrating the twist, write $u=\eps n$
and use the centered twist variable on $e^\perp$. The negative of
the joint quadratic form in the leading exponent has a positive
definite twist block and Schur complement $A$. The entropy terms
are concave. The joint maximum occurs at twist zero and
$u=(\log2)e$, and the global quadratic upper bound together
with the factorial bound in Lemma~\ref{b:base} makes the omitted
tails exponentially negligible outside any fixed neighborhood.
Inside that neighborhood the scalar expansions and Taylor expansions with Gaussian
moments give \eqref{b:sc:euler}. The coefficient identities are
rational in the matrix entries and shifts, hence valid throughout
the algebraic domain.

In the formal logarithm retain the connected Wick diagrams.
Explicitly, expand each $p_m$ into monomials. A vertex of degree $r$
has $r$ factors, each either a mean or a Gaussian factor. A pair
of Gaussian factors gives an edge. The weight factors over the
connected components, so the labelled exponential formula, or
grouping the expansion by set partitions of its vertices, gives
the connected diagrams after taking the logarithm. For $V$ vertices,
$E$ edges, $q$ mean factors and vertex indices $m_i$, the order is
\begin{equation}\label{b:sc:count}
         j=E+q+2\sum_i m_i-V,\qquad
         \sum_i(r_i+4m_i-2)=2j-q .
\end{equation}
Each summand in the last sum is positive. Thus the number of
vertices, their degrees and their indices are bounded at each fixed
order, even though the exponential in \eqref{b:sc:euler} contains a
factor of $\eps^{-1}$.

\subsection{The first variation in the difference chart}
We calculate the terms that will survive reduction after rescaling. In \eqref{b:chart} take
$b=\lambda B$, $c=\lambda H$, $d=\lambda T$ and put $E_j=R_j/\lambda$.
To see that $E_j$ is polynomial, first set $\lambda=0$.
With $q_0=(1,1,0)^t$ and $c=0$ we have ${\mathsf C}q_0=ar$.
At $z=r$ this gives
\[
        y=ur,\quad L=L(u),\quad Y=u-aL,\quad l=Lq_0,
 \qquad \det(I-{\mathsf C}D_y)=(1-a\tanh u)^2 .
\]
The phase is quadratic by \eqref{b:derivative}. Applying
\eqref{b:var} and \eqref{b:det} to the first-order terms shows that
$\sum_{j=2}^5 E_jY^{j+1}$ at $\lambda=0$ is, through degree six, the negative of
\begin{equation}\label{b:M}
 \mathcal D=2BYL+HL^2+Y\log(1-a\tanh u)+aY^2 .
\end{equation}
Here the last term cancels the degree-two part, and $Y=u+O(u^2)$
makes the coefficient change triangular with unit diagonal. The
phase variation in $d$ vanishes because the third entry of $l$ is
zero. The other two terms from the phase use $\delta z^tl=BL$ and
$l^t\delta {\mathsf C}\,l=HL^2$. In particular all $R_j$ are divisible by
$\lambda$, and only the phase and $J_0^A$ contribute to $E_j$ at
$\lambda=0$.

\subsection{Rescaling the two directions}
Choose elements $\delta,\eta$ with
$|\delta|=1/M$, $|\eta|=M/N$, adjoining a square root if
necessary. Both are integral since $M\le N$. Write
\begin{equation}\label{b:sc:change}
 t=\frac{t'}{\delta\eta},\quad
 a=\frac{a'}\delta,\quad c=\frac{\eta c'}\delta,\quad
 b=\eta b',\quad
 \lambda=\delta^2\eta\kappa,\quad d=\lambda T .
\end{equation}
The primed variables are integral by \eqref{b:sc:M}. In particular
$|b'|=N|b|/M$ and $|c'|=N|c|/M^2$. Suppose that \eqref{b:sc:strong}
fails. Since $|\delta^2\eta|=1/(MN)$, this means $|\kappa|<1$.
The crucial polynomial assertion is that
\begin{equation}\label{b:sc:R}
 R'_j=\kappa(\delta\lambda)^j J_j
     =\delta^{j-2}\eta^{-1}R_j
\end{equation}
is integral coefficientwise in $t',a',c',b',T,\delta,\eta,\kappa$
for $2\le j\le5$. To see this, set $\eps=\delta\lambda Z$
in \eqref{b:sc:euler} with $Z$ formal. Use the direction $r=(1,-1,0)^t$ and its orthogonal complement, spanned by
$(1,1,0)^t$ and $e_3$. Give a longitudinal factor scale $\delta$
and a transverse factor scale $\delta\eta$. The mean $2\delta Zz$
respects these scales. After taking out the scales on the two
legs, every covariance is divisible by $\kappa$ with integral
polynomial quotient. Indeed the longitudinal, mixed and transverse
blocks of ${\mathsf C}$ have respective denominators accounted for by
$1/(\delta\eta)$, $1/\delta$, $\eta/\delta$. For the last block
use ${\mathsf C}e=0$ and ${\mathsf C}_{33}=c$. The term in $t$ is $-t rr^t$
and does not enter the mixed block.

Every monomial vertex has a transverse factor. The pure
longitudinal tensor cancels since $\sum_i r_i^{\,k}=0$ for
odd $k$, where here the $r_i$ are entries of the vector $r$.
Thus a vertex of odd degree $k$ and index $m$, after the factor
$\eps^{2m-1}$, supplies at least
\[
        \delta^{k+6m-3}\eta^{2m}\kappa^{2m-1}
\]
in the scales, ignoring powers of $Z$. The first two exponents
are nonnegative. Each edge supplies $\kappa$, and
$E\ge V-1$ by connectedness. The initial $\kappa$ in
\eqref{b:sc:R} absorbs the only possible deficit. This proves the
polynomial assertion.

At $\kappa=0$ the first equation reduces by \eqref{b:initial} to
$-b'(1-b^2/4)$. As $|b|<1$, its vanishing modulo $\kappa$ gives
$b'\equiv0\pmod\kappa$. At $\kappa=b'=0$ the second equation
is $-c'/4$, so $c'\equiv0\pmod\kappa$ as well. Write
$b'=\kappa B'$, $c'=\kappa H'$ with $B',H'$ integral.
Now $E'_j=R'_j/\kappa$ is again an integral polynomial because
its numerator after the substitution vanishes at $\kappa=0$.

The constant term at $\kappa=0$ can be found with $\delta,\eta$
invertible as indeterminates. Then $E'_j=\delta^j E_j$ with
$B=B'/\delta^2$, $H=H'/\delta^3$. In \eqref{b:M} substitute
$u=\delta u'$, $Y=\delta Y'$ and divide by $\delta$. Thus the
negative of the reduced series of $E'_j$ has the form
\[
 2B'Y' L_\delta+H' L_\delta^2+
 Y'\log\left(1-a'\frac{\tanh(\delta u')}{\delta}\right)
       +a'(Y')^2,\qquad
 L_\delta=\frac{L(\delta u')}{\delta^2},\quad
 Y'=u'-a'L_\delta .
\]
All coefficients used here are polynomials in $\delta$, so this
calculation is valid also when $\delta$ has zero reduction.
The coefficients of $(u')^3,(u')^4,(u')^5$ give successively in
the residue field
\[
 B'=(a')^2,\qquad
 H'=4a'((a')^2-\delta^2)/3,\qquad
 (a')^2((a')^2-\delta^2)=0 .
\]
If $M>1$, then $\delta$ reduces to zero and so does $a'$.
But $b',c'$ already reduce to zero, contradicting the definition
of $M$, which makes at least one of $a',b',c'$ a unit.

We have proved $M=1$. Take $\delta=1$. Then $E'_j=E_j$,
$B'=B$, $H'=H$, and $a'=a$. Although $t$ may have a pole,
the polynomials in $B,H,a$ are integral after fixing the other
scaled parameters, and have exactly the reductions in \eqref{b:M}.
The displayed residue equations now give $a\equiv s_0$, $B\equiv s_0^2$, $H\equiv0$ modulo the maximal ideal, with
$s_0\in\{0,1,-1\}$.

\subsection{Recovering exact equalities}
The limiting equations have three solutions. We use the exact
specializations from Lemma~\ref{b:base} to show that a solution
reducing to any one of them equals it. For $2\le j\le5$, subtract
the value of $E_j$ at
$(B,H,a)=(s_0^2,0,s_0)$ while keeping $t,T,\lambda$ fixed.
Since the difference in each variable is divisible by the
corresponding coordinate difference, Lemma~\ref{b:base} gives
\begin{equation}\label{b:linear}
 (E_j)_j=\mathcal M
 \begin{pmatrix}
   B-s_0^2\\ H\\ a-s_0\\ \lambda^2 j_2(T-s_0^2)
 \end{pmatrix}.
\end{equation}
The last column consists of $\lambda^{j-2}j_j(D)/j_2(D)$ with
$D=T-s_0^2$, interpreted as a polynomial quotient. The scalar
Euler--Maclaurin formula gives the divisibility because $j_j$ vanishes
at all three simple roots of $j_2$. Since $|\lambda|<1$, the last
column reduces to the column of $Y^3$ in the $Y$-coefficient basis.
The other columns are integral as well. Indeed the polynomial
identity for $E'_j$ at $\delta=1$ permits taking differences in
$B,H,a$ while keeping the remaining scaled parameters fixed.

For explicit verification use the $u$-coefficient basis and negate
the first three columns. The first three reduced columns are
the derivatives $\mathcal D_B,\mathcal D_H,\mathcal D_a$ at the displayed residue point
with $u$ fixed. Differentiation of the substitution $Y=u-aL$
costs no extra column because $\mathcal D$ vanishes there identically.
For $s_0=\pm1$ this follows from
$\log(1-s_0\tanh u)=-s_0u-L(u)$, and for $s_0=0$ it is immediate.
For $s_0=0,1$ the four rows $u^3,\ldots,u^6$ give respectively
\[
 \begin{pmatrix}
 1&0&0&1\\0&1/4&1/3&0\\-1/6&0&0&0\\0&-1/12&-2/15&0
 \end{pmatrix},\qquad
 \begin{pmatrix}
 1&0&-2&1\\-1/2&1/4&1/3&-3/2\\-1/6&0&1/6&3/4\\
 1/6&-1/12&-13/60&1/8
 \end{pmatrix}.
\]
Their determinants are $1/1080$ and $43/1080$. For $s_0=-1$
the determinant is unchanged by the symmetry $u\mapsto-u$,
$a\mapsto-a$, $H\mapsto-H$. Each nonzero rational number is
a unit at our place. Thus \eqref{b:linear} has full column rank
over the residue field and hence also over the function field.
As each $E_j$ vanishes, all four entries of the vector on the right
vanish exactly. In particular $a=s_0$ and $c=0$.
At the real positive definite specialization, $|{\mathsf C}_{13}|<1$ in the
ordinary real absolute value. Therefore $s_0=0$. The third row of
${\mathsf C}$ vanishes identically by its row sum, contradicting generic
connectedness. This proves \eqref{b:sc:strong}.

\begin{proof}[Completion of the proof of Proposition~\ref{b:sc:theorem}]
Suppose $|v|>N^2$ and scale to $|z|=1$. First apply the polynomial
count for \eqref{b:sc:R} with $|\delta|=1/N$ and $\eta=1$.
There is no need to assume the chart condition in this step.
All three coordinates have the same scale, so only
$|z|\le1$, $|\delta {\mathsf C}|\le1$ and
$|\kappa|=|\lambda|N^2<1$ are used. In the residue field
$\sum_i z_i=0$ by the total shift, and $\sum_i z_i^3=0$
by $R'_2$ at $\kappa=0$. Thus $3z_1z_2z_3=0$ there. The residue
vector is nonzero, so after permutation and unit rescaling we reach
the chart $z_1-z_2=2$, $|b|<1$. Since $M\le N$,
\eqref{b:sc:strong} gives a contradiction.
\end{proof}

\section{Gaussian moments and the leading covariance}\label{h:moments}

At fixed total shift, the three free entries of the matrix and the
two remaining shifts give a system of five equations in five
variables. We shall prove that every connected positive definite
solution is isolated, even over the complex numbers.

\begin{theorem}\label{h:main}
Fix the total shift $T\in\C$. In the space $Ae=e$, $A=A^t$,
$e^t\beta=T$, every solution of
\[
                    J_2=J_3=J_4=J_5=J_6=0
\]
with $A$ real positive definite and connected is an isolated
complex solution. There are at most $43\,740$ such ordered pairs
$(A,\beta)$ for each $T$. For this assertion $\beta$ may be complex, and $A$ need
not have rational entries.

There is an algorithm producing a finite set of rational triples
containing every modular triple with $Ae=e$ and $A$ connected.
\end{theorem}

Theorem~\ref{b:thm} restricts the possible totals of modular triples.
The assertion about isolated points at fixed $T$ uses only the
radial equations. We continue in the function field of
Section~\ref{b:poles}. Write $H=e^\perp$ and put
\[
             K=4G-2I=-2{\mathsf C},\qquad h=2G\beta .
\]
Then $Ke=0$ and $e^th=e^t\beta=T$. The covariance in
\eqref{b:sc:euler} is $\eps K$. Its leading term at a pole acts
on $H$, where the cubic part of the exponent factors into three
distinct linear forms. We show first that the image of that term
is one of the three lines, and then that the determinant on $H$
is constant. A final estimate on the rate of approach to the line
will force a zero row of $K$ on the entire curve.

Hereafter $\delta$ denotes a local parameter at a place of the
curve, allowing Puiseux extensions when required. We use $h$ for
twice the transformed shift, reserving $v$ for a direction in $H$.

\begin{theorem}\label{h:hp:th}
If $K$ is nonconstant, then $\det(K|_H)$ vanishes identically.
At every pole of $K$, after permutation and a choice of local
parameter, there are a positive integer $m$ and a local function
$\eta$ with $\operatorname{ord}_\delta\eta\ge 2m$ such that
\[
 K=\delta^{-m}(u+\eta v)(u+\eta v)^t,\qquad
 u=(1,-1,0)^t,\quad v=(1,1,-2)^t .
\]
Moreover $h_1-h_2$ has pole order at most $m$, and $h_1+h_2$
and $h_3$ are regular there.
\end{theorem}

\subsection{Coordinates at a pole}
In the remaining moment calculations write $L(w)=\log\cosh(w/2)$
and $\psi(w)=-\int_0^w L(x)\,dx=-w^3/24+O(w^5)$, so
$p_0=\psi$ in \eqref{b:sc:euler}. Put $\Psi(y)=\sum_i\psi(y_i)$
and $B_j(y)=\sum_i p_j(y_i)$ for $j\ge1$. For a centered formal
Gaussian $Y$ with covariance $\eps K$ we may rewrite
\eqref{b:sc:euler} as
\begin{equation}\label{h:hp:integral}
 \log\mathbb E\exp\left\{
   \frac{\Psi(Y+\eps h)}{\eps}
   +\sum_{j\ge1}\eps^{2j-1}B_j(Y+\eps h)\right\},
\end{equation}
where each $B_j$ is a sum of odd functions analytic at zero.
The logarithm in \eqref{h:hp:integral} is affine in $\eps$ through
order six on our curve. Formal Gaussian expectations below are
given by Wick pairings, even for a singular or complex covariance.

For a function $f$ write $\nu f=-\operatorname{ord}_\delta f$,
with $\nu0=-\infty$. For vectors and matrices take the maximum
over entries. Put
\[
 m=\max(0,\nu K),\qquad a=(h_1-h_2)/2,\quad B=(h_1+h_2)/2,
 \qquad \alpha=\nu a,\quad\gamma=\nu B .
\]
Thus $h=(a+B,-a+B,T-2B)^t$. By Proposition~\ref{b:sc:theorem},
\begin{equation}\label{h:weak}
                         \nu h\le 2m .
\end{equation}
If $\alpha>\max(0,\gamma)$, there is the sharper inequality
\begin{equation}\label{h:strong}
 \alpha\le m+\max\left(0,\nu K_{13},
                   (m+\nu K_{33})/2,\ m+\gamma-\alpha\right).
\end{equation}
Indeed take $\lambda=2/a$ and $z=\lambda G\beta=h/a$ in
\eqref{b:chart}. Then $z_1-z_2=2$. Denote the three chart
parameters by $a_{\rm ch},b_{\rm ch},c_{\rm ch}$ to distinguish
the first from the present $a$. They are $K_{13}/2,2B/a,-K_{33}/2$,
respectively. The hypotheses on $\alpha$ give $|\lambda|<1$
and $|b_{\rm ch}|<1$.
Taking pole orders in \eqref{b:sc:strong} gives \eqref{h:strong}.
These bounds apply after any permutation. If $K$ is constant,
\eqref{h:weak} makes $h$ regular everywhere and hence constant, so
$A,\beta$ are constant as well.

\subsection{A finite binary-cubic obstruction}
\begin{lemma}\label{h:hp:binary}
Let $Y$ be a centered Gaussian with invertible complex covariance
in dimension two. Let $P$ be the sum of a binary cubic with three
distinct linear factors and a linear form. The coefficients of
$t^4,t^6,\ldots,t^{12}$ in $\log\mathbb E\exp(tP(Y))$ cannot all
vanish. The same assertion holds for
\[
 \log\mathbb E\exp(a t^4+b t^3 N+c t^2 N^2+d tN^3)
\]
with $N$ standard normal and $(a,b,c,d)\ne0$.
\end{lemma}

\begin{proof}
Choose isotropic coordinates $x,y$ for the binary Gaussian,
so $\mathbb E[x^i y^j]=[i=j]\,i!$. Write
\[
               P=ax^3+bx^2y+cxy^2+dy^3+ux+vy .
\]
Here are the two finite calculations used below. For the binary
series and the scalar series respectively let $M_n$ and $S_n$ be
the coefficients of $t^{2n}$ before taking the logarithm. Then
\[
 \begin{aligned}
 M_n&=\sum\frac{(3i+2j+k+g)!}{i!j!k!l!g!h!}
              a^i b^j c^k d^l u^g v^h,
 &g&=n-2i-j+l,\quad h=n+i-k-2l,\\
 S_n&=\sum\frac{(2m)!}{2^m m!\,i!j!k!l!}
              a^i b^j c^k d^l,
 &l&=2n-4i-3j-2k,\quad 2m=j+2k+3l .
 \end{aligned}
\]
In the first sum range over $i,j,k,l\ge0$ of sum at most $2n$
with $g,h\ge0$. In the second range over $i,j,k\ge0$ with
$l\ge0$. These are the ordinary Gaussian moment formulas.
For $D=M,S$ put $I_D=(n!D_n-D_1^n:2\le n\le6)$. Both series
are even, so these generators give exactly the required vanishings.

The following table reports reduced Gr\"obner bases over
$\mathbb F_{1009}$ for $I_D$ with the indicated substitutions.
Each parenthesis in the middle column lists simultaneous equations
setting the displayed polynomials to zero.
\[
\begin{array}{c|l|c}
 D&\text{charts}&\text{basis in each chart}\\ \hline
 M&(a-1,d-1),\ (a-1,c-1,d),\ (b-1,c-1,a,d)&\{1\}\\
 M&(a-1,v-1,c,d),\ (b-1,v-1,a,c,d)&\{1\}\\
 S&(d-1),\ (c-1,d),\ (b-1,c,d),\ (a-1,b,c,d)&\{1\}
\end{array}
\]
To reproduce the table, work in the polynomial ring on
$a,b,c,d,u,v$ in that order with degree reverse lexicographic
order. Form $I_D$ by the two displayed sums, adjoin the entries
of one parenthesis, and compute the reduced basis. All factorials
in denominators are units.

We explain why this computation over one finite field suffices.
If there were a counterexample over $\mathbb C$, there would be
one over $\overline{\mathbb Q}$ by the Nullstellensatz, including
the required nonvanishing by localization. Use a valuation over
$1009$, extended to algebraic elements. For the scalar series
the substitution $t\mapsto st$ gives weights $4,3,2,1$.
Scale to make all coefficients integral with at least one unit.
After reduction and rescaling over the algebraic closure of the
residue field one of the four scalar charts applies.

For the binary series use the substitution $(x,y)\mapsto(sx,y/s)$,
which preserves all Gaussian moments, together with an overall
scaling of $P$. The weights of $a,b,c,d,u,v$ in the first
operation are $3,1,-1,-3,1,-1$. Both signs occur among nonzero
coefficients, since otherwise the cubic has a repeated factor.
Choose $\operatorname{ord}s$ to equate the smallest valuations
in the two sign groups after scaling. This is possible since the
two minima are continuous piecewise linear functions of opposite
strict monotonicity, with rational breakpoints and slopes.
The overall scaling now makes the coefficients integral with at
least one unit of each sign.

If the reduced cubic is nonzero, exchange $x,y$ as needed.
A nonzero pair of opposite weights can be set equal to $1,1$
by the two scalings over the residue field closure. If a pure
cube is present, take $a\ne0$ and use the first nonzero entry
among $d,c,v$ as partner. Otherwise take $b\ne0$ and use $c$
or $v$. This yields exactly the five binary charts.

It remains possible that only the linear part survives. Now
$u,v$ are units, so normalize them both to one before reduction,
using unit scalings. Write $z=(x+y)/2$, $w=(x-y)/2$. They are
independent with variances $1/2,-1/2$. Write the cubic part as
$Az^3+Bz^2w+Czw^2+Dw^3$, with all coefficients of positive
valuation. Removing the factor $e^{t^2}$ from the expectation
translates $z$ to $z+t$ in the cubic by Gaussian translation.
Choose $\pi$ with valuation
\[
 \min\{\operatorname{ord}A/4,\operatorname{ord}B/3,
           \operatorname{ord}C/2,\operatorname{ord}D\}>0
\]
and replace $t$ by $t/\pi$ in this translated series. The exponent
has integral coefficients and reduces to
\[
       \overline{A/\pi^4}\,t^4+
       \overline{B/\pi^3}\,t^3w+
       \overline{C/\pi^2}\,t^2w^2+
       \overline{D/\pi}\,tw^3.
\]
At least one coefficient is nonzero. All operations through
degree twelve are integral at $1009$, and removing the quadratic
exponential and rescaling have preserved the required logarithmic
vanishings. Absorb a square root of $-1/2$ into the coefficients
to make $w$ a standard Gaussian. The four scalar charts again
give a contradiction.
\end{proof}

\paragraph{Why order six matters for the binary calculation.}
In the binary formula take $a=d=1$ and write
$Q_j=j!M_j-M_1^j$. At $(b,c,u,v)=(9,18,28,4)$ modulo $31$ the
cubic discriminant is $6$, and
\[
 (Q_2,Q_3,Q_4,Q_5,Q_6)=(0,0,0,0,5),\qquad
 \frac{\partial(Q_2,Q_3,Q_4,Q_5)}{\partial(b,c,u,v)}
 =\begin{pmatrix}
 22&25&24&27\\4&26&21&7\\16&10&14&24\\14&4&27&13
 \end{pmatrix}.
\]
The determinant is $27$ modulo $31$. Hensel's lemma therefore
lifts the first four equations to $\Z_{31}$ with the discriminant
and $Q_6$ both nonzero. By the Nullstellensatz the same equations
and inequations admit a complex solution. Thus the binary
obstruction genuinely needs order six. This example concerns the
limiting moment problem alone.

\subsection{A scalar quartic}
\begin{lemma}\label{h:hp:one}
For a standard normal $N$, the vanishing of the coefficients
of $t^{2j}$, $2\le j\le6$, in
\[
   \log\mathbb E\exp\{t(AN^3+BN)+t^2(CN^4+DN^2)\}
\]
implies $A=C=D=0$.
\end{lemma}
\begin{proof}
Write $M_j$ for the even coefficients before taking the logarithm.
They are
\[
 M_j=\sum_{i+k+2h+2l=2j}
 \frac{(2j+2i+2h-1)!!}{i!k!h!l!}\,A^i B^k C^h D^l .
\]
Rescaling $t$ allows the two cases $A=1$ and $A=0,C=1$
whenever $(A,C)\ne(0,0)$. In each case the reduced
degree reverse lexicographic basis over $\Q$ of
$(j!M_j-M_1^j:2\le j\le5)$ is $\{1\}$, using the remaining
variables in the displayed order. Thus $A=C=0$.
The logarithm then equals
$-\frac12\log(1-2Dt^2)+B^2t^2/(2(1-2Dt^2))$.
The coefficients of $t^4,t^6$ are $D(D+B^2)$ and
$D^2(4D/3+2B^2)$, forcing $D=0$.
\end{proof}

\subsection{Selecting the leading direction}
We begin the proof of Theorem~\ref{h:hp:th}. Fix a pole of $K$, so
$m>0$. Write $K=\delta^{-m} M_\delta$ with $M_0\ne0$ and set
$b=\lim_{\delta\to0}\delta^{2m}h$, which exists by \eqref{h:weak}.
Since $T$ is constant, $b\in H$. Put
\[
 P_3(y)=-\tfrac1{24}\sum_i y_i^3,\qquad
 P_3|_H=-y_1y_2y_3/8 .
\]
Take $\eps=\delta^{3m}t^2$ in \eqref{h:hp:integral}. Write
$Y=\delta^m tY_\delta$ with covariance $M_\delta$ for $Y_\delta$.
The cubic survives and every higher term tends to zero. We obtain
\begin{equation}\label{h:first}
      \mathbb E\exp\{tP_3(Y_0+t b)\}=\exp(\xi t^2)+O(t^{14})
\end{equation}
for some constant $\xi$. All such limits are coefficientwise.
Each coefficient of $t$ uses only finitely many Gaussian moments,
polynomial in the covariance. In particular the linear coefficient
of the logarithm in $t^2$ has a finite limit. The next five vanish before the limit is taken.

If $M_0$ is invertible on $H$, translate by $tb$ and complete
the square. Up to an exponential in $t^2$ we have the moments
of $P_3(Y_0)+b^t(M_0|_H)^{-1}Y_0$. This contradicts
Lemma~\ref{h:hp:binary}. Hence $M_0=uu^t$ with $u\ne0$ and
$Y_0=uN$ for a standard scalar Gaussian $N$.

The exponent $tP_3(uN+t b)$ is a sum of multiples of
$tN^3,t^2N^2,t^3N,t^4$. The scalar part of
Lemma~\ref{h:hp:binary} makes all four coefficients zero.
In particular $P_3(u)=0$. After permuting and absorbing a
nonzero constant in the local parameter, we can take
\[
 u=(1,-1,0)^t,\qquad v=(1,1,-2)^t,\qquad b=b_1u+b_2v .
\]
Now $P_3(uN+t b)=-t b_2(N+t b_1)^2/4+(t b_2)^3/4$.
The vanishing of the coefficient of $t^2N^2$ in the exponent
gives $b_2=0$, or equivalently $\gamma<2m$.

\subsection{The scale transverse to the line}
Complete the square in the two coefficients of $u,v$ to write
\begin{equation}\label{h:hp:coord}
 K=\delta^{-m}(u+\eta v)(u+\eta v)^t+pvv^t,\qquad
 j=\operatorname{ord}_\delta\eta>0,\quad \ell=\nu p<m .
\end{equation}
Here the whole unit factor of the $uu^t$ coefficient has been
absorbed into $\delta$ by taking a local $m$th root. Allow $j=+\infty$
or $\ell=-\infty$ if the corresponding function is zero. Set
\[
 s_0=\max(0,m-j,(m+\ell)/2),\qquad s=\max(s_0,\gamma/2).
\]
Then $0\le s<m$. From \eqref{h:hp:coord},
$\nu K_{13}\le s_0$ and $\nu K_{33}\le 2s_0-m$.
We claim $\alpha\le m+s$. Otherwise $\alpha>m+s>2s\ge\gamma$
and $m+\gamma-\alpha<s$, so \eqref{h:strong} gives the contradiction
$\alpha\le m+s$. This is where the sharper shift estimate is used.

Suppose $s>0$. Set $\eps=\delta^{m+2s}Z$ and use independent
centered Gaussians $X,Y$ with variances $Z,\delta^{2s-m}pZ$.
The three arguments in \eqref{h:hp:integral} are now
$W+D,-W+D,-2D+\eps T$, where
\[
 W=\delta^s(X+\delta^{m+s}aZ),\qquad
 D=\delta^m(\delta^{s-m}\eta X+Y+\delta^{2s}BZ).
\]
Let $a_*,\eta_*,B_*,p_*$ be the limits of
$\delta^{m+s}a,\delta^{s-m}\eta,\delta^{2s}B,\delta^{2s-m}p$,
respectively. These are regular after a possible square-root
extension. Since $s<m$, the terms in $D^3/\eps$ vanish. Oddness
of $\psi$ cancels the pure powers of $W$, and the first surviving
term is $-W^2D/(4\eps)$. The limiting exponent is
\[
 -\frac{(X+a_*Z)^2(\eta_*X+Y+B_*Z)}{4Z}.
\]
This computation is formal in $\sqrt Z$, with $X,Y$ of order one
in $\sqrt Z$. Averaging in $Y$ adds $p_*(X+a_*Z)^4/(32Z)$ to the
exponent with $Y$ set to zero. Write $V=X+a_*Z$ and $Z=t^2$.
Including the Gaussian in $X$ gives
\[
 \frac{-V^2/2-\eta_*V^3/4+p_* V^4/32}{t^2}
   +a_*V+(\eta_*a_*-B_*)V^2/4-a_*^2t^2/2 .
\]
With $V=tN$, the normalized integral has the form of
Lemma~\ref{h:hp:one}, apart from the factor $e^{-a_*^2t^2/2}$.
Its logarithm is affine in $t^2$ through degree twelve. Consequently
$\eta_*=p_*=B_*=0$. At least one of these three limits is nonzero by the
definition of $s>0$, a contradiction.

We have proved
\begin{equation}\label{h:control}
 \alpha\le m,\qquad\gamma\le0,\qquad
 \eta=O(\delta^m),\qquad p=O(\delta^m).
\end{equation}
Since $u,v$ are orthogonal with squared lengths $2,6$, the
determinant on $H$ is $12\delta^{-m}p$. It is regular at every
pole of $K$ and hence constant, say $12k$, on the projective
curve. At a real positive definite specialization, the eigenvalues
of $4G-2I$ are strictly between $-2$ and $2$. It follows that
$|k|<1/3$.

\section{The rate of approach and isolation at the all-half point}\label{h:last}

It remains to prove that the constant $k$ vanishes and to improve
$\eta=O(\delta^m)$ in \eqref{h:control} to
$\eta=O(\delta^{2m})$. We need polynomial identities controlling
orders of vanishing. Merely identifying the common zeros of the
limiting equations would lose the required information.

\subsection{A polynomial ideal from six moments}
We first give a finite calculation over $\Q$. Introduce variables
$p,c,b,d,z$ of weights $1,1,2,2,1$, respectively, and put
\[
 L_z(W)=z^{-2}\log\cosh(zW/2),\qquad
 H(W)=1+4c\,L_z(W)/W+4(c^2-d)(L_z(W)/W)^2 .
\]
Here $z$ homogenizes the equations. Each coefficient of $L_z$
is polynomial in $z$. Define
\begin{align}
 M_j&=(2j-1)!![W^{2j}]\exp(pW-2bL_z(W))H(W)^{-j-1/2},
                         \qquad 1\le j\le6,\label{h:mj}\\
 I&=(j!M_j-M_1^j:2\le j\le6),\qquad F=c(c^2-z^2).
 \label{h:ideal}
\end{align}
The generators of $I$ have weights $4,6,8,10,12$. As checks on
the expansion, their respective numbers of nonzero monomials
over $\Q$ are $17,46,100,190,329$.

\begin{lemma}\label{h:rate}
In $\Q[p,c,b,d,z]$ one has $z^{26}d^2\in I$ and
$z^{24}F^2\in I$.
\end{lemma}
\begin{proof}
We compare an upper and a lower bound on the dimension of the
weight-$30$ quotient. We give the computational details since the
passage back to characteristic zero is important here.

\smallskip\noindent\textit{The upper bound.}
The weight-$30$ space has dimension $13\,056$. For each $2\le j\le6$
multiply the $j$th equation by every monomial of weight $30-2j$.
Over $\F_{32003}$ these rows have rank $12\,952$. Equivalently,
the weight-$30$ quotient has dimension $104$. Here is
a shorter way to reproduce the rank without storing the rows.
\begin{enumerate}
\item Work over $\F_{32003}$ and truncate at $W^{12}$. For
$1\le i\le6$ use
\[
 [W^{2i}]L_z=\frac{(2^{2i}-1)\mathrm B_{2i}}{2i(2i)!}\,z^{2i-2}
\]
with $\mathrm B_{2i}$ the Bernoulli number. Expand \eqref{h:mj}
by ordinary series multiplication and the binomial theorem.
There are no denominators divisible by $32003$.
\item Form the five generators in \eqref{h:ideal} and compute a
reduced Gr\"obner basis in weighted degree reverse lexicographic
order with variables $p,c,b,d,z$ in that order and weights
$1,1,2,2,1$. There are $427$ leading monomials.
\item Loop over $i,j,k,l\ge0$ with $i+j+2k+2l\le30$. Of the
monomials $p^ic^jb^kd^lz^{30-i-j-2k-2l}$, exactly $104$ are
divisible by none of the leading monomials. The enumeration is
by weight, so that the exponents of $b,d$ each cost two units.
\end{enumerate}
A nonzero minor modulo $32003$ is nonzero over $\Q$, so
the dimension in characteristic zero is at most $104$.

\smallskip\noindent\textit{The lower bound.}
We construct restrictions of rank at least $104$ over $\Q$,
all of which kill $I$. Set $U=b-c^2+cp$. First restrict to
\[
                      d=U=F=0 .
\]
This gives $90$ independent values in weight $30$, since the quotient
has basis $p^i c^j z^l$ with $j<3$ and $i+j+l=30$ in that degree.
Next set $z=1,d=0$ and use the following substitutions, with
$\sigma=1,-1$ independently in each row where it occurs.
\[
\begin{array}{ccll}
\toprule
p&c&b&\text{relations}\\ \midrule
\sigma/2&0&1/2&\\
7\sigma/4&\sigma&5/4&\\
\sigma(5/4-w)&\sigma&3/4+w&w^2=0\\
w&v&-1/2&w^2=wv=v^2=0\\ \midrule
0&w&0&w^2=0\\ \bottomrule
\end{array}
\]
For the last restriction, take $p=1$ and substitute
\[
 b=c^2-c+F/2,\qquad d=4F/3
                  \quad\text{in }\Q[c,z]/(cF,z^2F).
\]
For clarity, verification that these restrictions kill all five
generators uses only the five polynomials in \eqref{h:ideal}.
For the first restriction replace $b$ by $c^2-cp$, $d$ by zero
and reduce by $c^3=cz^2$. For the table retain just constant and
linear terms in the displayed nilpotents. For the last restriction
divide by $cF,z^2F$ in lexicographic order $c>z$. In each case
the five remainders are zero. One recurrence for reproducing all
these substitutions is as follows. Write $V=pW-2bL_z$,
$H_i=[W^i]H$, $R_0=1$. For each $j$ and $1\le i\le 2j$ use
\[
 iR_i=\sum_{l=1}^i
 \left([W^{l-1}](V'H)-(i-l+(j+1/2)l)H_l\right)R_{i-l}.
\]
It follows by logarithmic differentiation, with $M_j=(2j-1)!!R_{2j}$.

The first four rows of the table contribute $2+2+4+3=11$
additional independent values. Their support points are distinct,
so the product of their local algebras is generated by $p,c,b$
by the Chinese remainder theorem. Ordinary degree at most ten
already spans it. Indeed the spaces spanned in successive degrees
increase strictly until closed under all three generators.
At the four types of support, $U$ has respective values
$1/2,2,1,-1/2$, so it is a unit in the product. It vanishes on
the first restriction. Thus multiply these representatives by $U$
and homogenize with $z$ to weight $30$, possible since their
weights after multiplication are at most $22$.

The last row adds one derivative value. Use
$z^{25}(z^2+2b)F$. Its value is $-w$ there. It vanishes on the
fourth row because $b=-1/2$, and on all earlier restrictions
because $F$ vanishes. Finally $p^{28}d,zp^{27}d$ vanish
on all preceding restrictions and have independent images $4F/3$
and $4zF/3$ on the last restriction. Independence follows by
cancelling $F$ in the polynomial ring and reducing modulo
$(c,z^2)$. Thus the total rank is at least $90+11+1+2=104$.

The two bounds agree. Consequently a homogeneous polynomial of
weight $30$ killing all the restrictions belongs to $I$. This
applies to both claimed polynomials, since $F^2=0$ also modulo
$(cF,z^2F)$. This proves the lemma.
\end{proof}

\subsection{Applying the ideal at the pole}
Return to the notation of \eqref{h:hp:coord} and \eqref{h:control}.
Take $s=0$, $\eps=\delta^m Z$, and put $\lambda=\delta^{-m}$.
For this calculation use local functions
\[
 p_1=a/\lambda,\quad c_1=\lambda\eta,\quad
 b_1=B-c_1p_1,\qquad d_1=k+c_1^2 .
\]
These are all regular by \eqref{h:control}. We use $c_1$ for a
slope, independently of the normalization of the modular sum.
The centered variables $X,Y$ from the preceding scale have variances
$Z,kZ$ because the coefficient $p$ in \eqref{h:hp:coord} is $k/\lambda$.
The three arguments of the scalar phase are $W+D,-W+D,-2D+\eps T$,
with
\[
       W=X+p_1 Z,\qquad D=\lambda^{-1}(c_1X+Y+BZ).
\]
Here $W$ is unscaled. Since $\psi$ is odd and $\psi'=-L$,
\[
 \psi(W+D)+\psi(-W+D)=-2D L(W)+O(D^3).
\]
The third argument contributes only at order $\delta^{2m}$ after
division by $\eps$. Each $B_j$ in \eqref{h:hp:integral} vanishes
on $(W,-W,0)$, so the correction terms have order at least $2m$
as well. All statements hold coefficientwise in $\sqrt Z$.

We may therefore work modulo $\delta^{2m}$ and use the exponent
$-2(c_1X+Y+BZ)L(W)/Z$. Averaging over $Y$ adds $2kL(W)^2/Z$.
Translate to $W$, absorbing the Gaussian factor $e^{-p_1^2 Z/2}$
which has affine logarithm. We obtain the following expectation
with $W$ now centered of variance $Z$.
\[
 \mathbb E\exp\left(
   p_1 W-2b_1 L(W)-\frac{2c_1 W L(W)-2k L(W)^2}{Z}\right).
\]
Its coefficients of $Z^j$ are exactly \eqref{h:mj} evaluated at
$(p,c,b,d,z)=(p_1,c_1,b_1,d_1,1)$. In fact the part with
denominator $Z$ is $-W^2(H(W)-1)/(2Z)$. Expanding its exponential
to power $l$ and taking Gaussian moments produces the factor
\[
 \frac{(-1)^l(2j+2l-1)!!}{2^l l!}
                      =(2j-1)!!\binom{-j-1/2}{l}.
\]
Summation gives \eqref{h:mj} without changing variables in a singular
integral.

All operations above are valid in the local ring. In particular
$X,Y$ are of order at least one in $\sqrt Z$, so $L(W)=O(Z)$.
The factor $Z^{-1}$ in the exponent creates no negative powers
of $\sqrt Z$. The logarithm is affine through degree six in $Z$ modulo
$\delta^{2m}$. Thus the five generators of $I$ vanish in the local
ring modulo $\delta^{2m}$. Applying Lemma~\ref{h:rate} in that ring
gives
\[
              d_1^2=O(\delta^{2m}),\qquad c_1^2(c_1^2-1)^2=O(\delta^{2m}).
\]
In particular $k+c_1(0)^2=0$. Since $|k|<1/3$, this excludes
$c_1(0)=\pm1$. Hence $c_1(0)=k=0$ and $c_1=O(\delta^m)$.
It follows that $p=0$ in \eqref{h:hp:coord} and
$\eta=O(\delta^{2m})$. This proves Theorem~\ref{h:hp:th}.
The squared relations in Lemma~\ref{h:rate} are useful here. Knowing
only the zero set would give no rate of approach to the line.

\subsection{Isolation and the size of the search}
\begin{proof}[Proof of Theorem~\ref{h:main}]
Consider a curve as in Section~\ref{b:poles}. A nonconstant $K$ has at
least one pole. At every such pole, in the coordinate order of
Theorem~\ref{h:hp:th},
\[
      K_{11}K_{22}K_{33}=4\delta^{-3m}\eta^2(1-\eta^2)^2
                         =O(\delta^m).
\]
This product is permutation invariant, so the distinguished
coordinate may vary from pole to pole. It has no poles elsewhere. A regular function on a
projective curve is constant, so the product is identically zero.
One diagonal entry vanishes identically. Since the restriction to $H$ has determinant zero and $Ke=0$,
all two-by-two minors vanish. Thus $K_{ii}=0$ forces $K_{ij}^2=0$
for every $j$. Since
$A=4(K+2I)^{-1}-I$, the corresponding coordinate splits off as
a scalar block of $A$. This contradicts generic connectedness.
If $K$ is constant then $A,\beta$ are constant by \eqref{h:weak}.

Suppose a solution as in Theorem~\ref{h:main} belongs to a
positive-dimensional complex component at fixed $T$. In the open
set where $\det(A+I)\ne0$ and $A$ is connected, that component
contains an irreducible curve through the point, by successive
general hyperplane sections through it. Normalizing its projective closure
gives a nonconstant curve of the excluded kind. Thus the point is
isolated over $\C$.

We count such isolated solutions in the coordinates $K,h$. The
change is invertible wherever $\det(K+2I)\ne0$. Use the three
off-diagonal entries of $K$ and two entries of $h$ as coordinates,
eliminating the remaining entries by the row sums and $e^th=T$.
Assign weight one to the matrix variables and two to the shift
variables. Then $J_j$ has weighted degree at most $3j$. Indeed
a term with $V$ vertices, $E$ Gaussian pairs, $q$ mean factors and
indices $m_i$ as in \eqref{b:sc:count} has
\[
 j=E+q+2\sum_i m_i-V,\qquad
 V\le 2j-q,\qquad E+2q\le 3j .
\]
The middle inequality follows since each vertex of degree $r_i$
satisfies $r_i+4m_i-2\ge1$. The degree bound also holds after
substituting the fixed sum.

Replace each free shift coordinate by a generic constant plus a
square. Every isolated solution has four distinct isolated lifts
for generic choices, since the isolated set is finite. Ordinary
B\'ezout for isolated affine intersections now bounds the original
number by
\[
             \frac{6\cdot9\cdot12\cdot15\cdot18}{4}=43\,740.
\]
This bound counts ordered solutions and can include extraneous
points. It is unrelated to the degree of the positive point,
which here is rational.

Finally, if $m$ is the bound in Theorem~\ref{b:thm}, we have
at most $24m+1$ half-integral totals $T$. For each of them
compute all zero-dimensional components of the five equations
over $\overline{\Q}$. Other complex components may have positive
dimension, but none can contain a point we seek. Discard singular
changes of variables, then keep rational solutions with $A$
positive definite and connected. The exact value of $J_1$ gives
the normalizing exponent. This produces the required finite set
of candidates.
\end{proof}

\paragraph{The open set for elimination.}
At a given $T$, the search has five variables. The number of
equations matches this dimension. Krull's height theorem prevents any
isolated point when only four of the five equations are imposed.
For the connected locus remove the union of the three coordinate
axes in the off-diagonal entries of $K$ and require $\det(K+2I)\ne0$. The axes are
exactly the decomposable locus in these coordinates. When $T$ is
rational these open conditions are defined over $\Q$. They can be
implemented by saturation on the three charts where a specified
pair of off-diagonal entries has nonzero product.

\mainpart{IV}{The exceptional families}

\noindent\emph{What this Part does.} It proves
Theorem~\ref{intro:exceptional}: on $\Exc$ it determines every
modular shift and normalization. For the complementary family
$B_{\gamma,\ell,\rho}$ (Sections~\ref{c:sec:matrix}--\ref{c:sec:split})
the regulator forces $\gamma\in\{1/2,1,2\}$, a finite Durfee
expansion reduces every shift to the plane $\beta_1+\beta_2=0$, and
the shifts on that plane are classified by the leading amplitude,
the first radial coefficients and exact evaluations at the cusp;
Corollary~\ref{c:cor:flat} exhibits the family on which the radial
equations are blind. For the Durfee pencils $T_\rho,T_\rho^{-1}$
(Sections~\ref{d:sec:sieve}--\ref{d:sec:eval}) the amplitude and the
first six radial coefficients leave a finite table of candidates,
each of which is then evaluated exactly; the two orientations differ
in modularity at a single row. These results, together with
Theorem~\ref{l:fixed}, give Theorem~\ref{intro:points} without any
degree or height bound.

\section{Modular shifts in the complementary family}\label{c:sec:matrix}

Consider the exceptional matrices
\begin{equation}\label{c:eq:family}
 A=B_{\gamma,\ell,\rho}=D_\gamma+\rho vv^t,\qquad
 D_\gamma=\begin{pmatrix}0&1&0\\1&0&0\\0&0&\gamma\end{pmatrix},
 \qquad v=(1,-1,\ell)^t .
\end{equation}
The first two entries of $v$ are opposite, so the rank-one term
depends on the first two indices $i,j$ only through $m=i-j$.
This is where the precise form of the exceptional matrix matters.
The condition $x_1+x_2=1$ alone would allow unequal coefficients
on $i$ and $j$.
Positive definiteness is equivalent to
\begin{equation}\label{c:eq:pd}
       \gamma>0,\qquad \rho>0,\qquad \rho(2-\ell^2/\gamma)>1 .
\end{equation}
Indeed, restricting to the sum and difference of the first two
coordinates leaves the eigenvalue one and a two by two block with
first diagonal entry $2\rho-1$ and determinant
$\gamma(2\rho-1)-\rho\ell^2$.

We take $\ell\ge0$ by simultaneously interchanging the first two
coordinates of the matrix and shift if necessary. Define
\begin{equation}\label{c:eq:coords}
 \beta=(d,-n-d,u+\ell d)^t,\qquad
 \nu=d/\rho,\qquad \delta=(d+1/2)/\rho,\qquad c_*=c-d^2/(2\rho).
\end{equation}
Initially $n=-(\beta_1+\beta_2)$ can be any rational number.
The matrix is connected exactly when $\ell>0$.

\begin{theorem}\label{c:main}
Under \eqref{c:eq:pd}, the matrix \eqref{c:eq:family} admits a modular
triple if and only if
\[
                     \gamma\in\{1/2,1,2\},\qquad 2\ell\in\Z .
\]
When $\ell>0$ every modular triple has $n=0$ or $n=1$.
The complete lists of shifts and normalizations are given by
Theorem~\ref{c:th:compopp} for $n=0$ and Table~\ref{c:tab:one}
for $n=1$. For $\ell=0$ the full list is in
Section~\ref{c:sec:split}.
\end{theorem}

\begin{table}[ht]
\centering
\caption{All connected cases with $\beta_1+\beta_2=-1$. Choose
$d=\rho\delta-1/2$ and $\beta_3=u+\ell d$. Each interval is
restricted to rational values.}\label{c:tab:one}
\smallskip
\begin{tabular}{cccrrr}
\toprule
$\gamma$&$\ell$&$\rho$&$u$&$\delta$&$c_*$\\
\midrule
$1$&$1$&$>1$&$1/2$&$0$&$0$\\
$1$&$1/2$&$>4/7$&$0$&$-1/16$&$-1/16$\\
$1$&$1/2$&$8/5,\ 8/13$&$1/2$&$1/16$&$0$\\
\midrule
$2$&$1$&$>2/3$&$1$&$1/5$&$17/120$\\
$2$&$1$&$>2/3$&$2$&$1$&$113/120$\\
$2$&$1$&$>2/3$&$3$&$2$&$257/120$\\
\midrule
$1/2$&$1/2$&$>2/3$&$1/2$&$1/20$&$-1/60$\\
$1/2$&$1/2$&$>2/3$&$1$&$-1/4$&$-1/15$\\
$1/2$&$1/2$&$>2/3$&$3/2$&$-3/4$&$-1/60$\\
\bottomrule
\end{tabular}
\end{table}

At $\rho=4$, $\ell=1/2$ the matrix is, up to permutation, the
matrix $A_2$ of \cite[Section~6]{iso}, where its modular shifts were
found by a direct argument. The rows of Table~\ref{c:tab:one} with
$\ell=1/2$ at $\rho=4$ and Theorem~\ref{c:th:compopp} reproduce
that list; in particular the unique shift off the plane
$\beta_1+\beta_2=0$ found there, $(-3/8,-3/4,-1/4)^t$ with
$c=1/128$ in the coordinates of \cite{iso}, becomes
$(-3/4,-1/4,-3/8)^t$ in the present coordinates and is the entry
$u=0$, $\delta=-1/16$ of the table.

The two isolated entries in the third row give
\[
 \begin{array}{c|c|c}
 \rho&\beta^t&c\\\hline
 8/5&(-2/5,-3/5,3/10)&1/20\\
 8/13&(-6/13,-7/13,7/26)&9/52
 \end{array}
\]
Corollary~\ref{c:cor:flat} shows why no truncation of the radial
expansion distinguishes these two parameters from the rest of
their pencil. The first row has a different explanation.
For every rational $\rho>1$ at $\gamma=\ell=1$ we obtain
\begin{equation}\label{c:eq:three}
 Z_{A,(-1/2,-1/2,0)^t}(q)=3 Z_{A,(-1/2,1/2,0)^t}(q).
\end{equation}

The eight rows of Table~\ref{c:tab:one} with an interval for
$\rho$ and the two isolated values in the remaining row describe
shifts away from the plane $n=0$. Section~\ref{history} compares
the two planes with earlier identities. In particular,
\eqref{c:eq:remainder} gives an exact reduction to two of
the sums in \cite[Table~2]{cw34} at both isolated values.

\subsection{The scalar point}

Let $x_0\in(0,1)$ solve $1-x_0=x_0^\gamma$ and put $w=1/(1+x_0^\ell)$.
Since $w(1-w)^{-1}x_0^\ell=1$, the perturbation in
\eqref{c:eq:family} contributes one to each product in the point equations.
Thus $x=(w,1-w,x_0)$ for every admissible $\rho$.

Apply Lemma~\ref{pre:bloch} to a modular triple.
The Bloch--Wigner dilogarithms of $w$ and $1-w$ cancel under
every embedding. Every embedding of $\Q(x_0)$ extends to the
point field, so the Bloch--Wigner dilogarithm vanishes at
every conjugate of $x_0$. Its zero set is the real line, hence
$x_0$ is totally real.

Write $\gamma=m/k$ in lowest terms. If $m=k$ then $\gamma=1$.
Otherwise $g=x_0^{1/k}$ lies in $\Q(x_0)$ by B\'ezout because
$g^m=1-x_0$. For $M=\max(m,k)$ and $N=\min(m,k)$ one has
$g^M+g^N=1$. It follows that $g$ is an irrational unit with only one
positive conjugate. A negative conjugate must be $-r$
with $M$ even, $N$ odd, and $r>1$. For $M$ odd the only possible
positive difference $r^N-r^M$ is strictly less than one. For $M$
even the root $r>1$ is unique. Total reality therefore makes $g$
quadratic, with other conjugate $-1/g$. Substituting it gives
$1-g^{M-N}=g^M=1-g^N$. Thus $M=2N$, proving the scalar restriction.

\subsection{A finite Durfee expansion and its continuation}\label{c:sec:average}

Write $J_j$ for the untwisted logarithmic coefficient of
$Z_{A,\beta}$ at $q=e^{-\eps}$. By Lemma~\ref{pre:radial},
each $J_j$, $j\ge1$, is polynomial in the shift and modularity
requires
\begin{equation}\label{c:eq:J}
                    c=J_1,\qquad J_j=0\quad(j\ge2).
\end{equation}
For $n$ a nonnegative integer a Durfee rectangle calculation reduces
the sum to $n+1$ sums on the plane $n=0$. By continuing the resulting
coefficient identities in $n$ we can use them before knowing that
$n$ is integral, or even nonnegative.

Write $S_\gamma(y)=\sum_{k\ge0}q^{\gamma k^2/2+yk}/(q)_k$ and
denote its first two logarithmic coefficients by $C_\gamma(y)$
and $D_\gamma(y)$, with a scalar argument distinguishing the latter
from the matrix $D_\gamma$. Define the linear functional
\[
        \mathbb E[(J)_i]=(n)_i w^i,\qquad \mathbb E[1]=1 ,
\]
where $(J)_i,(n)_i$ are falling factorials. For $n$ a nonnegative
integer this is the binomial law of parameters $n,w$.
Put
\begin{align*}
 Q(J)&=C_\gamma(u-\ell J)+\frac{(d+J)^2}{2\rho}
                        +\frac{J(n-J)}2,\\
 P(J)&=D_\gamma(u-\ell J)+\frac{(n+1)J(n-J)}{24}.
\end{align*}
\begin{lemma}\label{c:averages}
For every rational $n,u,d$ we have
\[
 J_1=\mathbb E Q-1/24,\qquad
 J_2=\mathbb E P+\tfrac12\big(\mathbb E Q^2-(\mathbb E Q)^2\big).
\]
\end{lemma}
\begin{proof}
For $n\ge0$ integral and integer $m$ put
\[
 T_n(m)=(q)_\infty\sum_{i-j=m}\frac{q^{ij-nj}}{(q)_i(q)_j}.
\]
Durfee rectangles give $T_0(m)=1$. Indeed partition by the largest
rectangle of sides $j,j+m$ when $m\ge0$, and interchange the
coordinates for $m<0$. Use $q^{-j}=1+q^{-j}(1-q^j)$ and reindex.
The resulting recurrence and its solution are
\[
 T_n(m)=T_{n-1}(m)+q^{m+1-n}T_{n-1}(m+1)
       =\sum_{J=0}^n \genfrac{[}{]}{0pt}{}{n}{J}_{q^{-1}}q^{Jm},
\]
where the final equality follows by the Gaussian binomial recurrence.
Thus, with $Z(n,u,d)=Z_{A,\beta}$ in \eqref{c:eq:coords},
\begin{equation}\label{c:eq:finite}
        Z(n,u,d)=\sum_{J=0}^n \genfrac{[}{]}{0pt}{}{n}{J}_{q^{-1}}Z(0,u-\ell J,d+J).
\end{equation}
At $n=1$ this is the two-term identity
\[
              Z(1,u,d)=Z(0,u,d)+Z(0,u-\ell,d+1)
\]
used below to prove sufficiency.

At $n=0$, completing the square and applying Poisson summation
to the resulting theta series gives the scalar expansion up to
an exponentially small relative error, as detailed in
\eqref{c:co:dur} below. In \eqref{c:eq:finite} the leading weights
are proportional to $\binom nJ x_0^{u-\ell J}$, hence the normalized
weights are binomial with success probability $w$. Moreover
\[
 \log\left(\genfrac{[}{]}{0pt}{}{n}{J}_{q^{-1}}\bigg/\binom nJ\right)
 =\frac{J(n-J)}2\eps+\frac{(n+1)J(n-J)}{24}\eps^2+O(\eps^4)
\]
by the Taylor expansion of $\log((e^v-1)/v)$. The eta factor
contributes $-\eps/24$. Taking the logarithm of the weighted sum
gives the formulas. On the left the saddle expansion gives polynomials in $n$.
On the right each falling factorial moment is a polynomial in $n$.
This proves the two identities for every rational $n$. The
argument applies at any fixed order. Only the coefficients are
continued in $n$, and \eqref{c:eq:finite} itself will always be used
at a nonnegative integer.
\end{proof}

\paragraph{Scalar polynomials.}
Put $s_0=1/\sqrt5$. The coefficients used first are
\[
\begin{array}{c|l}
 \gamma&C_\gamma(u)\\ \hline
 1&-1/48+u^2/4\\
 2&-1/60+(1-s_0)u^2/4+(s_0/4-1/20)u\\
 1/2&-1/40+u/10+s_0(u^2-u/2)
\end{array}
 \qquad D_1(u)=\frac{u/4-u^3}{24}.
\]
The Euler row follows from the product $(-q^{1/2+u};q)_\infty$
and Euler--Maclaurin summation. A derivation of the other rows
and their next two coefficients appears in
Section~\ref{c:comp:gold}. In particular the only rational scalar
shifts at which $C_2$ and $C_{1/2}$ are rational are $0,1$ and
$0,1/2$, respectively.

\section{The opposite shifts and the cusp at zero}\label{c:sec:compopp}

The radial expansion on the plane $n=0$ loses the dependence on
the theta characteristic beyond its contribution to the normalization.
The missing restriction on $\ell$ will come from the nonzero modes
in Poisson summation. For $\gamma\in\{1/2,1,2\}$ put
\[
 \beta=(d,-d,\ell d+u)^t,\qquad
 \nu=d/\rho,\qquad
 G_\gamma(z)=\sum_{k\ge0}\frac{q^{\gamma k^2/2}z^k}{(q)_k},
 \qquad \Theta(y)=\sum_{m\in\Z}q^{\rho(m+y)^2/2}.
\]

\begin{theorem}\label{c:th:compopp}
The modular triples on this plane have
\[
                c=\frac{d^2}{2\rho}-\frac1{24}+s,
                  \qquad 2\ell\in\Z .
\]
The following choices are necessary and sufficient. For integral $\ell$
the parameter $\nu$ is arbitrary in $\Q$. In the last column
$Q_*=\tfrac14+\tfrac12\Z$.
\[
\begin{array}{c|r|r|c}
 \gamma &u&s&\nu\text{ for }\ell\in\tfrac12+\Z\\\hline
 1&0&-1/48&\Q\\
 1&-1/2&1/24&\Q\\
 1&1/2&1/24&Q_*\\
 2&0&-1/60&Q_*\\
 2&1&11/60&Q_*\\
 1/2&0&-1/40&\Q\\
 1/2&1/2&1/40&\Q
\end{array}
\]
\end{theorem}

\subsection{The main term and the parity correction}
With indices $i,j,k$, the quadratic term is
$ij+\gamma k^2/2+\rho(i-j+\ell k)^2/2$.
For fixed $m=i-j$ the Durfee rectangle formula gives
$\sum_{i-j=m}q^{ij}/((q)_i(q)_j)=1/(q)_\infty$.
Using $(q)_\infty=q^{-1/24}\eta(\tau)$ and completing the square
gives the normalized sum
\begin{equation}\label{c:co:dur}
 \frac{q^{c+1/24-d^2/(2\rho)}}{\eta(\tau)}
 \sum_{k\ge0}\frac{q^{\gamma k^2/2+uk}}{(q)_k}\Theta(\nu+\ell k).
\end{equation}
For $q=e^{-\varepsilon}$ the theta series equals
$\sqrt{2\pi/(\rho\varepsilon)}$ up to exponentially small relative
error, uniformly in real $y$. The transformation of $\eta$
then leaves exactly the scalar logarithmic conditions with
$s=c+1/24-d^2/(2\rho)$. For $\gamma=1$ the second coefficient
is $-u(u^2-1/4)/24$ by Euler's product and Euler--Maclaurin.
For $\gamma=2,1/2$ the first coefficient is a quadratic in $u$
with irrational leading coefficient $1/(2(\gamma+x_0/(1-x_0)))$,
where $1-x_0=x_0^\gamma$. This follows by translating the scalar
Gaussian. The two entries in each row pair of the table are
rational values of this quadratic by the scalar identities
\cite[Theorem~3.3]{vz}. Subtracting the rational affine interpolant
shows that these are its only rational arguments giving rational
values. For clarity about the scale in the half-exponent case, put
$Q=q^{1/4}$. Equations (2.5.8)--(2.5.9) of \cite{msz} give
\[
  S_{1/2}(u)=(Q^2;Q^4)_\infty
       \sum_{m\ge0}\frac{Q^{m^2+2um}}{(Q;Q)_m},
       \qquad u=0,1/2 .
\]
Here $(a;b)_m=\prod_{i=0}^{m-1}(1-ab^i)$. Since
$(Q^2;Q^4)_\infty=q^{1/48}\eta(\tau/2)/\eta(\tau)$, the
Rogers--Ramanujan normalizations at $\tau/4$ give the last two
values of $s$. The other five follow from Rogers--Ramanujan
and Euler's product.

For rational $y,\rho$ with $\rho>0$, the theta and eta
transformation laws give modularity of $\Theta(y)/\eta$ on a
finite-index subgroup. If $\ell$ is integral, the characteristic
$\nu+\ell k$ may be replaced by $\nu$ in every term. This proves
sufficiency in that case.
For half-integral nonintegral $\ell$, split the scalar sum by
parity. One obtains the sum of
\[
 \frac{\Theta(\nu)+\Theta(\nu+1/2)}{2\eta}q^s G_\gamma(q^u),
 \qquad
 \frac{\Theta(\nu)-\Theta(\nu+1/2)}{2\eta}q^s G_\gamma(-q^u).
\]
The theta difference vanishes precisely for $\nu\in Q_*$ by
Poisson summation, since its first odd harmonic is proportional
to $\cos(2\pi\nu)$. For $\gamma=1/2$ the signed scalar series
is obtained by $\tau\mapsto\tau+2$ up to a constant multiplier.
For $\gamma=1$ Euler's identity gives $q^s G_1(-q^u)$ equal
respectively to $\eta(\tau/2)/\eta(\tau),0,\eta(\tau)$ for
$u=0,-1/2,1/2$. In the last case a nonzero second summand has
weight one half, incompatible with weight zero on a common
finite-index subgroup. The case $\gamma=2$ is handled below.

\subsection{A test at the cusp}
Put $z_j=e^{2\pi i j\ell}$ and $\alpha=2\pi^2/\rho$.
If \eqref{c:co:dur} is modular, then
\begin{equation}\label{c:co:series}
 \sum_{j\in\Z} e^{2\pi i j\nu}e^{-\alpha j^2/\varepsilon}
                 \frac{G_\gamma(q^u z_j)}{G_\gamma(q^u)}
\end{equation}
is a meromorphic germ in $e^{-4\pi^2/(N\varepsilon)}$ for a
suitable integer $N>0$. Indeed divide \eqref{c:co:dur} by the
modular product $q^sG_\gamma(q^u)\Theta(0)/\eta$, apply Poisson
summation, then multiply by $\sum_j e^{-\alpha j^2/\varepsilon}$.
As $\rho$ is rational we may choose $N$ divisible by the
cusp width and with $N/(2\rho)\in\Z$. Then every Gaussian factor
is an integral power of the local variable.
The terms $z_j=1$ can be subtracted individually or as a subseries.

A bounded rescaling of any such germ by
$\varepsilon^{-m}e^{A/\varepsilon}$, $m\in\{0,1\}$, $A\in\R$,
has a limit by its leading Laurent term. We will obtain a nonzero
trigonometric polynomial in $1/\varepsilon$ with zero constant
term, up to $o(1)$. Such a polynomial has no limit because it has
mean zero and positive mean square modulus. To compare rates, the
tail of \eqref{c:co:series} is always bounded by the Gaussian tail,
since all untwisted coefficients are positive. For a fixed rate
$A_0$ take $K$ with $\alpha(K+1)^2>A_0$. The contribution from
$|j|>K$ tends to zero even after multiplication by
$\varepsilon^{-1}e^{A_0/\varepsilon}$. At a fixed rate the twist $z_j$ fixes its scalar
exponential loss, hence also $|j|$ by the Gaussian factor.
A nonreal $z_j$ distinguishes $j$ from $-j$.
In the following arguments assume $2\ell\notin\Z$ unless specified.

\subsection{The Euler product}
For $\gamma=1$ put $\sigma=1/2+u$. For $z=e^{i\theta}$,
$0<|\theta|<\pi$, Euler--Maclaurin applied to the product gives
\begin{align*}
 \log\frac{G_1(q^u z)}{G_1(q^u)}
 &=\frac{I(\theta)}{\varepsilon}
    -u\log\frac{1+z}{2}
    +\varepsilon\,\frac{i\mathrm B_2(\sigma)}4\tan(\theta/2)
    +O(\varepsilon^2),\\
 I(\theta)&=\int_0^\infty\log\frac{1+ze^{-v}}{1+e^{-v}}\,dv
             =-\theta^2/4+i\omega(\theta).
\end{align*}
Indeed the integrand has derivative $-i\tan(\theta/2)/2$
at $v=0$, and $I'(\theta)=i\log(1+z)$. The integral shows
$\omega>0$ on $(0,\pi)$, and
$\omega'(\theta)=\log(2\cos(\theta/2))$ makes $\omega$ strictly
concave there. Negative angles give the conjugate action.
A twist $-1$ contributes zero or has ratio
$O(\varepsilon^{-1/2}e^{-\pi^2/(4\varepsilon)})$ by eta inversion,
so contributes less than the $j=1$ scale.

Minimize $\alpha j^2+\theta_j^2/4$ over the nonreal twists, with
$\theta_j=\arg z_j$. After removing this exponential decay the
leading terms and first-order corrections are trigonometric
polynomials with nonzero frequencies $\omega(\theta_j)$.
At most two indices share a frequency by strict concavity.
If the leading terms of a pair cancel, the first corrections
cannot, since the tangents differ and $\mathrm B_2(\sigma)\ne0$.
The cusp test with $m=0$ or $1$ excludes modularity.

\subsection{Uniform estimates for the other two scalar sums}
For $\gamma=2$ and $1/2$, put $\delta=\varepsilon$ and
$\varepsilon/2$, respectively. With branches fixed at zero, set
\[
\begin{array}{c|c|c|c}
 \gamma&\Omega&f(z)& g(z)\\\hline
 2&\C\setminus(-\infty,-1/4]&(1+\sqrt{1+4z})/2&-z/(1+4z)\\
 1/2&|z|<\sqrt2&(z+\sqrt{4+z^2})/2&-z^2/(2(4+z^2))
\end{array}
\]
We claim locally uniformly on the indicated domain that
\begin{align}
 G_\gamma(q^u z)
 &=e^{I(z)/\varepsilon}K_u(z)(1+O(\varepsilon)),\label{c:co:as}\\
 I(z)&=r\int_0^\infty\log f(ze^{-v})\,dv,\qquad
 K_u(z)=f(z)^{1/2-ru}
             \exp\left(\int_0^\infty g(ze^{-v})\,dv\right),
 \quad r=\varepsilon/\delta.\notag
\end{align}

For $\gamma=2$ use the symmetric matrix $J$ on the positive
integers with zero diagonal and only adjacent entries
$J_{i,i+1}=J_{i+1,i}=q^{i/2}$. Its nonzero spectrum consists
of pairs $\pm\lambda_i$ by compactness and alternating signs.
Then
\[
 G_2(z)=\prod_i(1+z\lambda_i^2),\qquad
 \sum_i\lambda_i^2=q/(1-q),\qquad \|J\|\le 2\sqrt q.
\]
Indeed in a finite truncation of $\det(I-sJ)$ only disjoint
adjacent transpositions contribute besides fixed points. The
coefficient of $(-s^2)^n$ tends to $q^{n^2}/(q)_n$ by removing
$1,3,\ldots,2n-1$ from the chosen nonadjacent edge indices.
The truncations converge in norm and their sums of squared positive
eigenvalues converge by the Hilbert--Schmidt norm, giving locally
uniform convergence of the products. In particular $G_2$ is
zero-free on $\Omega$ and its logarithmic derivative is locally
$O(1/\varepsilon)$ there.

For $\gamma=1/2$ the finite $q$-binomial theorem gives
\[
 G_{1/2}(z)G_{1/2}(-z)=\sum_{n\ge0}(-z^2)^n q^{n^2/2}
                        \frac{(q^{1/2};q)_n^2}{(q)_{2n}} .
\]
Indeed the coefficient of $z^{2n}$ before simplification is
$q^{n^2}(q^{1/2-n};q)_{2n}/(q)_{2n}$. With $y=q^{n+1/2}$
the ratio of successive absolute coefficients is
$y(1-y)^2/((1-y^2)(1-qy^2))\le1/4$. On $\Omega$ the tail has
modulus less than one. The logarithm vanishing at zero has real
part bounded above by $O(1/\varepsilon)$ on smaller disks, using
$(q)_n\ge(q)_\infty$ and completing the square. Borel--Carath\'eodory
and Cauchy's estimate again bound the logarithmic derivative
locally by $O(1/\varepsilon)$.

Consequently $R(z)=G_\gamma(z)/G_\gamma(e^{-\delta}z)$,
its reciprocal and their fixed derivatives are locally bounded.
The scalar series give respectively
\[
 R(z)=1+\frac{e^{-\delta}z}{R(e^{-\delta}z)},\qquad
 R(z)=e^{-\delta/2}z+\frac1{R(e^{-\delta}z)} .
\]
Every subsequential limit solves the limiting quadratic and takes
value one at zero, hence equals $f$. In each equation expand
$R(e^{-\delta}z)=R(z)-\delta z R'(z)+O(\delta^2|z|)$.
The limiting quadratic has simple roots on $\Omega$, so
$R=f+O(\delta|z|)$, then $R'=f'+O(\delta)$ by Cauchy's estimate.
A second substitution yields
$\log R=\log f+\delta g+O(\delta^2|z|)$ with $g$ as in the table.
Summing at $ze^{-k\delta}$ for $k\ge0$ telescopes. The
trapezoidal rule contributes $\frac12\log f(z)$ at the endpoint
and all summed errors are $O(\delta)$, since the integrands and
their first two derivatives decay as $O(e^{-v})$. Finally replace
$z$ by $q^u z$ and use $zI'(z)=r\log f(z)$ to get \eqref{c:co:as}.

\subsection{Exclusion by the imaginary actions}
First let $\gamma=2$. If $\ell\in\tfrac12+\Z$ and $\nu\notin Q_*$, modularity would make
$q^sG_2(-q^u)$ a meromorphic modular function by the parity
formula. But this function has infinitely many zeros tending
to the cusp and is nonzero near $q=0$. Indeed each crossing of
one by a positive eigenvalue of $q^{u/2}J$ gives a zero.
At small $q$ all eigenvalues are smaller than one in modulus.
As $q\uparrow1$ the first $N$ rows and columns tend to the path
matrix with eigenvalues $2\cos(k\pi/(N+1))$, $1\le k\le N$.
Thus arbitrarily many eigenvalues exceed one by the min--max
principle. They vary continuously by local norm continuity, and
crossings can only accumulate at $q=1$ by the sum of squares bound
and analyticity. This settles the remaining parity case.

When $2\ell\notin\Z$, a twist $-1$ for $\gamma=2$ is negligible
relative to the $j=1$ scale since the product shows
$|G_2(-q^u)|\le|G_2(q^u z_1)|$ and its Gaussian cost is larger.
For $\gamma=1/2$ the signed scalar series is modular after
normalization, so its terms in \eqref{c:co:series} can be subtracted.
Among nonreal twists minimize
$\alpha j^2+I(1)-\operatorname{Re}I(z_j)$.
The frequencies after rescaling are $\operatorname{Im}I(z_j)$
and the amplitudes are $e^{2\pi i j\nu}K_u(z_j)/K_u(1)$.

For $\gamma=2$ the derivative of the imaginary action on the
upper semicircle is $\log|f|>0$, since $|f|>|f-1|$ and
$|f(f-1)|=1$. Hence all frequencies at the minimum are distinct
and nonzero. For $\gamma=1/2$ this derivative is
$2\operatorname{Re}\operatorname{arsinh}(z/2)$, with the sign
of $\operatorname{Re}z$. The imaginary action vanishes at both
endpoints of the upper semicircle and is positive in between.
Since $I(-\bar z)=-\overline{I(z)}$, a frequency can occur twice
only for $z,-\bar z$. For distinct such points the amplitudes
have different moduli. Indeed $g$ is even,
$f(-\bar z)=1/\overline{f(z)}$, $|f(z)|\ne1$ and
$1/2-2u=\pm1/2$. In both cases the lower semicircle gives
negative frequencies by conjugation. The cusp test excludes
modularity, proving Theorem~\ref{c:th:compopp}.

\section{Connected complementary matrices away from opposite shifts}\label{c:slopes}

Suppose now that $\ell>0$ and $n\ne0$. We first restrict the
pair $(\gamma,\ell)$ to four possibilities,
\[
          (1,1/2),\qquad (1,1),\qquad (2,1),\qquad (1/2,1/2).
\]
The first two logarithmic coefficients suffice for this step.
For three of these four pencils the positive point has an
irrational coordinate and we can still compare conjugates. The
fourth has rational point $(2/3,1/3,1/2)$. There a local argument
at $17$ will force $n=1$.

For this restriction on the slope write $a=\gamma$, $h=\ell$,
$t=\rho$. The two conditions we use are $\mathbb E Q\in\Q$ and
$J_2=0$, by Lemma~\ref{c:averages}.

\subsection{The exponent one}\label{c:aone}
Assume $2h\notin\Z$. For $h=p'/r$ in lowest terms,
$\Q(w)=\Q(2^{1/r})$ by B\'ezout. Eisenstein's criterion applied
to $X^r-2$ gives $[\Q(w):\Q]=r\ge3$.
Write $Q(J)=Q(0)+LJ+MJ^2$, with
\[
 L=-uh/2+d/t+n/2,\qquad M=h^2/4+1/(2t)-1/2.
\]
The first condition forces
$\mathbb E Q=Q(0)+n(L+M)w+n(n-1)Mw^2\in\Q$.
Thus $n(L+M)=n(n-1)M=0$.
If $n=1$, then $Q(0)=Q(1)$.
Otherwise $Q$ is constant. In either case $\mathbb E Q^2=(\mathbb E Q)^2$,
so the second condition becomes
\[
 \mathbb E f(J)=0,\qquad
 f(J)=(u-hJ)/4-(u-hJ)^3+(n+1)J(n-J).
\]
For $n=1$ the irrationality of $w$ forces both $u,u-h$ into
$\{0,\pm1/2\}$, impossible.

Suppose $n\ne0,1$. If the degree is at least four the cubic
coefficient $h^3n(n-1)(n-2)$ forces $n=2$. In this case all three
values $f(0),f(1),f(2)$ vanish by independence of the three
quadratic Bernstein polynomials over $\Q$ at $w$. The endpoints
give $|u-h|\le1/2$ and then $f(1)>0$.

In degree three we have
$h=p'/3$, $p'\in\{1,2,4\}$, since $|h|<\sqrt2$.
Reduce $\mathbb E f(J)$ modulo $w^3-2^{p'}(1-w)^3$. Before reduction
it is the polynomial
\[
 u/4-u^3+
 n(3u^2h-3uh^2+h^3-h/4+n^2-1)w
 +n(n-1)(-3uh^2+3h^3-n-1)w^2
 +n(n-1)(n-2)h^3w^3.
\]
After reduction the $w^2$ coefficient divided by $n(n-1)$
gives the middle column below, up to nonzero rational factors.
Solving for $u$ and substituting into the $w$ coefficient divided
by $n$ gives the last column in the same way.
\begin{center}\small
\begin{tabular}{@{}cll@{}}
\toprule
$p'$& Linear expression in $u$ & Required quadratic in $n$\\
\midrule
1 &$9u+25n+28$ &$2800n^2+5972n+3085$\\
2 &$60u+13n+69$ &$2067n^2+18462n+10183$\\
4 &$816u-871n+1113$ &$-567021n^2+1367526n+1182355$\\
\bottomrule
\end{tabular}
\end{center}
The discriminants are $1112784$, $256652400$, $4551807818496$.
Each is divisible by three exactly once, so none is a rational square.
This concludes the exclusion outside $n=0$.

\subsection{The two golden-ratio cases}\label{c:golden}
Put $\varphi=(1+\sqrt5)/2$ and $K_0=\Q(\sqrt5)$.
Here $x_0=\varphi^{-1}$ for $a=2$ and $x_0=\varphi^{-2}$ for $a=1/2$.
The degree of $w$ over $K_0$ is the denominator of $h$ or $2h$,
respectively. Indeed if $m$ is that denominator then
$K_0(w)=K_0(\varphi^{1/m})$. The latter generator is a unit.
If its degree is $e$, the $m$-th power of its relative norm is
$\varphi^e$. The units of $K_0$ are $\pm\varphi^\Z$, so $m\mid e$.
Indeed, if $1<v<\varphi$, then $2<v+1/v<\sqrt5$ and
$0<v-1/v<1$. Neither value can be the integral trace of a unit. Division by powers of $\varphi$ proves the unit claim.

Suppose $h\notin\Z$ for $a=2$ or $2h\notin\Z$ for $a=1/2$. The quadratic coefficient $M$ of $Q(J)$
is irrational by the scalar formulas and $h\ne0$. If the degree
of $w$ over $K_0$ is at least three, rationality of $\mathbb E Q$
forces $n(n-1)M=0$. For $n=1$ it forces $Q(0)=Q(1)\in\Q$.
This requires both $u$ and $u-h$ to belong to $\{0,1\}$ for $a=2$
or to $\{0,1/2\}$ for $a=1/2$, impossible. This contradicts $n\ne0$.
It remains to treat degree two over $K_0$. Since $0<h<\sqrt{2a}$,
the cases are $a=1/2$ with $h=1/4,3/4$ or $a=2$ with $h=1/2,3/2$.
In these cases $n=1$ is already excluded
by the same argument, since $w\notin K_0$.

\subsection{The quadratic extensions of the golden field}
\label{c:sec:half-four}
\begin{proposition}\label{c:prop:half-four}
Suppose $a=1/2$ and $h\in\{1/4,3/4\}$, or $a=2$ and
$h\in\{1/2,3/2\}$. Rationality of the first logarithmic coefficient
and vanishing of the second force $n=0$.
\end{proposition}
\begin{proof}
Let $s=1/\sqrt5$, $\varphi=(1+\sqrt5)/2$ and put
\[
 (u_*,h_*,\sigma)=
 \begin{cases}
 (u,h,1)& a=1/2,\\
 (u/2,h/2,-1)& a=2.
 \end{cases}
\]
Then $w=1/(1+\varphi^{-2h_*})$ and
\[
 w^2=\alpha(2w-1),\qquad
 \alpha=\frac1{1-\varphi^{-4h_*}}=A_*+Cs,\qquad
 (A_*,C)=
 \begin{cases}
 (3/2,5/2)& h_*=1/4,\\
 (3/4,5/4)& h_*=3/4.
 \end{cases}
\]
Since $\varphi^{-4h_*}$ has norm $-1$ in $\Q(\sqrt5)$, it is not a
square there. Thus $1,s,w,sw$ are linearly independent over $\Q$.

\paragraph{Scalar coefficients.}
After rescaling, the irrational parts of $C_a$ in the table after
Lemma~\ref{c:averages} have opposite signs for the two exponents. The second coefficients
satisfy
\[
 D_{1/2}(y)=D_2(2y)=g(y),\qquad
 g(y)=-4sy^3/15+(s/5-2/25)y^2+(1/25-s/30)y.
\]
These are the second-order coefficients derived from the scalar
difference equation in Section~\ref{c:comp:gold}, with $U=2y$.

\paragraph{First coefficient.}
Take $Q(J)$ from Lemma~\ref{c:averages}. Its quadratic coefficient
is $\kappa=Q_*+\sigma h_*^2s$, where
$Q_*=(1/t-1)/2$ for $a=1/2$ and $Q_*=(1/t-1)/2+h^2/4$ for $a=2$.
Suppose $n\ne0$. For $n=1$ the independence of $1,w$ over
$\Q(\sqrt5)$ gives $Q(0)=Q(1)\in\Q$, forcing both
$u_*$ and $u_*-h_*$ into $\{0,1/2\}$, impossible. Put
\[
 Y=u_*-1/4,\qquad N=Y^2-1/16,\qquad L=h_*(Y-h_*/2),\qquad R=N-L .
\]
The binomial moments give
\[
 \mathbb E Q=Q(0)-n(n-1)\alpha\kappa
       +nw\big(Q(1)-Q(0)+2(n-1)\alpha\kappa\big)\in\Q.
\]
The parenthesis must vanish. Since the $s$ coefficient of $Q(J)$
is $\sigma((Y-h_*J)^2-1/16)$, comparison of the $s$ coefficients
in the parenthesis and the constant part yields
\[
 L=(n-1)(A_*h_*^2+\sigma CQ_*),\qquad N=nL.
\]
The value $L=0$ would give $Y=h_*/2$ and $Y^2=1/16$, a contradiction.
Hence $n=N/L$, $R=(n-1)L\ne0$, and
\[
 \bar Q=\sigma R\kappa=\frac{L^2+Rh_*^2(Cs-A_*)}{C}.
\]

\paragraph{Second coefficient.}
Put $V=w(1-w)$. The vanishing parenthesis above gives
\[
 Q(J)-\mathbb E Q=\kappa P_*(J),\qquad
 P_*(J)=J(J-1)-2(n-1)\alpha J+n(n-1)\alpha.
\]
By expanding in falling factorials and using $w^2=\alpha(2w-1)$,
\[
 \mathbb E P_*^2=2n(n-1)V^2+4n(n-1)^2(\alpha^2-\alpha)V.
\]
The second coefficient must therefore satisfy
\[
 0=\mathbb E g(u_*-h_*J)+\frac{(n+1)n(n-1)}{24}V
                         +\frac{\kappa^2}2\mathbb E P_*^2.
\]
We give the exact polynomial check. Define $\Delta f(j)=f(j+1)-f(j)$
and $f(j)=g(u_*-h_*j)$. Substitute $n=N/L$ and multiply by $L^3R$.
Since $R^2\kappa^2=\bar Q^2$, both scalar exponents give the same polynomial
\begin{align*}
 H={}&R\left(\sum_{j=0}^3\frac{\Delta^j f(0)}{j!}w^j L^{3-j}
              \prod_{i=0}^{j-1}(N-iL)+\frac{(N+L)NRV}{24}\right)\\
 &+\bar Q^2 N\big(L V^2+2R(\alpha^2-\alpha)V\big).
\end{align*}
Reduce $H$ first by $w^2=\alpha(2w-1)$ and then by $s^2=1/5$.
For each $h_*$ the coefficients of $1,s,w,sw$ are four degree-eight
polynomials in $Y$ with monic greatest common divisor
$Y^2-1/16$. Linear independence
forces all four polynomials to vanish, so $N=0$ and $n=0$,
contrary to the assumption.
\end{proof}
By \eqref{c:eq:pd} we have $0<h<\sqrt{2a}$. For $a=1$ only
$h=1/2,1$ remain. For $a=2$ the remaining $h$ must be an integer,
so $h=1$, and for $a=1/2$ the remaining $2h$ must be an integer,
so $h=1/2$. This proves the asserted restriction.

\subsection{The Euler pencil of slope one half}
\label{c:comp:half-euler}
Take $\gamma=1$, $\ell=1/2$, $t=\rho>4/7$ and write
$\beta=(d,-n-d,u+d/2)^t$. All parameters in this subsection are rational.
We classify the remaining shifts, so assume $n\ne0$.

\begin{proposition}\label{c:comp:he}
The complete list with $n\ne0$ is
\[
 n=1,\qquad d=t(4u-1)/16-1/2,\qquad
 c=\frac{u^2}{4}+\frac{d^2}{2t}-\frac1{16},
 \qquad
 \begin{array}{c|l}
 u & t\\\hline
 0 & t>4/7\\
 1/2 & 8/5,\ 8/13 .
 \end{array}
\]
\end{proposition}

\begin{proof}
Use the polynomial binomial average with $w=2-\sqrt2$,
so that $w^2=4w-2$. Explicitly $\mathbb E[(J)_r]=(n)_r w^r$,
where the parentheses denote falling factorials.
Put
\[
 Q(J)=\frac{(u-J/2)^2}{4}-\frac1{48}
       +\frac{(d+J)^2}{2t}+\frac{J(n-J)}2
      =Q(0)+LJ+MJ^2,
\]
where $L=-u/4+d/t+n/2$ and $M=1/(2t)-7/16$. Since
\[
 \mathbb E Q=Q(0)-2n(n-1)M+n(L+(4n-3)M)w ,
\]
rationality of the first logarithmic coefficient forces
$L+(4n-3)M=0$. Write
\[
 U=Q-\mathbb E Q=M\big(J^2+(3-4n)J+2n(n-1)\big),\quad
 P=\frac{(u-J/2)/4-(u-J/2)^3+(n+1)J(n-J)}{24}.
\]
The scalar Euler expansion and the logarithm of the Gaussian binomial
coefficient both have zero cubic term. Hence
\[
 J_2=\mathbb E(P+U^2/2),\qquad
 J_3=\mathbb E(UP+U^3/6).
\]
Indeed, for nonnegative integral $n$ these follow by taking the
logarithm of the average of
$\exp(\varepsilon U+\varepsilon^2P+O(\varepsilon^4))$.
The general case follows by polynomial continuation in the shifts.

Put $X=64M^2$. Expanding the falling factorials and reducing by
$w^2=4w-2$ gives
\[
 96J_2=A+nBw,\qquad
 48J_3=n(n-1)M(C+3Dw),
\]
where
\begin{align*}
 A&=3n(n-1)(4n-11)X+n(n-1)(4n+13+6u)-4u^3+u,\\
 B&=-18(n-1)(n-3)X-5n^2-12nu-15n+6u^2+9u+20,\\
 C&=-(112n^2-688n+931)X-14n^2-48nu-118n+12u^2+84u+295,\\
 D&=2(32n^2-196n+265)X+8n^2+28nu+67n-8u^2-48u-168 .
\end{align*}
In particular $A=B=0$. If $M=0$, their resultant in $u$ equals
\[
 -32(n-1)^2(472n^4+2096n^3+3063n^2-1172n-4420).
\]
The quartic has no rational root, by reduction modulo $7$.

Suppose $M\ne0$ and $n\ne1$. We have $C=D=0$. If $n=2$,
the resultant of $B,D$ in $X$ is $-6(26u^2-29u-4)$, whose
quadratic factor has nonsquare discriminant $1257$.
Otherwise use
\[
 2C+3D=-(n-2)((32n-136)X+4n+12u+43).
\]
Solve the second factor for $u$ and substitute into $B,D$.
Their resultant in $X$ is
\[
 \frac4{81}(4n-17)^2
 \left(\begin{aligned}
 &43648n^6-600832n^5+2137232n^4-128128n^3\\
 &\qquad{}-2411896n^2+598352n+447331
 \end{aligned}\right).
\]
Modulo $17$ the sextic is
$-8(n^3-7n^2-4n-1)(n^3+5n^2+6n-3)$, with no root.
Both modular root tests use leading coefficients prime to the test
prime. For $n=17/4$ the equation gives $u=-5$, and
$B=3615/16-585X/8$ and $D=20X-1175/4$ have no common root.

Thus $n=1$. Now $B=3u(2u-1)$, so $u=0,1/2$. The equation
$L+M=0$ gives $d$ as stated, and $c=Q(0)-1/24$.
For sufficiency and the final restriction on $t$, the Durfee
recursion at $n=1$ gives exactly the sum of two terms on the
opposite-shift plane, with parameters
\[
                  (u,d),\qquad (u-1/2,d+1).
\]
The two normalizations agree because $Q(0)=Q(1)$.
The second term is modular in both cases by the classification on
that plane. Hence the full sum is modular precisely when the first
term is. For $u=0$ this always holds. For $u=1/2$ it is equivalent to
\[
                 d/t=1/16-1/(2t)\in1/4+\tfrac12\mathbb Z .
\]
The interval $-13/16<d/t<1/16$ leaves the two values
$-1/4,-3/4$, giving exactly the stated $t$.
\end{proof}

\begin{corollary}\label{c:cor:flat}
Let $\gamma=1$, $\ell=1/2$ and $\rho>4/7$ be rational. Put
\[
 d=\rho/16-1/2,\qquad
 \beta=(d,-1-d,1/2+d/2)^t,\qquad c=d^2/(2\rho).
\]
Then $J_1=c$ and $J_j=0$ for every $j\ge2$. The triple is modular
exactly at $\rho=8/5$ and $8/13$.
\end{corollary}
\begin{proof}
We give an exact identity which isolates the part invisible in
the radial expansion. Keep the notation $Z(n,u,d)$ of
\eqref{c:eq:finite} and put $\nu=d/\rho$. Then
\begin{equation}\label{c:eq:remainder}
 \begin{aligned}
 q^c Z(1,1/2,d)
   &=M_\rho(\tau)+R_\rho(\tau),\\
 M_\rho(\tau)
   &=q^c\bigl(\tfrac12 Z(0,-1/2,d)+Z(0,0,d+1)\bigr),\\
 R_\rho(\tau)
   &=\tfrac12\bigl(\Theta(\nu)-\Theta(\nu+1/2)\bigr).
 \end{aligned}
\end{equation}
Both terms in $M_\rho$ are modular functions by
\cite[Table~2 and Theorem~1.1]{cw34}, or by
Theorem~\ref{c:th:compopp}. They have the same normalization since
\[
       \frac{(d+1)^2}{2\rho}-\frac1{16}
                   =\frac{d^2}{2\rho}=c .
\]
To prove \eqref{c:eq:remainder}, apply \eqref{c:eq:finite} with
$n=1$ to write the unnormalized sum as
$Z(0,1/2,d)+Z(0,0,d+1)$. In \eqref{c:co:dur} the even and odd scalar sums are
$\tfrac12(G_1(q^u)\pm G_1(-q^u))$, respectively. Euler's product
$G_1(z)=(-q^{1/2}z;q)_\infty$ gives
\[
 G_1(q^{-1/2})=2G_1(q^{1/2}),\qquad
 G_1(-q^{-1/2})=0,\qquad
 q^{1/24}G_1(-q^{1/2})=\eta(\tau).
\]
Subtracting $\tfrac12 q^c Z(0,-1/2,d)$ from
$q^c Z(0,1/2,d)$ therefore leaves exactly $R_\rho$.

For $q=e^{-\eps}$, Poisson summation gives
\[
 R_\rho=
 2\sqrt{\frac{2\pi}{\rho\eps}}
 \sum_{\substack{j\ge1\\ j\ {\rm odd}}}
        \cos(2\pi j\nu)\exp\!\left(-\frac{2\pi^2j^2}{\rho\eps}\right).
\]
The zero mode cancels. For $0<q<1$ the zero-index terms alone
give $M_\rho\ge 3q^c/2$, so $R_\rho/M_\rho$ is exponentially small.
Thus $\log(q^c Z(1,1/2,d))$ has the same power expansion as
$\log M_\rho$. The cusp expansion of the latter has no terms of
positive order. This proves all the asserted equations for $J_j$.

On a common finite-index subgroup $R_\rho$ transforms with
weight $1/2$. If the left side of \eqref{c:eq:remainder} is
modular, $R_\rho$ also has weight zero. An element with nonzero
lower left entry then forces $R_\rho$ to vanish identically.
Conversely its vanishing suffices. The first term of the Poisson
series shows that this happens only if $\cos(2\pi\nu)=0$, and
then every odd harmonic vanishes. In
$-13/16<\nu=1/16-1/(2\rho)<1/16$ the two possibilities are
$-1/4$ and $-3/4$, as claimed.
\end{proof}

\subsection{The two coupled golden-ratio pencils}
\label{c:comp:gold}
Take $(\gamma,\ell)=(2,1)$ or $(1/2,1/2)$ and $\rho>2/3$.
Write $\beta=(d,-n-d,u+\ell d)^t$, and put $U=u$ in the first
case and $U=2u$ in the second. Here we assume $n\ne0$.

\begin{proposition}\label{c:comp:goldprop}
For these two pencils with $n\ne0$ the conditions $c=J_1\in\Q$ and
$J_2=J_3=0$ suffice for modularity. The complete list off the
opposite-shift plane is $n=1$ with
\[
\begin{array}{cc|rr}
\gamma &U &(d+1/2)/\rho & c-d^2/(2\rho)\\\hline
2&1& 1/5 & 17/120\\
2&2& 1   &113/120\\
2&3& 2   &257/120\\ \hline
1/2&1&1/20 &-1/60\\
1/2&2&-1/4 &-1/15\\
1/2&3&-3/4 &-1/60
\end{array}
\]
Each row applies to every rational $\rho>2/3$.
\end{proposition}

\begin{proof}
Put $s=1/\sqrt5$ and $w=(5s-1)/2$. In the two rows for
$\gamma$, the scalar point $x_0$ is $w$ or $w^2$, respectively.
In both cases $1/(1+x_0^\ell)=w$. We use the binomial functional
$\mathbb E[(J)_i]=(n)_iw^i$, with falling factorials.

\smallskip\noindent\emph{Scalar coefficients.}
Let $S_\gamma(y)=\sum_{m\ge0}q^{\gamma m^2/2+ym}/(q)_m$ and write
$C_\gamma(y),D_\gamma(y),E_\gamma(y)$ for the first three
positive-order logarithmic coefficients of $S_\gamma(y)$.
Then
\begin{align*}
 C_2(U)&=-1/60+U^2/4-U/20-sU(U-1)/4,\\
 C_{1/2}(U/2)&=-1/40+U/20+sU(U-1)/4,\\
 D_2(U)=D_{1/2}(U/2)&=
       \frac{s(-2U^3+3U^2-U)}{60}+\frac{U-U^2}{50}
       =:D(U),\\
 E_2(U)=-E_{1/2}(U/2)&=
       \frac{s(-U^4+2U^3-7U^2+6U)}{600}
                      +\frac{-2U^3+3U^2-U}{500}=:E(U).
\end{align*}
Here is a way to check the coefficients without further saddle
calculations. The scalar series satisfies the exact relation
\[
 S_\gamma(y)=S_\gamma(y+1)+q^{y+\gamma/2}S_\gamma(y+\gamma).
\]
The leading ratio $S_\gamma(y+h)/S_\gamma(y)$ tends to $x_0^h$.
Set $P_y=\varepsilon C_\gamma(y)+\varepsilon^2D_\gamma(y)
+\varepsilon^3 E_\gamma(y)$. Substitution of the displayed
polynomials, using $s^2=1/5$, gives
\[
 x_0 e^{P_{y+1}-P_y}
  +x_0^\gamma e^{P_{y+\gamma}-P_y-\varepsilon(y+\gamma/2)}
                    =1+O(\varepsilon^4).
\]
At each successive order any difference between two polynomial
solutions satisfies $f(y)=x_0 f(y+1)+x_0^\gamma f(y+\gamma)$.
Comparison one degree below its leading term shows that $f$ is
constant, since $x_0+\gamma x_0^\gamma>0$. The constants at $y=0$
are fixed by the modular scalar identities \cite[Theorem~3.3]{vz}.

\smallskip\noindent\emph{One calculation for both pencils.}
Use $\sigma=1$ for $\gamma=2$ and $\sigma=-1$ for $\gamma=1/2$.
Define $L,M$ by
\[
\begin{array}{c|cc}
\gamma&L&M\\\hline
2&d/\rho+n/2-U/2+1/20 &1/(2\rho)-1/4\\
1/2&-d/\rho-n/2+1/20&1/2-1/(2\rho)
\end{array}
\]
and form
\begin{align*}
 Q&=LJ+MJ^2-\tfrac{s}{4}(U-J)(U-J-1),\\
 P&=D(U-J)+\tfrac{n+1}{24}J(n-J),\qquad
 R=Q-\mathbb EQ .
\end{align*}
In the binomial average the first-order exponent is $\sigma Q$
up to a rational constant independent of $J$. The next two
exponents are $P$ and $\sigma E(U-J)$. Indeed the logarithm of
the normalized Gaussian binomial has no term of degree three
since $\log((e^v-1)/v)-v/2$ is even. Thus, on centering the
first-order exponent and taking the logarithm, we require
\[
 \mathbb E Q\in\Q,\qquad
 \mathbb E(P+R^2/2)=0,\qquad
 \mathbb E\big(E(U-J)+RP+R^3/6\big)=0.
\]
The centering is legitimate for arbitrary rational $n$ by
polynomial continuation from nonnegative integers.

Take the coefficient of $s$
in the first expression and the coefficients of $1,s$ in the other
two, in that order. Multiply the five polynomials respectively by
$8,400,240,12000,2400$, and call the results $f_1,\ldots,f_5$.
For example,
\[
 f_1=20Ln-20Mn^2+40Mn-3n^2-2nU+5n-2U^2+2U .
\]
It suffices to check the ideal membership over $\Q$ given by
\begin{equation}\label{c:comp:goldelim}
           n(n-1)(4M+1)(20M+7)\in(f_1,\ldots,f_5).
\end{equation}
The following rational row reduction verifies this membership.
\begin{enumerate}
\item Compute the moments $m_i=\mathbb E J^i$ for $0\le i\le6$,
using $m_0=1$ and
\[m_i(n)=nw\sum_{j<i}\binom{i-1}j m_j(n-1).\]
Reduce by $s^2=1/5$ after each multiplication.
The five polynomials in $L,M,U,n$ have total degrees $3,5,5,7,7$
and respectively $8,21,23,52,54$ nonzero monomials.
\item For each $f_i$ include as rows the coefficients of
$m f_i$ for every monomial $m$ of degree $\le10-\deg f_i$.
Use the $1001$ monomials of degree at most ten as columns.
The resulting $652$ rows have rank $582$ over $\Q$. Appending
the row on the left of \eqref{c:comp:goldelim} leaves rank $582$.
\end{enumerate}
It follows that the target in \eqref{c:comp:goldelim} is a rational
linear combination of the indicated multiples.
In both pencils $M>-1/4$. Since $n\ne0$, we obtain $n=1$.
Now $f_1=0$ gives $L+M=(U^2-1)/10$. After this substitution
\[
 f_2=-4(U+1)(U-1)(U-2)(U-3),\qquad
 f_3=2(3U+2)(U-1)(U-2)(U-3).
\]
This proves the first three columns of the table.

\smallskip\noindent\emph{Exact evaluation.}
Let $\Theta(y)=\sum_{m\in\Z}q^{\rho(m+y)^2/2}$, $\nu=d/\rho$,
$\delta=(d+1/2)/\rho$, and write
\[
 W_y(a)=\sum_{m\ge0}\frac{q^{\gamma m^2/2+ym}}{(q)_m}
                       \Theta(a+\ell m).
\]
The two Durfee terms for $n=1$ give the normalized triple sum
\[
 \frac{q^{c+1/24-d^2/(2\rho)}}{\eta(\tau)}
        \left(W_u(\nu)+q^{-\delta}W_{u-\ell}(\nu+1/\rho)\right).
\]
For $U=1$ the two scalar shifts are $\ell$ and zero,
and $\delta=C_\gamma(\ell)-C_\gamma(0)$. Thus both summands
are modular at the indicated normalization by the opposite-shift
classification.

If $\gamma=2$ and $U=2,3$, then $\delta=U-1$ and $2\nu+1/\rho$
is integral. Evenness and periodicity of $\Theta$ give the same
theta factor in both terms. The expression in parentheses is
$q^{1-U}\Theta(\nu)S_2(U-2)$ by the scalar relation.

If $\gamma=1/2$ and $U=2,3$, then $-\delta=u-3/4$ and
$2\nu+1/\rho\equiv-1/2\bmod 1$. We obtain
$\Theta(\nu+1/\rho+m/2)=\Theta(\nu+(m+1)/2)$.
The expression in parentheses now equals $W_{u-1}(\nu)$.
Indeed, in $W_{u-1}(\nu)-W_u(\nu)$ cancel $1-q^m$ and replace
$m$ by $m+1$. This accounts for the change of parity in the
theta factor. The resulting scalar shifts $0,1/2$ are both
allowed on the opposite-shift plane. These evaluations prove
sufficiency and give the last column of the table. The
normalization is unique because the cusp expansion fixes $c$.
\end{proof}

\subsection{The Euler pencil of slope one}\label{c:sec:one}
Suppose $\gamma=\ell=1$, so $\rho>1$ and
$\beta=(d,-n-d,u+d)^t$. We prove that the only modular shifts with
$n\ne0$ are
\[
          \beta=(-1/2,-1/2,0)^t,\qquad c=1/(8\rho).
\]
We use the prime $17$. The shift and the matrix may both have
denominators divisible by this prime. The leading cusp coefficient
controls two coordinates. For the other two we treat the integral
case by lifting residues and the remaining case by comparing the
highest-degree terms.

\subsubsection{Two integral coordinates}
At the point $(2/3,1/3,1/2)$ the shift factor in the cusp
coefficient is $3^n2^{-u}$. Its remaining factor is a square
root of a positive rational. Consequently $3^n2^{-u}$ is in
$\Q^{\rm ab}$ by Lemma~\ref{pre:cusp}. Every conjugate of this
positive radical is real,
since the field it generates is Galois and lies in $\R$.
The conjugates have the same absolute value, hence its square
is rational. Valuations at $2$ and $3$ give $2u,2n\in\Z$.
In particular $n,u$ are $17$-integral.

Within this subsection $A,B$ denote two scalar coordinates
in place of the remaining parameters. Put
\[
 B=\frac1{2\rho}-\frac14,\qquad
 A=-\frac u2+\frac d\rho+\frac n2+B,
 \qquad -\frac14<B<\frac14.
\]
Then $Q(J)-Q(0)=AJ+BJ(J-1)$ in the binomial formula, with $w=2/3$.
For clarity we specify a recurrence for the four logarithmic
coefficients $R_j$ used below. Write $\mathrm B_r(x)$ for Bernoulli
polynomials, $\mathrm B_r=\mathrm B_r(0)$, and
$S_r(x)=(\mathrm B_{r+1}(x+1)-\mathrm B_{r+1}(1))/(r+1)$.
Define $P_1=AJ+BJ(J-1)$, $P_3=P_5=0$ and for $r=2,4$ put
\[
 P_r=\frac{\mathrm B_r}{r\,r!}\left(
 S_r(n)-S_r(J)-S_r(n-J)
 -\frac{2^r-1}{r+1}\mathrm B_{r+1}(u-J+1/2)\right).
\]
Indeed the first three terms come from the Gaussian binomial
coefficient, and the last from Euler--Maclaurin summation on the
scalar Euler product with shift $u-J$. For $j=1,\ldots,5$ compute
\[
 G_0=1,\quad G_j=\frac1j\sum_{i=1}^j iP_iG_{j-i},\qquad
 M_j=\mathbb E G_j,\qquad
 R_j=M_j-\frac1j\sum_{i=1}^{j-1}i R_i M_{j-i}.
\]
These are exponential and logarithm recurrences. To evaluate the
expectation replace $J^k$ by
$\sum_{r=0}^k\left\{\begin{smallmatrix}k\\r\end{smallmatrix}\right\}
(n)_r(2/3)^r$, where the braces denote Stirling numbers of the
second kind and $(n)_r$ is a falling factorial.
Modularity forces $R_2=\cdots=R_5=0$. These four polynomials over
$\Z_{(17)}$ have respectively $14,21,56,98$ terms. Their
degrees in $A,B$ jointly are at most $j$. The part of degree $j$
comes from $P_1$ alone and is independent of $u$.

\subsubsection{Integral solutions}
Suppose first that $A,B$ are $17$-integral. Reduce the four
polynomials modulo $17$ and evaluate on the $17^4$ quadruples
$(n,u,A,B)$, testing the equations in increasing order.
The successive numbers remaining are
\[
                  5593,\quad1211,\quad898,\quad892 .
\]
The final list is the following, with $e=1,-1$ and
$u_0\in\{0,1/2,-1/2\}$.
\[
\begin{array}{c|c|c|c}
 n&u&A&B\\\hline
 0&u_0&\text{any}&\text{any}\\
 1&1/2&0&\text{any}\\
 -1/2&0&0\text{ or }e&e/4\\
 -1/2&1/2&e/4&e/4\\
 -1/2&-1/2&3e/4&e/4
\end{array}
\]
All displayed rows also annihilate the four polynomials over $\Q$,
by substitution with the free parameters left indeterminate.
To lift these rows, subtract the known solution with the same
free parameters. Express the resulting polynomial differences
as a matrix times the column of coordinate differences by changing
one coordinate at a time. Modulo $17$ the matrix becomes the
corresponding Jacobian. If it has full column rank, a maximal
minor is a unit, so the coordinate differences vanish exactly.
One row will require a higher-order version of this argument.

For $n\equiv0$, subtract the values at $(0,u_0,A,B)$, so
that the two factors in a polynomial difference expansion are
$n,u-u_0$. The columns of the difference matrix reduce to the
partial derivatives in $n,u$. Over the $17^2$ choices of $A,B$,
the counts with rank less than two are
\[
\begin{array}{c|rrr}
 u_0& R_2,R_3 & R_2,\ldots,R_4 & R_2,\ldots,R_5\\\hline
 0&17&2&0\\
 -1/2&17&0&0\\
 1/2&21&0&0
\end{array}
\]
Thus $n=0$ exactly. At the eight points with $n\equiv-1/2$
use all four columns $n,u,A,B$. The determinants for rows
$R_2,\ldots,R_5$ are $14,2,10,9$ in the table order, taking
$A=0$ first, independently of $e$. The same argument gives
$B=\pm1/4$ exactly, excluded by the strict inequalities.

For the remaining row first set $n=1$ and $u=1/2$ exactly. The series in the logarithm through
order five is $(1+2e^{A\varepsilon})/3$. This follows by evaluating
$P_r$ at $J=0,1$. In particular $R_j$ is then divisible by $A^j$.
Taking differences first in $n$, then in $u$, and finally in $A$
gives the three factors $n-1,u-1/2,A^2$. The matrix reduces to the
three columns $\partial_n,\partial_u,\tfrac12\partial_A^2$
applied to the polynomials at $(1,1/2,0,B)$.
The minor on rows $2,3,4$ is nonzero for all $B$ except $0,7,10$.
At $B=7,10$ use rows $2,4,5$ with determinants $10,7$
respectively. Thus $n=1$, $u=1/2$, $A=0$ exactly unless
$B\equiv0$.

For $B\equiv0$ we keep one further order of the expansion.
Set $x=n-1$, $y=u-1/2$ and give $x,y$ weight two and $A,B$
weight one. The parts of weight two in the even equations and
weight three in the odd equations, reduced modulo $17$, are
\[
 \begin{array}{c|l@{\qquad}c|l}
 R_2&11x+6y+2A^2 & R_3&8xB+13A^3\\
 R_4& 4x+6y      & R_5&5xA+9xB .
 \end{array}
\]
All lower weights vanish identically over $\Q$. In fact the odd
equations belong to $(x,y)(A,B)+(A^3)$. To see this, both vanish
at $A=B=0$ by parity, and at $x=y=0$ each is a constant times
$A^j$ by the two-term formula above. In the exact difference
matrix for the two even equations, the columns for $x,y$ are
invertible modulo $17$. Hence $x=A^2 X$, $y=A^2 Y$ with $X,Y$
integral at $17$ and $(X,Y)\equiv(7,1)$. If $A\ne0$, substitute
in the odd equations and divide by $A^2$. This gives two integral
polynomials in the ideal $(A,B)$ whose linear coefficient matrix
reduces to
\[
             \begin{pmatrix}13&5\\1&12\end{pmatrix}.
\]
The determinant is $15$ modulo $17$. Factoring out the column
$(A,B)^t$ gives an invertible matrix since $A,B$ both reduce to
zero. This contradicts $A\ne0$. Hence $A=0$ and $x=y=0$.

\subsubsection{A pole in either of the other coordinates}
Write $|\cdot|$ for the $17$-adic absolute value. Assume $n\ne0$
and $\max(|A|,|B|)>1$. For $j=3,5$ use $R_j/n$ in place of
$R_j$. This is a polynomial over $\Z_{(17)}$, since at $n=0$
only the scalar product contributes and its odd logarithmic
coefficients above order one vanish. For even $j$ keep $R_j$.
Scale $A,B$ to make their maximum norm one. After multiplying
the equations by the $j$th power of the scaling factor, reduction
retains only the part of degree $j$ in $A,B$. To reproduce the
test, put $P_2=P_4=0$ in the recurrence, divide the odd
equations by $n$ before evaluation, and use the $17$ residues for
$n$ and the $18$ projective pairs
$[1:0]$ and $[a:1]$ for $a\in\mathbb F_{17}$. The successive
counts are $33,4,2,1$. The sole survivor has
$n\equiv1$, $[A:B]=[0:1]$ after reduction.

Thus $|B|>H=\max(1,|A|)$. In $R_5/B^5$ consider the polynomial
variables $n,u,A/B,1/B$. The coefficient of the difference in
$n$ from $1$ is a unit. Indeed in the top-degree recurrence
$\partial_n R_5(1,u,0,1)=12$ modulo $17$. Since at $n=1$ the
polynomial $R_j$ is independent of $B$ and has degree at most $j$
in $A$, we obtain
\[
                    |n-1|\le (H/|B|)^5 .
\]
If $|A|>1$, comparison with $R_2(1,u,A,B)$ gives a contradiction.
Its quadratic coefficient is $1/9$, so it has norm $H^2$,
whereas the difference has norm at most $|n-1||B|^2<H^2$.
Hence $|A|\le1$ and $|n-1|\le |B|^{-5}$.
For $2\le j\le4$ the differences from $n=1$ are now strictly
smaller than one. Testing $R_j(1,u,A,0)$ over the $17^2$ pairs
leaves successively $15,5,1$ possibilities, with
$u\equiv1/2$ and $A\equiv0$.

Use the three factors $(n-1)B^5,u-1/2,A^2$ in rows $2,4,5$.
The first column reduces to $(0,0,12)^t$, since the $n$-differences
are divided by $B^5$. The other two columns in rows $2,4$
reduce to $(6,6)^t$ and $(2,0)^t$, respectively. Thus the
matrix has full rank and again $n=1$, $u=1/2$, $A=0$ exactly.

\subsubsection{The surviving shift}
Solving gives $d=-1/2$. For this shift the two terms of the finite
Durfee expansion have scalar shifts $1/2,-1/2$ and theta
characteristics $-1/(2\rho),1/(2\rho)$, respectively. The theta factors are equal by reflection,
and the second Euler product is twice the first. Thus the sum is
three times the modular product from the plane with $u=1/2$,
$d=-1/2$. Its required normalization is $c=1/(8\rho)$.
This proves \eqref{c:eq:three}.

\section{The split complementary matrices}\label{c:sec:split}
For $\ell=0$ the sum factors as a rank-two sum and a scalar sum.
In the Euler case cancellations between factors give additional
shifts. In this section $s,t,h$ denote shift parameters.

\subsection{The Euler factor}
For $\gamma=1$ we have
\[
 A=\begin{pmatrix}\rho&1-\rho&0\\1-\rho&\rho&0\\0&0&1\end{pmatrix},
 \qquad \rho>\frac12,\qquad \beta=(s+t,s-t,h)^t .
\]
Write $H=\{0,1/2,-1/2\}$ and $e(h)=h^2/4-1/48$.

\begin{proposition}\label{c:block}
For these matrices the conditions $J_2=\cdots=J_6=0$ are
equivalent to modularity for some rational $c$. When $\rho\ne1$
the complete list is
\[
\begin{array}{cccl}
\toprule
 s & |t| & h & c \\ \midrule
0 & \text{arbitrary} & H & t^2/(2\rho)-1/24+e(h)\\
1/2 & |1-\rho|/2 & H & \rho/8-1/24+e(h)\\
-1/2 & 0 & H & 1/(8\rho)-1/24+e(h)\\
-1/2 & \rho/2 & 1 & (\rho+1)^2/(8\rho)-1/24+e(0)\\
-1/2 & \rho & 3/2 & (2\rho+1)^2/(8\rho)-1/24+e(1/2)\\
\bottomrule
\end{array}
\]
An entry $H$ means any member of $H$.
For $\rho=1$, the shifts are $\beta\in H^3$ with
$c=\sum_i e(\beta_i)$, or permutations of $(t,-t,h)^t$
with $t\in\Q$, $h\in H$ and $c=t^2/2-1/24+e(h)$.
\end{proposition}

\subsection{Exact evaluations}
Write
\[
 E_s(z)=\prod_{j\ge0}(1+q^{j+s+1/2}e^z),\qquad
 \Theta_\rho(a)=\sum_{m\in\Z} q^{\rho(m+a)^2/2}.
\]
Euler's identity gives $E_h(0)$ as the scalar sum. For $h\in H$
the normalized product $q^{e(h)}E_h(0)$ equals
$\eta(\tau)^2/(\eta(2\tau)\eta(\tau/2))$ at $h=0$,
$\eta(2\tau)/\eta(\tau)$ at $h=1/2$, and twice the latter
at $h=-1/2$. These are modular functions on finite-index subgroups,
as is $\Theta_\rho(a)/\eta(\tau)$ for rational $a$ and positive
rational $\rho$, by the usual theta and eta transformation laws
after passage to the kernels of finite-order multipliers.

Let $b_m$ denote the coefficient of $e^{mz}$ in $E_s(z)E_s(-z)$.
Then $b_m=b_{-m}$, and the rank-two factor is
\[
 B=\sum_{m\in\Z}q^{(\rho-1)m^2/2+tm}b_m .
\]
For $s=0$ the Jacobi triple product gives
$b_m=q^{m^2/2}/(q)_\infty$, proving the first row.

For $s=1/2$, multiplying $E_s(z)E_s(-z)$ by $1+e^z$ gives
the Jacobi product with coefficients $q^{m(m-1)/2}/(q)_\infty$.
Take $t=(1-\rho)/2$, as its sign is immaterial. The weight
$q^{(\rho-1)m(m-1)/2}$ is symmetric under $m\mapsto1-m$,
so $b_m$ and $b_{m-1}$ give the same weighted sum. Thus
\[
                B=\frac1{2(q)_\infty}\sum_m q^{\rho m(m-1)/2}.
\]

For $s=-1/2$ the product is the same Jacobi product multiplied
by $1+e^{-z}$. Hence
\[
 B=\frac1{(q)_\infty}\sum_{m\in\Z}
       q^{\rho m^2/2+tm}(q^{-m/2}+q^{m/2}).
\]
Take $t\ge0$. When $2t/\rho$ is integral the two characteristics
$(t\pm1/2)/\rho$ are negatives modulo one. Completing the square gives
\[
 B=\frac{q^{-(t+1/2)^2/(2\rho)}}{(q)_\infty}
       (1+q^{t/\rho})\Theta_\rho((t+1/2)/\rho).
\]
For $t=0$ the binomial is just two. For $t/\rho=1/2$ or $1$
the respective identities
\[
    (1+q^{1/2})E_1(0)=E_0(0),\qquad
    (1+q)E_{3/2}(0)=E_{1/2}(0)
\]
give the last two rows. Since $(q)_\infty=q^{-1/24}\eta(\tau)$,
these formulas give precisely the displayed values of $c$.

\subsection{The radial calculation}
Set $g(z)=\log(1+e^z)$, $f(z)=\log\cosh(z/2)$ and let $B_j$
denote the Bernoulli polynomials. Euler--Maclaurin gives
\[
 \log E_s(z)\sim
 \eps^{-1}\int_0^\infty g(z-u)\,du
 -\sum_{j\ge1}\frac{(-\eps)^{j-1}B_j(s+1/2)}{j!}
                 g^{(j-1)}(z).
\]
This holds uniformly for real $z$ in compact intervals. It follows
from the shifted formula for $s+1/2\in[0,1]$ and removal or insertion
of finitely many factors for the other shifts. Since
$g(z)=\log 2+z/2+f(z)$ and $f$ is even, the scalar sum contributes
no odd logarithmic coefficient above order one. At order $2j\ge2$
its contribution is
\[
                -\frac{B_{2j+1}(h+1/2)}{(2j+1)!}f^{(2j)}(0).
\]

For $\rho=1$ all three factors are scalar. Vanishing at orders
$2,4,6$ gives
$\sum_i\beta_i^{2j+1}=4^{-j}\sum_i\beta_i$ for $j=1,2,3$.
Indeed the relevant nonzero derivatives of $f$ may be read off
from \eqref{c:eq:f} below. The three Bernoulli polynomials
$B_{2j+1}(1/2+z)$ are monic odd polynomials vanishing at $1/2$,
so they give a triangular basis of the span of
$z^{2j+1}-4^{-j}z$ for these $j$. Equivalently
\[
       \sum_i\beta_i(\beta_i^2-1/4)(\beta_i^2)^j=0,
                      \qquad 0\le j\le2.
\]
The Vandermonde matrix on distinct squared values shows that any
entry outside $H$ must occur with its negative. This proves the
identity-matrix case.

\subsubsection{Reduction to one Gaussian}
Suppose $1/2<\rho<1$ for the moment. If $Z$ is real normal with
mean $-\eps t$ and variance $\eps(1-\rho)$ then
$B=\mathbb E[E_s(Z)E_s(-Z)]$ by its moment generating function.
The leading integral in the paired logarithm is
$\pi^2/6+Z^2/2$ since its derivative is $g(Z)-g(-Z)=Z$.
Complete the square using $Z^2/(2\eps)$. The new normal variable
$U$ has mean $-\eps t/\rho$ and variance $\eps w$, where
\[
          w=\rho^{-1}-1,\qquad X=(t/\rho)^2,\qquad Y=w^2 .
\]
Up to terms of degree at most one in $\eps$, including the
leading pole, the logarithm of $B$ is therefore the formal series
\begin{equation}\label{c:eq:normal}
 \log\mathbb E\exp\left(
   -2\sum_{j\ge0}\frac{B_{2j+1}(s+1/2)}{(2j+1)!}
             \eps^{2j}f^{(2j)}(U)\right).
\end{equation}
For justification away from the stationary point, integral comparison
for the monotone summand bounds the error in the leading approximation
to $\log E_s(z)$ by $O_s(1+|z|)$ on the real line. After completion
of the square the contribution from $|U|>\sqrt\eps|\log\eps|$
is negligible to every algebraic order. On the remaining interval
one may use the compact expansion and Taylor polynomials to any
desired order, then take the Gaussian moments.
The logarithmic radial coefficients are rational functions of
$\rho,s,t,h$ by the ordinary saddle expansion at the all-half point
\cite[Theorem~2.3]{vz}. Thus the identities extend to $\rho>1$
as polynomial moment identities even though $w<0$ there.

\subsubsection{Finite recurrences}
To compute the five coefficients needed for the elimination, write
\begin{equation}\label{c:eq:f}
       f(z)=\sum_{i\ge1}c_i z^{2i},\qquad
       c_i=\frac{(2^{2i}-1) B_{2i}(0)}{2i(2i)!}.
\end{equation}
This follows by expanding $f'(z)=\tfrac12\tanh(z/2)$. The
coefficients of $\eps^{2j}U^{2k}$ in the exponent of
\eqref{c:eq:normal}, for $j+k>0$, are
\[
 a_{jk}=-\frac{2B_{2j+1}(s+1/2)c_{j+k}(2j+2k)!}
                    {(2j+1)!(2k)!}.
\]
Let $d_{00}=1$ and compute the other exponential coefficients
through $2j+k\le6$ using
\[
  (2j+k)d_{jk}=\sum_{0\le a\le j,\,0\le b\le k,\,a+b>0}
      (2a+b)a_{ab}d_{j-a,k-b}.
\]
The normal moment formula gives $m_0=1$ and
\[
 m_i=\sum_{\substack{0\le l\le k\\2j+2k-l=i}}
    d_{jk}\frac{(2k)!}{(2k-2l)!\,l!\,2^l}X^{k-l}w^l,
 \qquad
 L_i=m_i-\frac1i\sum_{a=1}^{i-1} aL_a m_{i-a}\quad(i\ge1).
\]
Then $J_i=L_i$ for odd $i\ge3$, whereas $J_{2j}=L_{2j}+a_{j0}|_{s=h}/2$
for $j\ge1$.

\subsection{Eliminating the shifts}
Now $0<Y<1$ and $X\ge0$. The recurrences give
\begin{align*}
 -96J_2&=24Xs-3Ys(2s+1)+4h^3-h+8s^3-2s,\\
 -192J_3/w&=s(2s+1)(-12X+2Y(s+1)-2s+1).
\end{align*}
If $s=0$ the first equation forces $h\in H$. Reserve $s=-1/2$.
For every other $s$, $J_3=0$ determines
\[
              X=\frac{2Y(s+1)-2s+1}{12}.
\]
After this substitution,
\[
 17280J_5/w=s(Y-1)(s+1)(2s-1)(2s+1)
                        \big((9s+11)Y-6s+1\big).
\]
For $s=1/2$ we have $X=Y/4$ and the equation for $J_2$ gives
$h\in H$, as required. Reserve $s=-1$ also. Otherwise let
$Y=(6s-1)/(9s+11)$, whose denominator cannot vanish on this branch.
To check this last branch use the even equations as well. After
substituting $X$ and $Y$ as above, set
\[
              E_j=(9s+11)^{j/2}J_j,\qquad j=2,4,6 .
\]
These are polynomials in $s,h$. Applying the displayed recurrences
and taking resultants in $h$ gives, up to a nonzero rational factor,
\[
 \gcd\bigl(\operatorname{Res}_h(E_2,E_4),
           \operatorname{Res}_h(E_2,E_6)\bigr)
       =s^3(2s-1)^3(9s+11)^5(2s+3).
\]
The only new value $s=-3/2$ gives $Y=4$, a contradiction.

For $s=-1$ we have $X=1/4$, and $J_2=0$ gives
$3Y=4h^3-h-12$. Substitution gives
\[
 -138240J_4=(2h-5)(2h-3)(20h^4+44h^3+91h^2+109h+96).
\]
The quartic has no root modulo $11$. Since the leading
coefficient is prime to $11$, a rational root would be integral
there and give a root after reduction. The two linear roots
give $Y=16$ and $0$, respectively.

Finally at $s=-1/2$ the equation $J_2=0$ gives $12X=4h^3-h$.
Substitution gives
\[
           -138240J_4=h(h-1)(2h-3)(2h-1)(2h+1)(10h+7).
\]
The root $h=-7/10$ yields $X<0$. The roots in $H$ give $X=0$,
and $h=1,3/2$ give $X=1/4,1$, respectively. This proves the list.

\subsection{The other two scalar factors}
For $\gamma=2,1/2$ use the same coordinates $(s+t,s-t,h)^t$.
Take $h=0,1$ for $\gamma=2$ or $h=0,1/2$ for $\gamma=1/2$.
The pair $(s+t,s-t)$ is allowed precisely when
$(s+t,s-t,0)^t$ occurs in Proposition~\ref{c:block}. If $c'$ is the
normalization in that proposition for this shift then
\[
                     c=c'+1/48+C_\gamma(h).
\]
Indeed the first logarithmic coefficient of the rank-two factor
is rational by the saddle expansion at $(1/2,1/2)$. Rationality
of $c$ thus requires $C_\gamma(h)$ rational. This gives exactly
the two scalar choices in each case, and each scalar sum is
modular at the indicated normalization. Dividing by that function
and multiplying by the normalized Euler factor of shift zero
reduces the assertion in both directions to Proposition~\ref{c:block}.

\subsection{Completion of the complementary classification}

\begin{proof}[Proof of Theorem~\ref{c:main}]
We have seen in Section~\ref{c:sec:matrix} that the scalar exponent
must be $1/2$, $1$ or $2$.
Theorem~\ref{c:th:compopp} treats $n=0$. For $\ell>0$, $n\ne0$,
Section~\ref{c:slopes} leaves four pairs. Propositions~\ref{c:comp:he}
and~\ref{c:comp:goldprop} give the rows of Table~\ref{c:tab:one}
with an irrational coordinate. Section~\ref{c:sec:one} gives
the remaining row.
Section~\ref{c:sec:split} handles $\ell=0$. Conversely, for every
allowed matrix the choice $n=u=0$, $\nu=1/4$ occurs in
Theorem~\ref{c:th:compopp}.
\end{proof}

\begin{corollary}\label{c:degrees}
The degrees of the positive points of the modular matrices
\eqref{c:eq:family} are $1,2,4$. Degree four occurs exactly for
$\gamma=2$, $\ell=1/2,3/2$ in the chosen coordinate order.
\end{corollary}
\begin{proof}
The field is $\Q(x_0,x_0^\ell)$. At $\gamma=1$ it is rational
or $\Q(\sqrt2)$. At $\gamma=1/2$ it is $\Q(\sqrt5)$.
At $\gamma=2$ we have $x_0=\varphi^{-1}$, of norm $-1$, so $x_0$
is not a square in its quadratic field. Thus a half-integral
nonintegral $\ell$ gives degree four, since
$\Q(x_0,x_0^\ell)=\Q(x_0,\sqrt{x_0})$. For example
$\gamma=2$, $\ell=1/2$, $\rho=1$ and
\[
             \beta=(1/4,-1/4,1/8)^t,\qquad c=-13/480
\]
give a modular triple of degree four by Theorem~\ref{c:th:compopp}.
\end{proof}

\section{The Durfee pencil and its inverse}\label{d:sec:sieve}

We turn to the matrices $T_\rho$ and $T_\rho^{-1}$ in
$\Exc$. We use the same three rational parameters $s,t,n$ for
the shifts on the two pencils. Put
\[
 T=T_\rho,\qquad B=(s+t,s-t,2s+n)^t,\qquad
 \rho\in\Q,\quad \rho>1,
\]
with $T_\rho$ as in \eqref{intro:T}.
We compare $(A,\beta)=(T,B)$ with $(T^{-1},T^{-1}B)$.
Each parametrization covers all shifts, and switching the first
two indices sends $t$ to $-t$. The eigenvalue of $T$ on
$(1,-1,0)^t$ is $2(\rho-1)$, and its other two eigenvalues are
$2\pm\sqrt2$. Direct substitution gives the positive points
$(2/3,2/3,3/4)$ and $(1/3,1/3,1/4)$, respectively.

The finite Durfee identity underlying the lift and the exceptional
examples for duality appear in Cao and Wang \cite{cw}. Here we
determine all rational shifts over the entire interval $\rho>1$.
The cusp amplitude and the first six radial coefficients leave
the same candidates for both matrices. Only in the last row of
the table does their modularity differ.

\begin{theorem}\label{d:sieve}
For either orientation the conditions that the leading amplitude
lie in $\Q^{\rm ab}$ and that $J_1=c$, $J_2=\cdots=J_6=0$
hold if and only if the parameters occur in the following table
and $c$ has the value given below.
\[
\begin{array}{cccc}
\toprule
\rho&n&s&|t|\\\midrule
>1&0&0&\text{arbitrary}\\
>1&0&-1/2&0\\
>1&0&1/2&(\rho-1)/2\\\midrule
2&-1/2&0&0\\
2&-1/2&1/2&1/2\\
3/2&1/2&0,-1/4,-1/2&1/4\\
3/2&-1&1,1/2&0\\\bottomrule
\end{array}
\]
Set $w=1/\rho-1$ and $R=nw/12+n/18-sw/4$. The required normalization is
\[
 c=\frac12 \beta^t G\beta+
 \begin{cases}
 R-1/24&A=T,\\
 -R-1/12&A=T^{-1},
 \end{cases}
 \qquad G=(A+\operatorname{diag}(x_i/(1-x_i)))^{-1},
\]
where $x$ is the positive Nahm point of $A$.
\end{theorem}

\begin{theorem}\label{d:class}
With the normalization of Theorem~\ref{d:sieve}, every entry
in the table gives a modular triple for $T^{-1}$. For $T$ all
entries except the two with $n=-1$ give modular triples. The two
exceptions satisfy $J_j=0$ for all $j\ge2$.
\end{theorem}

We prove Theorem~\ref{d:sieve} in this section.
Section~\ref{d:sec:eval} settles modularity by evaluating the sums
separately for the two matrices.

\subsection{The amplitude and the Gaussian calculation}
By Lemma~\ref{pre:cusp} the leading amplitude of a modular sum,
\[
  (\det G)^{1/2}\prod_i x_i^{\beta_i}(1-x_i)^{-1/2},
\]
belongs to $\Q^{\rm ab}$. All factors outside $\prod_i x_i^{\beta_i}$
are square roots of positive rational numbers. Substitution gives
\[
 T^{-1}B=\left(-\frac n2+\frac{t}{2\rho-2},
              -\frac n2-\frac{t}{2\rho-2},n+s\right)^t,
 \qquad
 \prod_i x_i^{\beta_i}=3^n2^{-2s-2n},
\]
where the product has the same value for both matrices.
If $\alpha>0$ belongs to $\Q^{\rm ab}$ and $\alpha^m\in\Q$ for
some integer $m>0$, then $\alpha^2\in\Q$. Indeed its field
is Galois and real, so its conjugates are real and have the same
absolute value. The converse follows from quadraticity.
Taking valuations at three and two, the amplitude test becomes
\[
                      2n,\ 4s\in\Z.
\]

Put $a=t/\rho$, $X=a^2$, $\xi_i=x_i/(1-x_i)$ and $\mu=-G\beta$.
Let $z^2=\eps=-\log q$. Define $P_0(v)=v$ and
$P_{j+1}(v)=v(1+v)P_j'(v)$. With $B_j$ the Bernoulli numbers
($B_1=-1/2$), set
\[
 U_r(v,Y)=-\sum_{\substack{j,k\ge0\\2j+k=r+2}}
     \frac{B_j(-1)^k}{j!k!}P_{r-j}(v)Y^k,\qquad r\ge1 .
\]
Use a normal vector $Y$ with covariance $G$ and mean $z\mu$.
Compute the polynomial coefficients
\[
 H_i=[z^{2i}]\log\mathbb E\exp\left(
         \sum_{r=1}^{12}\sum_{l=1}^3z^r U_r(\xi_l,Y_l)\right),
 \qquad 1\le i\le6 .
\]
This is \eqref{pre:wick}, with
$P_j(\xi_l)=\Li_{-j}(x_l)$ and the
linear factor $\exp(-z\beta^t Y)$ absorbed into the mean by completing
the square. The resulting scalar factor is $\exp(z^2\beta^t G\beta/2)$.
Hence the radial test requires $c=H_1+\beta^t G\beta/2-3/24$ and $H_2=\cdots=H_6=0$.
Directly, $H_1=1/12+R$ for $T$ and $1/24-R$ for $T^{-1}$.

For the higher coefficients use the following recursion.
The upper triangular entries of $G$ in the order $11,12,13,22,23,33$ are
\[
 \begin{cases}
 (7/18+w/4,-1/9-w/4,-1/18,7/18+w/4,-1/18,2/9)&T,\\
 (4/9-w,4/9+w,1/3,4/9-w,1/3,1)&T^{-1}.
 \end{cases}
\]
For $T$ write $u=n/18-s/6$ and use
$\mu=(u-a/2,u+a/2,-2n/9-s/3)^t$. For $T^{-1}$ multiply the three
components of this $\mu$ by $2,2,3$, respectively. For each $v=\xi_l$ exponentiate
the polynomial in the corresponding variable via
$D_0=1$ and $iD_i=\sum_{j=1}^i jU_jD_{i-j}$.
Multiply the three series, replacing each monomial $Y^k$ by $M_k$,
where $M_0=1$ and
\[
 M_{k+e_l}=z\mu_l M_k+\sum_{j:k_j>0}G_{lj}k_jM_{k-e_j}.
\]
Take the formal logarithm through degree twelve.
Since a monomial of order $r$ in $z$ has total degree at most $3r$
in $Y$, $M_k$ may be truncated through
$12-\lceil |k|/3\rceil$ in $z$. Symmetry makes the result even in $a$.

Write $F_i(n,s,w,X)$ for the coefficients $H_i$ of $T$, $2\le i\le6$.
The same recursion for the inverse gives $(-1)^iF_i$.
All coefficients are $17$-integral, every term $w^kX^l$ has
$k+2l\le i$, and the respective monomial counts are
$18,40,90,164,289$. The recurrences above specify the polynomials using only
rational arithmetic. We give the residue counts and the
rank tests for lifting below.

\subsection{Reduction and lifting at 17}\label{d:lift}
Let $F=(F_2,\ldots,F_6)^t$. We work over $\Z_{17}$, where $n,s$
are integral. If $w,X$ are integral, test all four coordinates modulo $17$.
Otherwise let $d=17^{-\min(v_{17}(w),v_{17}(a))}$,
$W=dw$, $Y=d^2X$, and use
\[
       d^iF_i(n,s,W/d,Y/d^2).
\]
This expression is polynomial and reduces to the terms of weight $i$ in $(W,Y)$
for weights $(1,2)$. Modulo 17 the pair $(W,Y)$ is nonzero.
By weighted scaling it can be taken as $(1,y)$ for arbitrary
$y\in\mathbb F_{17}$ or $(0,1)$, since $Y=(da)^2$.
Allowing nonsquares in the first chart enlarges the search.
For the lifting step retain the original $d,W,Y$.
Weighted scaling preserves the column ranks used below.

The first search starts with $17^4$ tuples. For the second use
$17^2$ pairs $(n,s)$ and the $18$ choices for $(W,Y)$ above. For each $i$ from two to six retain the tuples where
the corresponding reduced polynomial vanishes. This gives
\[
\begin{array}{lrrrrrr}
\toprule
 &\text{initial}&F_2&F_3&F_4&F_5&F_6\\\midrule
\text{integral}&83521&5219&632&356&340&340\\
\text{scaled}&5202&306&52&20&20&20\\\bottomrule
\end{array}
\]
Three exact loci account for all scaled residues and 323 integral
residues. They are given by
\[
 (n,s)=(0,0),\qquad
 (n,s,X)=(0,-1/2,0),\qquad
 (n,s,X)=(0,1/2,w^2/4).
\]
In scaled coordinates replace $w,X$ by $W,Y$. Direct substitution
annuls all five equations identically. For the first locus
test the two Jacobian columns in $n,s$. For each of the other two
test the three columns in $n,s,X$, using $Y$ for $X$ in the scaled
test. The following table counts residues according to the first
index $i$ for which these columns have full rank in rows $2$
through $i$. It may be obtained by testing the minors on the
retained tuples.
\[
\begin{array}{c|rrr|rrr}
\toprule
&\multicolumn{3}{c|}{\text{integral}}&
\multicolumn{3}{c}{\text{scaled}}\\
s&i=3&i=4&i=5&i=3&i=4&i=5\\\midrule
0&263&22&4&17&1&0\\
-1/2&0&16&1&0&1&0\\
1/2&0&16&1&0&1&0\\\bottomrule
\end{array}
\]
Thus the columns are independent in every case.
Hold the remaining variables fixed. The difference of the
equations at the given zero and the explicit zero is a matrix times
the difference of the indicated coordinates, with reduction equal
to those Jacobian columns. Thus the explicit zero is the unique lift
in the indicated coordinates.

Thirteen further integral residues are reductions of the following
exact points. Here every comma-separated choice within a cell is
independent.
\[
\begin{array}{cccc}
\toprule n&s&w&X\\\midrule
0&\pm1/4&0&1/16\\
0&1/4&\pm1&1/4\\
-1/2&0&-1/2&0\\
-1/2&1/2&-1/2&1/16\\
-1/2&1/2,1&-1&1/4\\
-1/2&1/4,3/4&0&1/16\\
1/2&0,-1/4,-1/2&-1/3&1/36\\\bottomrule
\end{array}
\]
For these thirteen points take the Jacobian columns in the order
$n,s,w,X$. The determinant on rows $2,3,4,5$ is a unit at all but
$(1/2,0,-1/3,1/36)$. There the full Jacobian reduces to
\[
 \begin{pmatrix}
 2&3&2&5\\
 13&0&6&2\\
 3&5&3&10\\
 16&0&15&0\\
 1&12&15&0
 \end{pmatrix}
 \pmod{17}.
\]
The determinants on rows $2,3,4,5$ and $2,3,4,6$ are $0$ and $9$ modulo $17$, respectively.
This explains the role of $F_6$ even though the residue count
is unchanged. The same difference argument proves uniqueness of
each lift.

The last four integral residues are singular. For the following
data define $Q(h)=(n_0,s_0,w_0+h,Ch^2)$.
\[
\begin{array}{ccccc}
\toprule n_0&s_0&w_0&C&D\\\midrule
1&-1/2&0&7/60&2/405\\
1&-1&-1&-1/12&-1/162\\
-1&1&-1/3&7/12&1/162\\
-1&1/2&-1/3&8/15&-2/405\\\bottomrule
\end{array}
\]
Each residue is that of $Q(0)$, and the direct polynomial check is
\[
 F(Q(h))=h^3(D e_2+hR_0(h)),\qquad
 \operatorname{rank}_{\mathbb F_{17}}
 (F_n,F_s,F_X,e_2)\big|_{Q(0)}=4
\]
where $e_2=(0,1,0,0,0)^t$ and $R_0$ is a vector of integral
polynomials over $\Z_{17}$. In the order of the table
the minor on the first four rows of $(F_n,F_s,F_X,e_2)$ reduces
to $9,5,9,4$, respectively. Given a lift take $h=w-w_0$.
Subtract the equations at $Q(h)$ as before. This gives an exact
linear relation on
\[
               n-n_0,\quad s-s_0,\quad X-Ch^2,\quad h^3
\]
whose four columns reduce to the three indicated Jacobian columns
and $De_2$. Since $D$ is a unit, all four quantities vanish.
Thus even these singular residues have only the stated lifts.

Finally $-1<w<0$ discards every boundary point and $w=1$.
Substituting $X=(t/\rho)^2$ yields precisely the table in
Theorem~\ref{d:sieve}. Every remaining row satisfies the amplitude
test. The exact substitutions on the three loci and at the
isolated lifts prove the converse.

\section{Evaluations on the two Durfee pencils}\label{d:sec:eval}
We now prove Theorem~\ref{d:class}. Let
$\mathcal U(y)=(-q^{1/2+y};q)_\infty$. A positive definite theta series
on a lattice coset with rational data is modular of weight half the
rank on a suitable finite-index subgroup. This follows by clearing
denominators and applying the theta transformation law on cosets of
an even lattice. Quotients by the corresponding power of $\eta$
have weight zero, upon restriction to the kernel of the multiplier.
Whenever completing squares gives such a quotient, its normalizing
power of $q$ must agree with the unique value $J_1$ in
Theorem~\ref{d:sieve}.

\subsection{The three families on the original pencil}
Set $n=0$. For indices $i,j,k$ put $p=i+k$, $r=j+k$.
The quadratic term becomes $ij+pr+\rho(p-r)^2/2$.
For fixed $p,r$ the finite Durfee identity is
\[
 \sum_{k=0}^{\min(p,r)}
 \frac{q^{(p-k)(r-k)}}{(q)_{p-k}(q)_{r-k}(q)_k}
       =\frac{1}{(q)_p(q)_r}.
\]
Indeed summing over $k$, then over $p-k$, gives the
generating function in $z^p y^r$
\[
   \frac{1}{(zy;q)_\infty (z;q)_\infty}
    \sum_{h\ge0}\frac{(z;q)_h y^h}{(q)_h}
   =\frac{1}{(z;q)_\infty(y;q)_\infty}
\]
by the $q$-binomial theorem.
This is the rank-two lift in \cite{cw}. We are left with
\[
 \sum_{p,r\ge0}\frac{q^{pr+\rho(p-r)^2/2+s(p+r)+t(p-r)}}{(q)_p(q)_r}.
\]
Equivalently, if $b_m$ is the coefficient of $z^m$ in
$(-zq^{1/2+s};q)_\infty(-q^{1/2+s}/z;q)_\infty$, sum $b_m$
against $q^{(\rho-1)m^2/2+tm}$. The Jacobi triple product gives
the following three formulas, writing
$\theta(v)=\sum_{m\in\Z}q^{\rho m^2/2+vm}$.
\[
 (q)_\infty Z_{T,B}=
 \begin{cases}
  \theta(t)&s=0,\\
  2\theta(1/2)&s=-1/2,\ t=0,\\
  \theta(-\rho/2)/2&s=1/2,\ t=(1-\rho)/2.
 \end{cases}
\]
For the last row, multiplication of the generating product by
$1+z$ gives coefficients $q^{m(m-1)/2}/(q)_\infty$.
The two resulting contributions coincide by $m\mapsto1-m$
and $b_m=b_{-m}$. For the middle row multiply the Jacobi
product by $1+z^{-1}$. These formulas prove modularity.

\subsection{The corresponding families on the inverse pencil}
For $n=0$ put $v=t/(2\rho-2)$, so $\beta=(v,-v,s)^t$. The
quadratic term is
\[
  \frac{(i+j)^2}4+\frac{(i-j)^2}{8(\rho-1)}
                 -\frac{(i+j)k}2+\frac{k^2}2 .
\]
We claim
\begin{equation}\label{d:fold}
 Z_{T^{-1},\beta}=\frac1{(q)_\infty}
 \sum_{m\in\Z}q^{Lm^2+vm}\mathcal U(s-m/2)\mathcal U(s+m/2),
 \qquad L=\frac14+\frac1{8(\rho-1)} .
\end{equation}
To see this, first sum over $k$ by Euler's identity and
fix $m=i-j\ge0$.
The product $\mathcal U(s-m/2-j)$ equals
\[
 \mathcal U(s-m/2)q^{(s-m/2)j-j^2/2}(-q^{1/2-s+m/2};q)_j .
\]
With $a=-q^{1/2-s+m/2}$ and $c_0=q^{m+1}$, the remaining
sum apart from the factor $1/(q)_m$ is
\[
 \sum_{j\ge0}\frac{(a;q)_j}{(q)_j(c_0;q)_j}
        q^{\binom j2}(-c_0/a)^j
     =\frac{(c_0/a;q)_\infty}{(c_0;q)_\infty}.
\]
This is the $q$-Gauss sum with one upper parameter tending to
infinity. Equivalently, expand $(c_0 q^j;q)_\infty$ after using
$1/(c_0;q)_j=(c_0 q^j;q)_\infty/(c_0;q)_\infty$ and collect powers
of $c_0$. The finite identity left in degree $r$ is
$\sum_{j=0}^r\genfrac{[}{]}{0pt}{}{r}{j}_q(a;q)_j a^{r-j}=1$,
which follows from the Gaussian binomial recurrence. Negative $m$ follow by interchanging $i,j$. This proves
\eqref{d:fold}.

Put $D=L-1/8=\rho/(8(\rho-1))$ and
$\Theta(y)=\sum_{j\in\Z}q^{(j+y)^2/2}$. At $s=0$ the triple product
gives
\begin{equation}\label{d:invzero}
 (q)_\infty^2Z_{T^{-1},\beta}
     =\sum_m q^{Dm^2+vm}\Theta(m/2).
\end{equation}
For $s=1/2$ the factor $(q)_\infty \mathcal U(s-m/2)\mathcal U(s+m/2)$ is
$q^{-(m-1)^2/8}\Theta((m-1)/2)/(1+q^{m/2})$.
For $s=-1/2$ it is
$q^{-(m-1)^2/8}\Theta((m-1)/2)(1+q^{-m/2})$.
These are the Jacobi product after removing or inserting one
factor. In the first case take $v=1/4$, in the second take $v=0$.
Pairing $m$ and $-m$ gives
\[
 (q)_\infty^2 Z_{T^{-1},\beta}=
 q^{-1/8}\sum_m q^{Dm^2}\Theta((m-1)/2)
 \begin{cases}
  1/2 & s=1/2,\\
  2q^{m/4}&s=-1/2 .
 \end{cases}
\]
Indeed the two fractions with numerators $q^{\pm m/2}$ and
denominators $1+q^{\pm m/2}$ add to one. In each sum splitting
$m$ by parity and completing squares proves modularity.

\subsection{The cases \texorpdfstring{$n=\pm1/2$}{n = plus or minus one half}}
At $\rho=2$ put
$\Pi_m(z)=(z^m;z^m)_\infty$, $Q=q^{1/2}$ and $Q_8=q^{1/8}$.
Permuting the summation indices to $(k,j,i)$, Wang
\cite[Theorem 4.7, (4.40) and (4.39)]{wang} gives
\[
 Z_{T_2,(0,0,-1/2)}=\frac{\Pi_3(Q)^2}{\Pi_1(Q)\Pi_6(Q)},\qquad
 Z_{T_2,(1,0,1/2)}=\frac{\Pi_6(Q)^2}{\Pi_2(Q)\Pi_3(Q)} .
\]
For the inverse shifts use
\[
 T_2^{-1}=\frac14\begin{pmatrix}3&1&-2\\1&3&-2\\-2&-2&4\end{pmatrix}.
\]
Under the same permutation the exponents in the variable $Q_8$
are $4i^2+3j^2+3k^2-4ij-4ik+2jk$ plus $-4i+2j+2k$ and $4k$,
respectively. Thus Shi and Wang
\cite[Table 4 and Theorem 3.1, (3.4) and (3.2)]{sw}
give
\[
 \begin{aligned}
 Z_{T_2^{-1},(1/4,1/4,-1/2)}
 &=2\frac{\Pi_2(Q_8)^2 \Pi_3(Q_8)\Pi_{12}(Q_8)}{\Pi_1(Q_8)\Pi_4(Q_8)^2\Pi_6(Q_8)},\\
 Z_{T_2^{-1},(1/2,0,0)}
 &=\frac{\Pi_6(Q_8)^5}{\Pi_3(Q_8)^2\Pi_4(Q_8)\Pi_{12}(Q_8)^2}.
 \end{aligned}
\]
Replacing every $\Pi_m(z)$ by $z^{-m/24}\eta(m\tau_z)$, where
$z=e^{2\pi i\tau_z}$, gives the respective normalizing exponents
$-1/48,7/48,1/48,-1/48$.

For $\rho=3/2$, $n=1/2$, put $Q=q^{1/2}$ and $u=s+1/2$.
For $T^{-1}$ the shift is $(0,-1/2,u)$ up to interchange of
the first two coordinates. Sum the first two indices by Euler's
identity. At third index $k$ their product is
\[
 (-Q^{-k};Q)_\infty
  =Q^{-k(k+1)/2}(-Q;Q)_k(-1;Q)_\infty.
\]
After cancellation against $(q)_k$ the remaining series is Euler's
again. This gives
\[
 Z_{T^{-1},T^{-1}B}(q)=(-1;Q)_\infty(-Q^{2u};Q)_\infty .
\]

For $T$, take $t=1/4$ and collect the first two indices with sum $m$.
Their polynomial factor simplifies by the following identity,
where brackets denote Gaussian binomial coefficients.
\[
 \sum_{i=0}^m \genfrac{[}{]}{0pt}{}{m}{i}_{q^{-1}} q^{i/2}
     =Q^{-m(m-1)/2}(-Q;Q)_m .
\]
Indeed $H_m(y;r)=\sum_i\genfrac{[}{]}{0pt}{}{m}{i}_r y^i$ satisfies
$H_{m+1}=(1+y)H_m-y(1-r^m)H_{m-1}$ by the Gaussian binomial
recurrence. At $(y,r)=(Q,Q^{-2})$ the displayed product has
successive ratio $Q^{-m}(1+Q^{m+1})$ and satisfies the same recurrence
and initial values. Hence
\[
 Z_{T,B}(q)=\sum_{m,k\ge0}
 \frac{Q^{m^2+2mk+2k^2+2sm+(4s+1)k}}{(Q;Q)_m(Q^2;Q^2)_k}
 =(-Q^{2u};Q)_\infty .
\]
The last equality follows by extracting the coefficient of $y^j$
in $(-y;Q)_\infty$, with $y=Q^{2u}$. Indeed, after putting
$j=m+2k$ and subtracting $j(j-1)/2$ from
$m^2+2mk+2k^2-m-k$, the remaining exponent is $m(m-1)/2$.
The resulting coefficient identity is just
\[
 \frac{(-z;Q)_\infty}{(z^2;Q^2)_\infty}
   =\frac1{(z;Q)_\infty}.
\]
As $2u=0,1/2,1$, all these products are elementary eta quotients
up to a scalar and power of $q$. At $s=0,-1/2$ the
normalizations are $1/48$ for $T$ and $1/24$ for $T^{-1}$.
At $s=-1/4$ they are $-1/96$ and $1/96$, respectively.

\subsection{The two exceptions to duality}\label{d:exceptions}
For $\rho=3/2$ and $n=-1$ the two primal shifts are
$(1/2,1/2,0)^t$ and $(1,1,1)^t$. These are the counterexamples
of Cao and Wang \cite[Section~6.3]{cw}. We give a short argument
that also explains the difference between the two orientations.

Let $\beta(v)=(v,-v,0)^t$ and $F(v)=Z_{A,\beta(v)}$. Cancelling
$1-q^i$ and reindexing the first variable gives
\[
 F(v)=Z_{A,\beta(v)+e_1}+q^{A_{11}/2+v}Z_{A,\beta(v)+Ae_1}.
\]
At $v=-1/2$ the two shifts on the right have equal first two
coordinates. They are $(1/2,1/2,0)^t$ and $(1,1,1)^t$ for $T$,
and $(1/2,1/2,0)^t$ and $(1/2,1/2,-1/2)^t$ for $T^{-1}$.
These are precisely the two shifts in each orientation. The
derivatives of the two $Z$-factors vanish by symmetry, since the
derivative inserts the antisymmetric factor $(i-j)\log q$.
Consequently, at this value of $v$, the second term equals
$F'(v)/\log q$ and the first equals $F(v)-F'(v)/\log q$.
The differentiations are justified by locally uniform absolute
convergence.

For $T$ put
\[
       M_j=\sum_{m\in\Z}(m-1/3)^j q^{3(m-1/3)^2/4},\qquad j=0,1 .
\]
Multiplying both terms by $q^{1/24}$, we obtain, in their order,
\[
              \frac{2M_0/3-M_1}{\eta(\tau)},\qquad
              \frac{M_0/3+M_1}{\eta(\tau)}.
\]
Here the second term includes the $q^{1/4}$ from the recurrence.
Thus the two individual powers are $1/24$ and $7/24$, as forced
by Theorem~\ref{d:sieve}. The two theta series have weights
$1/2$ and $3/2$, respectively, by the theta transformation law
with constant and linear harmonic polynomials. The first term
of $M_1$ is $-q^{1/12}/3$. Thus both quotients contain a nonzero
weight-one summand in addition to the weight-zero term. On a
common subgroup a nonzero weight-one form cannot also have
weight zero, as is seen by using a matrix with nonzero lower
left entry. Neither primal sum is modular.

These two shifts actually satisfy the radial equations at
\emph{all} orders. For $q=e^{-\varepsilon}$ the zero Fourier
mode in Poisson summation vanishes for $M_1$ by oddness.
The nonzero modes give
\[
  \frac{M_1}{M_0}
   =O\!\left(\varepsilon^{-1}e^{-4\pi^2/(3\varepsilon)}\right).
\]
Indeed the Gaussian is $e^{-3\varepsilon y^2/4}$ and its Fourier
transform acquires a linear factor on inserting $y$.
Thus after multiplication by $q^c$ and division by $M_0/\eta$,
the two sums tend to $2/3$ and $1/3$ with exponentially small
error. Taking logarithms proves the assertion about $J_j$.

For $T^{-1}$ the right side of \eqref{d:invzero} at $v=-1/2$ is
\[
       \sum_{m,j\in\Z}q^{(m^2+mj+j^2)/2-m/2}.
\]
The derivative divided by $\log q$ inserts $m$. The center
of the quadratic is $p=(2/3,-1/3)^t$. The linear transformation
$R(m,j)^t=(-m-j,m)^t$ preserves the homogeneous form, has order
three, and $p-Rp=(1,-1)^t$. Hence rotation about $p$ preserves
the lattice and exponent. Averaging over the three rotations
replaces $m$ by $2/3$. The two terms of the recurrence are
therefore $F(-1/2)/3$ and $2F(-1/2)/3$. Both are modular at
$c=1/12$, since $A_{11}=1$ in this orientation. This proves
Theorem~\ref{d:class}.

\mainpart{V}{Global finiteness and earlier examples}

\noindent\emph{What this Part does.} Section~\ref{global:proof}
assembles the three main theorems. Membership in $\Exc$ is decided
by rational operations; the cases $r=3,2,1$ of the preceding Parts
give finiteness at a prescribed point (Theorem~\ref{global:local});
the shift classifications of Part~IV give
Theorem~\ref{intro:exceptional}, including infinitely many shifts
at every allowed matrix; and the degree bound of
Theorem~\ref{l:degree} together with the height theorem of
\cite{iso} turns the pointwise statement into
Theorem~\ref{intro:global}. Section~\ref{history} compares the
result with the earlier lists. Zagier's twelve examples and the two
tridiagonal matrices of \cite{tri} are located relative to $\Exc$;
apart from two singular matrices the former split between the
two families and the finite remainder, and the latter are isolated
points of degrees five and six in the remainder. The constructions of Cao and Wang on the
complementary family are then identified with specializations of
Part~IV, and the shifts found there off the plane used in that work
are evaluated.

\section{Proofs of the main theorems}\label{global:proof}

We first keep $x$ fixed. At this stage the search may depend on
its field, but the degree can be arbitrarily large. Only in the
last step will we have to make the set of points finite.

\subsection{Recognizing exceptional fibres}
Membership in $\Exc$ is decidable by rational operations.
For each order of the coordinates set
\[
       \rho=A_{11},\qquad \ell=A_{13}/\rho,\qquad
       \gamma=A_{33}-A_{13}^2/\rho
\]
and test \eqref{intro:B} entry by entry, allowing either sign of
$\ell$. Test \eqref{intro:T} with $\rho=A_{11}$, and repeat the
latter test with $A^{-1}$ in place of $A$. In each comparison
impose the strict inequalities in Section~\ref{intro}.
This test uses all rational $\gamma>0$. The restriction to
$\gamma\in\{1/2,1,2\}$ arises only when testing modularity on
the first family.

\begin{lemma}\label{global:line}
Let $x$ have multiplicative rank two and let $A_0$ be a rational
symmetric positive definite matrix with point $x$. If any such
matrix is exceptional then every such matrix is exceptional.
\end{lemma}
\begin{proof}
By \eqref{pre:fibre} the matrices lie on a single rational line
$A_0+u hh^t$ with $L_x=\Q h$. If an exceptional member is
$B_{\gamma,\ell,\rho}$, its point is $(w,1-w,z)$ as in
Table~\ref{intro:eleven}, with the same formula valid for all
positive $\gamma$ and rational $\ell$. Thus $v^t\log x=0$ and
$v$ spans $L_x$. Varying $\rho$ gives the whole positive
definite part of the line.

For $T_\rho$ and $T_\rho^{-1}$ the first two coordinates agree,
so $a=(1,-1,0)^t$ spans $L_x$. The direct line is immediate.
Since $Ea=-2a$, the rank-one inverse formula gives
\[
             T_\rho^{-1}=E^{-1}+
                          \frac{\rho}{4(\rho-1)}aa^t.
\]
The coefficient runs through every rational number greater
than $1/4$. This is the whole positive definite range since the
eigenvalue on $a$ is $-1/2$ before adding the rank-one term and
$E^{-1}$ is positive definite on $a^\perp$.
\end{proof}

\begin{theorem}[Finiteness at a prescribed point]\label{global:local}
Given $x\in(\overline{\Q}\cap(0,1))^3$, one can compute a finite
set containing every modular triple having that point and
$A\notin\Exc$.
\end{theorem}
\begin{proof}
Begin with the rational linear test of Section~\ref{pre:space}.
We may assume the point feasible and choose a rational positive
definite base $A_0$. Let $r$ be the multiplicative rank.

If $r=3$, \eqref{pre:linear} determines $A=VU^{-1}$.
After the exceptional test, Theorem~\ref{l:fixed} gives the
finite shift search.

If $r=2$, apply Lemma~\ref{global:line} to the chosen base.
When $A_0\in\Exc$ the desired list is empty. Otherwise choose
$0\ne h\in L_x$ and compute
\[
       \xi=\bigl(h^t(A_0+\diag(x_i/(1-x_i)))^{-1}h\bigr)^{-1}.
\]
Rationality of $\xi$ is decidable in the point field. Moving the
base by $u hh^t$ adds $u$ to $\xi$, and replacing $h$ by $d h$
divides $\xi$ by $d^2$. Thus the distinction is intrinsic.
For irrational $\xi$ use Theorem~\ref{i:thm:pfrob} for the
matrix parameters, discard nonrational and nonpositive definite
candidates, and apply Theorem~\ref{l:fixed} to each remaining
matrix. For rational $\xi$ use Theorem~\ref{x:thm:main}.

If $r=1$, first test the seven points of
Proposition~\ref{s:seven}, including their permutations. For
the six irrational points use Theorem~\ref{s:main}. Its two
exceptional lines lie in $\Exc$. At $(1/2,1/2,1/2)$ the matrix
has row sums one. If disconnected it is a permutation of
$B_{1,0,\rho}$ with $\rho>1/2$. In the connected case
Theorems~\ref{b:thm} and~\ref{h:main} give the finite set.
Explicitly, the integer $m$ of Theorem~\ref{b:thm} leaves at
most $24m+1$ possible half-integral totals. For each one we
need only the isolated components of the five radial equations,
with at most $43\,740$ ordered positive definite connected pairs.
This extraction allows positive-dimensional components elsewhere.

Combine the finitely many lists. Retain only rational shifts
and rational positive definite matrices outside $\Exc$ satisfying
\eqref{pre:linear}. Set $c=J_1(0,\beta;A)$, keeping it only if
rational. Every modular triple in the assertion passes these tests.
\end{proof}

\subsection{Infinite sets of shifts and of matrices}
\begin{proof}[Proof of Theorem~\ref{intro:exceptional}]
The necessary matrix restrictions and the full shift lists are
Theorems~\ref{c:main}, \ref{d:sieve} and~\ref{d:class}.
For completeness we exhibit infinitely many shifts at every
allowed matrix. On the first family take
\[
 \nu=\tfrac14+\tfrac j2,\quad d=\rho\nu,\quad
 \beta=(d,-d,\ell d)^t,\quad
 c=\frac{d^2}{2\rho}-\frac1{24}+s_\gamma,\qquad j\in\Z ,
\]
where $(s_{1/2},s_1,s_2)=(-1/40,-1/48,-1/60)$.
These entries occur in Theorem~\ref{c:th:compopp} with $u=0$.
On $T_\rho$ use $\beta=(t,-t,0)^t$ for arbitrary rational $t$,
and on the inverse use $T_\rho^{-1}(t,-t,0)^t$. These are the
first row of Theorem~\ref{d:sieve}, with its stated normalization.
Theorem~\ref{l:fixed} also shows directly that no matrix outside
$\Exc$ admits infinitely many modular shifts.
\end{proof}

\begin{proof}[Proof of Theorem~\ref{intro:points}]
By Theorem~\ref{global:local}, an infinite set of modular matrices
at one point must have infinitely many members in $\Exc$.
For the first family Theorem~\ref{intro:exceptional} and the strict
inequality $\ell^2<2\gamma$ leave precisely the nine pairs of
parameters in Table~\ref{intro:eleven}, with $\ell\ge0$.
For each pair the allowed interval in $\rho$ contains infinitely
many rationals. The same holds for the two orientations of the
second family. Changing $\rho$ changes the matrix, and each
permutation orbit is finite.

There is no double counting. In a multiset of size three containing
a complementary pair, deleting such a pair always leaves the same
value $z$. Indeed, if there are two possible pairs they share an
entry, so the other two entries agree. The value $z$ determines
$\gamma$ by $z^\gamma=1-z$, and the larger member of the pair
determines $\ell$ by $w/(1-w)=z^{-\ell}$. Neither point in the
last two rows contains a complementary pair, and they differ from
each other. The degrees follow from Corollary~\ref{c:degrees}
and the two rational points of the second family.
\end{proof}

\subsection{Letting the point vary}\label{global:variable}
\begin{proof}[Proof of Theorem~\ref{intro:global}]
Use Theorem~\ref{pre:order} to compute $j_{\rm fix}(3)$ and set
\[
           j_*=\max(7,j_{\rm fix}(3)),\qquad
           D_*=162j_*(j_*-1)(j_*-2).
\]
By Lemma~\ref{pre:radial} and Theorem~\ref{l:degree}, every
modular triple outside $\Exc$ has $[\Q(x):\Q]\le D_*$.
By Theorem~\ref{pre:height} we can enumerate a finite set of
possible points. Apply Theorem~\ref{global:local} at each point
and take the union of the finite output sets. This proves the
first assertion. The points of modular triples inside $\Exc$
are listed in Table~\ref{intro:eleven}. Adjoining them proves
the second assertion.
\end{proof}

The proof gives no numerical value of $j_{\rm fix}(3)$. Even if
that order were at most seven, the isolated-point count used here
would give $34\,020$. This number bounds the joint field degree. A practical search would need a sharper bound
or a different way of enumerating the isolated points.
The degree distribution in Table~\ref{intro:eleven} places no
restriction of degree four on the remaining triples.

For comparison, the equal-step rank-two classification
\cite[Theorem~1.1]{two} uses a reduction of the joint degree
bound from $24$ to $4$ followed by an explicit enumeration. In
rank three two tasks remain. One must produce the candidate list
outside $\Exc$ and decide modularity for its members. The argument
above establishes termination of the first procedure.
Corollary~\ref{c:cor:flat} illustrates why the radial equations
alone cannot serve as a general modularity test.

\section{Comparison with earlier modular triples}\label{history}

Two questions arise in comparing lists. Does a given matrix occur
in an earlier construction? If so, which shifts occur there?
Even on a single matrix, different shifts can give proportional
functions, as in \eqref{c:eq:three}. Throughout this section
we compare matrices and shifts up to the \emph{same} permutation.

\subsection{Zagier's twelve examples}

We use the numbering of Zagier \cite[Table~3]{zag} and the
matrices in Wang \cite[Section~4]{wang}, who proved modularity
for the cases left open by Zagier. In Table~\ref{hist:zag} the
finite remainder consists of modular triples outside $\Exc$.
Its known members give examples to be recovered by any eventual
enumeration.

\begin{table}[ht]
\centering
\caption{Zagier's list in the notation of Section~\ref{intro}.
In the first three rows, $\rho=\alpha$ and $\ell=|h|$ in
Wang's notation. We keep only the positive definite range.}
\label{hist:zag}
\smallskip
\begin{tabular}{@{}lll@{}}
\toprule
Example & Matrix or property & Treatment here\\
\midrule
1 & $B_{1,\ell,\rho}$, $\ell=0,1$ & Sections~\ref{c:sec:matrix}--\ref{c:sec:split}\\
2 & $B_{2,\ell,\rho}$, $\ell=0,1$ & Sections~\ref{c:sec:matrix}--\ref{c:sec:split}\\
3 & $B_{1/2,0,\rho}$ & Section~\ref{c:sec:split}\\
4, 5 & Determinant zero & Outside the hypotheses\\
7 & $T_2$ & Sections~\ref{d:sec:sieve}--\ref{d:sec:eval}\\
6, 8, 9, 11, 12 & Three distinct diagonal entries & Finite remainder\\
10 & Diagonal entries $4,2,2$ & Finite remainder\\
\bottomrule
\end{tabular}
\end{table}

For Examples 1--3 move the scalar coordinate to the last
position. Before interchanging the first two indices, the
matrix and the shift become
\[
 \begin{pmatrix}
 \alpha&1-\alpha&\alpha h\\
 1-\alpha&\alpha&-\alpha h\\
 \alpha h&-\alpha h&\gamma+\alpha h^2
 \end{pmatrix},
 \qquad
 (\alpha\nu,-\alpha\nu,u+\alpha\nu h)^t .
\]
These are \eqref{c:eq:family} and \eqref{c:eq:coords} with $n=0$.
Here $\gamma=1,2,1/2$, respectively. The conditions $h\in\Z$
and $h^2<2\gamma$ give the displayed possibilities. For Example 7 place the two indices
with mutual entry zero first. This gives $T_2$, and the shifts
are the first five rows of Theorem~\ref{d:sieve} at $\rho=2$.

For the exclusions, all matrices in $\Exc$ have a repeated
diagonal entry. In Example 10 the two indices with diagonal
entry $2$ have mutual entry $1$. The required entry would be
$-1$ for $B$ and $0$ for $T$. The inverse pencil has two
entries $-1/2$ above the diagonal, whereas all entries of
Example 10 are positive. The six examples in the last two
rows therefore belong to the search in
Section~\ref{global:variable}. We do not know whether the known
examples exhaust that search after nonmodular candidates are
discarded.

\subsection{Two tridiagonal matrices at orders eleven and thirteen}
\label{hist:tri}
The six examples just mentioned are not the only known members of
the finite remainder. A numerical scan of the radial equations
$J_2=J_3=0$ over tridiagonal matrices with small denominators
produced the two matrices
\[
 A_-=\begin{pmatrix}1&-1/2&0\\-1/2&5/4&1\\0&1&2\end{pmatrix},
 \qquad
 A_+=\begin{pmatrix}2&-1&0\\-1&3/2&1\\0&1&2\end{pmatrix},
\]
together with four rational shifts on each matrix and on each
inverse. All sixteen triples are proved modular in \cite{tri} by
theta evaluations, and the shift lists are proved complete there
by an exact first-coefficient calculation. Table~\ref{hist:tritab}
lists them. The two matrices are the first members of two
progressions indexed by the rank, with $p=6r-7$ and $6r-5$; the
even parts of the inverse sums are the fermionic characters of the
supersymmetric minimal models $SM(3,11)$ and $SM(3,13)$ studied by
Baek and Gang \cite{bg}.

\begin{table}[ht]
\centering
\caption{The sixteen modular triples of \cite{tri} in rank three.
The two rows of each block give the shift and the normalizing
exponent $c$.}
\label{hist:tritab}
\smallskip
\begin{tabular}{@{}lllll@{}}
\toprule
$A_-$ & $(0,0,0)$ & $(-\tfrac12,\tfrac14,0)$ & $(0,\tfrac12,0)$ & $(0,1,1)$\\
      & $-5/88$ & $1/44$ & $-1/88$ & $19/88$\\
\midrule
$A_-^{-1}$ & $(0,0,0)$ & $(-\tfrac12,0,0)$ & $(\tfrac12,1,-\tfrac12)$ & $(\tfrac12,1,0)$\\
      & $-3/44$ & $-1/44$ & $3/22$ & $7/44$\\
\midrule
$A_+$ & $(0,0,0)$ & $(1,0,0)$ & $(1,-\tfrac12,0)$ & $(1,\tfrac12,1)$\\
      & $-17/312$ & $55/312$ & $49/312$ & $121/312$\\
\midrule
$A_+^{-1}$ & $(0,0,0)$ & $(\tfrac12,0,0)$ & $(1,1,-\tfrac12)$ & $(1,1,0)$\\
      & $-11/156$ & $-5/156$ & $31/156$ & $37/156$\\
\bottomrule
\end{tabular}
\end{table}

These four matrices lie outside $\Exc$. The matrix $A_-$ has three
distinct diagonal entries. In $A_+$ the two entries equal to $2$
have mutual entry $0$, which is the pattern of $T_2$, but the
entries in the third row would then both have to be $1$. The
inverses have entries $-1/2$ and $-1$ above the diagonal, which
occur in no member of $\Exc$ in that position. The positive points
generate $\Q(\zeta_{11})^+$ and $\Q(\zeta_{13})^+$, of degrees five
and six, and their coordinates are multiplicatively independent
\cite{tri}. Thus $L_x=0$ and $r=3$ in the notation of
Section~\ref{intro}, so each point determines its matrix and the
arguments of Parts~II--III do not apply. They are isolated points
in the sense of Theorem~\ref{l:degree}, so their degrees are
subject to \eqref{l:bound}, and Theorem~\ref{global:local} applies to
them with $r=3$. The classification
proved here says only that such points are finite in number; the
enumeration of Section~\ref{global:variable} would have to recover
them, and they show that it must reach degree at least six. Their
shift lists are consistent with Theorem~\ref{l:fixed}: the
first-coefficient test alone already isolates the four shifts on
each matrix.

\subsection{Half-integral slopes and the quartic points}

For $\ell=1/2$ and $\rho$ in the positive definite range, Cao and Wang \cite[Table~2 and Theorems~1.1--1.2]{cw34}
give four choices on the plane $n=0$ valid for
\emph{every} rational $\nu$,
\[
        (\gamma,u)=(1,0),\ (1,-1/2),\ (1/2,0),\ (1/2,1/2).
\]
Theorem~\ref{c:th:compopp} distinguishes these choices from
those requiring $\nu\in 1/4+\tfrac12\Z$.

The latter condition has a direct interpretation in Helminen's
construction \cite[Theorem~1.1]{hel}. In his notation take the
one-dimensional matrix $(\gamma)$ with shift $u$ and normalizing
exponent $s$, and put $a=\rho$ and $v=\rho\ell$.
The condition $v\in(a/2)\Z$ becomes $2\ell\in\Z$, and the
positivity inequality becomes \eqref{c:eq:pd}. Moving the
scalar coordinate to the end gives
\[
 A=B_{\gamma,\ell,\rho},\qquad
 \beta=(\rho/4,-\rho/4,u+\rho\ell/4)^t,\qquad
 c=s+\rho/32-1/24 .
\]
This is precisely the specialization $\nu=1/4$.
Evenness and periodicity make $\Theta(\nu+\ell k)$ in
\eqref{c:co:dur} equal to $\Theta(1/4)$ for every $k$ and
every $\nu\in 1/4+\tfrac12\Z$. In particular the two quartic
points in Table~\ref{intro:eleven}, with $\gamma=2$ and
$\ell=1/2,3/2$, already occur in the construction.
The converse in Theorem~\ref{c:th:compopp} determines when
modularity forces this cancellation.

\subsection{When the first two shifts sum to minus one}

For connected complementary matrices the additional shifts in
Table~\ref{c:tab:one} have $\beta_1+\beta_2=-1$.
They comprise eight families parametrized by $\rho$ and two
individual parameter values. Each normalized sum is a linear
combination of at most two functions on the plane
$\beta_1+\beta_2=0$. Fix $\gamma,\ell,\rho$, and for an
allowed pair $(u,b)$ on the opposite-shift plane put
\[
 P_u(b)=q^{b^2/(2\rho)-1/24+s}\,Z(0,u,b),
\]
where $s$ is the entry of Theorem~\ref{c:th:compopp} for
$(\gamma,u)$. Thus $P_u(b)$ is normalized separately for
each pair. Table~\ref{hist:reductions} gives the normalized
function for every row of Table~\ref{c:tab:one}.

\begin{table}[ht]
\centering
\caption{Reduction to opposite shifts. In each row use $d$, $\rho$
and $c$ from Table~\ref{c:tab:one}. The third row applies only at
$\rho=8/5,8/13$.}\label{hist:reductions}
\smallskip
\begin{tabular}{@{}cccl@{}}
\toprule
$\gamma$ & $\ell$ & $u$ & $q^c Z(1,u,d)$\\
\midrule
$1$ & $1$ & $1/2$ & $3P_{1/2}(d)$\\
$1$ & $1/2$ & $0$ & $P_0(d)+P_{-1/2}(d+1)$\\
$1$ & $1/2$ & $1/2$ & $\tfrac12 P_{-1/2}(d)+P_0(d+1)$\\
$2$ & $1$ & $1$ & $P_1(d)+P_0(d+1)$\\
$2$ & $1$ & $2,3$ & $P_{u-2}(d)$\\
$1/2$ & $1/2$ & $1/2$ & $P_{1/2}(d)+P_0(d+1)$\\
$1/2$ & $1/2$ & $1,3/2$ & $P_{u-1}(d)$\\
\bottomrule
\end{tabular}
\end{table}

The first line is \eqref{c:eq:three}. In the second, fourth and
sixth lines both terms of \eqref{c:eq:finite} have the same
normalization. The fifth and seventh lines follow from the scalar
recurrences in Section~\ref{c:comp:gold}. In the third line,
\eqref{c:eq:remainder} gives the two coefficients and identifies
the additional term for all other values of $\rho$.

For instance, $\rho=8/13$ in the third line of
Table~\ref{hist:reductions} gives
\[
 A=\frac1{13}\begin{pmatrix}8&5&4\\5&8&-4\\4&-4&15\end{pmatrix},
 \qquad \beta=\frac1{26}(-12,-14,7)^t,\qquad c=\frac9{52}.
\]
The matrix belongs to the family in \cite[Table~2]{cw34}.
The shift lies off the plane used there, and the normalized
function is $\tfrac12 P_{-1/2}(-6/13)+P_0(7/13)$.
Both summands have earlier evaluations. Corollary~\ref{c:cor:flat}
determines precisely when the additional shift in
\eqref{intro:blind} gives such a combination.

\subsection{The Durfee pencil and its inverse}

Every modular row of Theorems~\ref{d:sieve} and~\ref{d:class}
has an earlier evaluation. For $n=0$, take $a=\rho$ in
Cao and Wang \cite[(3.5)--(3.7) and Theorem~3.1]{cw}.
Their inverse parameter is $m=1/(4(\rho-1))$, as is seen from
\[
 T_\rho^{-1}=\begin{pmatrix}
  1/2+m&1/2-m&-1/2\\
  1/2-m&1/2+m&-1/2\\
  -1/2&-1/2&1
 \end{pmatrix}.
\]
For $\rho=2$, the direct and inverse shifts, including $n=-1/2$,
occur in Wang \cite[Section~4.7]{wang} and Shi and Wang
\cite[Table~4 and Theorem~3.1]{sw}, respectively. At $\rho=3/2$
the rows with $n=1/2,-1$ occur in Cao and Wang
\cite[Tables~2--3 and Section~6]{cw}. Their two nonmodular
sums on $T_{3/2}$ have $n=-1$. Theorem~\ref{d:class} also records
that both satisfy the radial equations to every order.

The conclusion here is exhaustiveness for both orientations
over all rational $\rho>1$ and all rational shifts. Together
with the complementary classification and
Theorem~\ref{global:local}, it gives the eleven points of
Theorem~\ref{intro:points} independently of the enumeration
problem in Section~\ref{global:variable}.

\section*{Author contributions and use of AI tools}
The author posed the problem and directed the work. Anthropic Claude
and OpenAI ChatGPT assisted with the development and checking of
arguments and calculations, with the numerical verification of the
identities, and with the preparation and revision of the manuscript.
The author takes responsibility for the mathematical claims.

\end{document}